\documentclass[11pt,twoside]{article} 

\usepackage{eqnarray,amsmath}
\usepackage[utf8]{inputenc} 
\usepackage[T1]{fontenc}    
\usepackage{booktabs}       
\usepackage{amsfonts}       
\usepackage{nicefrac}       
\usepackage{microtype}      

\usepackage{epsf}
\usepackage{epsfig}
\usepackage{fancyhdr}
\usepackage{graphics}
\usepackage{graphicx}
\usepackage{psfrag}
\usepackage{fullpage}
\usepackage{pdfpages}
\usepackage{subcaption}
\usepackage{natbib}
\usepackage{float}

\usepackage{url}
\usepackage{titletoc}
\usepackage[colorlinks,linkcolor=blue,citecolor=blue, pagebackref=true]{hyperref}
\renewcommand*{\backrefalt}[4]{%
    \ifcase #1 \footnotesize{(Not cited.)}%
    \or        \footnotesize{(Cited on page~#2.)}%
    \else      \footnotesize{(Cited on pages~#2.)}%
    \fi}

\usepackage{color}

\usepackage{amsthm}
\usepackage{amsmath}
\usepackage{amssymb,bbm}
\usepackage{caption}
\usepackage{algorithmic}
\usepackage{algorithm}
\usepackage{textcomp}
\usepackage{siunitx}
\usepackage{wrapfig}
\usepackage{algorithmic}
\usepackage{algorithm}
\usepackage{multirow}
\usepackage{tabularx}
\usepackage{multicol}

\usepackage{booktabs}       

\usepackage{makecell}
\usepackage{ragged2e}

\usepackage[textsize=tiny]{todonotes}

\usepackage{pifont}
\usepackage{tabu}
\usepackage{multirow}
\usepackage{xcolor,colortbl}
\usepackage{hhline}
\usepackage{colortbl}
\definecolor{ashgrey}{rgb}{0.7, 0.75, 0.71}

\usepackage{eqnarray,amsmath}
\usepackage{booktabs}       
\usepackage{nicefrac}       
\renewcommand{\arraystretch}{1.35}

\usepackage{epsf}
\usepackage{epsfig}
\usepackage{fancyhdr}
\usepackage{graphics}
\usepackage{graphicx}
\usepackage{epstopdf}
\usepackage{psfrag}
\usepackage{fullpage}
\usepackage{pdfpages}

\newtheorem{proposition}{Proposition}
\newtheorem{lemma}{Lemma}
\newtheorem{theorem}{Theorem}
\newtheorem{definition}{Definition}
\newtheorem{corollary}{Corollary}
\newtheorem{remark}{Remark}

\usepackage{enumerate}   
\usepackage{multirow}
\usepackage{bm}

\usepackage{mathtools}

\usepackage{url}

\usepackage{color}

\usepackage{amsthm}
\usepackage{amsmath}
\usepackage{amssymb,bbm}
\usepackage{caption}
\usepackage{algorithmic}
\usepackage{algorithm}
\usepackage{textcomp}
\usepackage{siunitx}
\usepackage{wrapfig}
\usepackage{algorithmic}
\usepackage{algorithm}
\usepackage{multirow}
\usepackage{multicol}
\usepackage{mathtools}

\def\1{\bm{1}}

\DeclareMathAlphabet{\mathsfit}{\encodingdefault}{\sfdefault}{m}{sl}
\SetMathAlphabet{\mathsfit}{bold}{\encodingdefault}{\sfdefault}{bx}{n}

\DeclareMathOperator*{\argmax}{arg\,max}
\DeclareMathOperator*{\argmin}{arg\,min}

\newcommand{\Dir}{\operatorname{Dir}}

\usepackage{eqnarray,amsmath}

\usepackage{amsthm}
\usepackage{amsmath}
\usepackage{amssymb,bbm}

\allowdisplaybreaks

\newcommand{\dd}{\mathrm{d}}

\begin{document}

\begin{center}

{\bf{\LARGE{The Geometry of Latent Recovery \\ in Gaussian Admixture Models}}}
  
\vspace*{.2in}
{\large{
\begin{tabular}{ccccc}
Viet Nguyen$^{\diamond}$ & Nhat Ho$^{\dagger}$  
\end{tabular}
}}

\vspace*{.2in}

\begin{tabular}{cc}
$^{\diamond}$ Hanoi University of Science and Technology\\
$^{\dagger}$The University of Texas at Austin

\end{tabular}

\vspace*{.2in}

\today

\vspace*{.2in}

\begin{abstract}

Gaussian admixture models provide a flexible framework for representing grouped observations through shared latent topics and document-specific mixing proportions. However, when Gaussian topics nearly coincide, accurate estimation of document distributions does not necessarily guarantee accurate recovery of the underlying latent parameters. This motivates us to investigate how document length, the number of independent documents, and topic separation jointly govern latent parameter recovery. Our main contribution is to derive deterministic inverse inequalities that relate discrepancies between document distributions to estimation errors in topic locations and Dirichlet parameters. For multivariate Gaussian admixtures with an identity covariance matrix, we show that the separation exponents depend on the size of the largest cluster of approaching topics rather than the total number of topics. Together with matching minimax lower bounds, these inequalities establish the sharpness of the separation exponents. Our results also establish distinct information scales for topic locations and Dirichlet parameters, with the estimation of topic locations benefiting from longer documents, while that of Dirichlet parameters remains limited by the number of independent documents. Finally, numerical experiments illustrate our theoretical findings.
\end{abstract}

\end{center}

\section{Introduction}\label{sec:introduction}

Admixture models provide a fundamental framework for modeling grouped observations through shared latent components and group-specific mixing proportions \citep{pritchard2000inference, BleiNgJordan2003, erosheva2004mixed, teh2006hierarchical, Nguyen2015}. 
Owing to their ability to capture heterogeneous latent structures, admixture models have been extensively employed in population genetics \citep{pritchard2000inference,alexander2009fast}, natural language processing and topic modeling \citep{BleiNgJordan2003,griffiths2004finding}, computer vision \citep{feifei2005bayesian,giesen2023mixed}, social network analysis \citep{airoldi2008mixed}, and transcriptomic data analysis \citep{dey2017visualizing}.
A prominent example is Latent Dirichlet Allocation (LDA) \citep{BleiNgJordan2003}, where each document draws a vector of topic proportions shared by its observations. Various statistical approaches have been developed to recover these latent components and their mixing proportions, including spectral and moment-based methods \citep{AnandkumarEtAl2012}, as well as geometric and Bayesian approaches to admixture models \citep{Nguyen2015, WeiNguyen2022}. Among these models, Gaussian admixtures provide a natural setting for continuous observations, where each topic is characterized by a Gaussian distribution. 

Beyond accurately modeling the observed data, an important objective is to recover the underlying topic locations and mixing proportions, which describe the latent structure shared across observations. However, a small discrepancy between the fitted and true distributions does not necessarily guarantee accurate recovery of these latent parameters. This challenge becomes particularly pronounced when Gaussian topic locations approach one another, as substantially different topic configurations can yield nearly indistinguishable observation distributions. This gap between density estimation and latent parameter recovery motivates us to study convergence rates that account for topic separation and the hierarchical structure of observations. In Gaussian admixture models, observations within a document are generated from a shared latent vector of topic proportions, whereas each document is associated with an independently sampled vector from the Dirichlet distribution. Consequently, increasing the number of observations per document and the number of independent documents may have different effects on the estimation of topic locations and Dirichlet parameters.

To characterize the prescribed effects, we establish inverse inequalities that relate discrepancies between document distributions to errors in recovering the underlying topic locations and Dirichlet parameters. Formally, let $a^*=(a_1^*,\ldots,a_K^*)$ and
$\widehat a=(\widehat a_1,\ldots,\widehat a_K)$
denote the true and fitted topic locations, respectively, and let
$\alpha^*=(\alpha_1^*,\ldots,\alpha_K^*)$ and
$\widehat\alpha=(\widehat\alpha_1,\ldots,\widehat\alpha_K)$
denote the corresponding Dirichlet parameter vectors governing the
latent topic proportions. Furthermore, let
$p_{a^*,\alpha^*}^{(m)}$ and
$p_{\widehat a,\widehat\alpha}^{(m)}$
denote the true and fitted densities of a document containing
$m$ observations, respectively.
For $m \ge 2$, under either arbitrary topic geometry or the multi-cluster condition
introduced in Subsection~\ref{subsec:geometry_condition},
our inverse inequalities take the following form:
\begin{equation}\label{eq:inverse_inequality}
    \left\|p_{a^*,\alpha^*}^{(m)}-p_{\widehat a,\widehat \alpha}^{(m)}\right\|_1
\ge
c_G\left[
1\wedge
\left\{
\sqrt{m}\,\Delta^{2q-2}
W_1(G_{a^*},G_{\widehat a}) + \Delta^{2q-1}\|\widehat \alpha^{\tau^*} - \alpha^*\|_1
\right\}
\right],
\end{equation}
where \(\Delta := \min_{i \ne j}\|a_i^* - a_j^*\|\) denotes the minimum separation between distinct true topic locations, \(G_{a^*} := \frac{1}{K}\sum_{i=1}^K\delta_{a_i^*}\) and \(G_{\widehat a} = \frac{1}{K}\sum_{i=1}^K\delta_{\widehat a_i}\) are the corresponding uniform support measures, $W_1$ denotes the 1-Wasserstein distance, and $\tau^*$
is an optimal permutation matching the fitted and true topic locations. In the absence of a clustering condition, we have \(q=K\), whereas under the multi-cluster condition, \(q < K\) represents the size of the largest cluster. The constant \(c_G>0\) is independent of the document length $m$ and topic separation $\Delta$. This inequality quantifies how topic separation and within-document replication jointly affect the recovery of latent topic locations and topic mixing proportions. 

An important benefit of the inverse inequality \eqref{eq:inverse_inequality} is its ability to adapt to the local geometry of Gaussian topics, yielding separation exponents that depend on the maximum cluster size rather than the total number of topics. Under the multi-cluster condition, these exponents improve from $2K-2$ and $2K-1$ to $2q-2$ and $2q-1$ for topic locations and Dirichlet parameters, respectively. We further establish the sharpness of these exponents through matching minimax lower bounds. Moreover, the $\sqrt{m}$ factor in the inverse inequality reflects the benefit of within-document replication for topic-location recovery. In contrast, Dirichlet parameters govern the distribution of latent proportions across independent documents and do not benefit from the same amplification. Consequently, for fixed topic separation $\Delta$, topic locations and Dirichlet parameters exhibit distinct estimation scales of $(nm)^{-1/2}$ and $n^{-1/2}$, respectively. Together, these results highlight the joint influence of topic geometry and hierarchical observations on latent parameter recovery.

\subsection{Related literature}
Admixture models form the foundation of latent Dirichlet allocation (LDA) and provide a general framework for modeling grouped observations through latent variables \citep{BleiNgJordan2003}. Existing approaches to latent topic recovery include spectral methods based on moment identities under suitable structural assumptions \citep{AnandkumarEtAl2012}. From a statistical perspective, \citet{Nguyen2015} established posterior contraction rates and minimax lower bounds for categorical admixture models through population-polytope geometry under appropriate geometric and boundary-regularity conditions. More recently, \citet{WeiNguyen2022} investigated de Finetti mixing measures in mixtures of product distributions, explicitly accounting for both the number of observed sequences and their lengths. These results highlight the importance of distinguishing between within-group and across-group replication in hierarchical statistical models. Building on this perspective, we investigate how these two sources of information interact with Gaussian topic separation and an unknown distribution of mixing proportions.

For classical finite mixture models, foundational identifiability results were established by \citet{Teicher1963,YakowitzSpragins1968}. Subsequent work developed quantitative relationships between distributional discrepancies and Wasserstein distances \citep{Nguyen2013,HoNguyen2016}, while \citet{HeinrichKahn2018} characterized local minimax behavior near component collisions. Polynomial interpolation and moment inversion have also played a central role in the statistical analysis of Gaussian mixtures \citep{WuYang2020,DossEtAl2023}. Recent work by \citet{NguyenEtAl2026} examined the role of location separation in mixture models, highlighting the distinction between vanishing within-cluster separation and fixed between-cluster separation. Building on this geometric perspective, our inverse analysis also draws on smooth extraction techniques developed in the companion work on top-$K$ MoE \citep{TopKCompanion2026}. However, extending these ideas to Gaussian admixture models introduces a further challenge: distributional comparisons at the observation level must be extended to dependent observations within documents while allowing the mixing-proportion distribution to vary. To address this challenge, we develop a novel one-sided majority-test amplification technique that converts bounded observation-level test functions into document-level separation bounds with a $\sqrt{m}$ amplification factor. By exploiting conditional independence given the latent topic proportions, this technique accommodates within-document dependence while allowing the mixing-proportion distributions to differ between the two models.

Our theoretical analysis builds on several established mathematical and statistical techniques. Gaussian reproducing kernels provide bounded representations of polynomial expectations \citep{Aronszajn1950}, which we extend through support-dependent interpolation beyond standard kernel-based distributional comparisons \citep{GrettonEtAl2012}. Classical Dirichlet-mean transforms and moment identities \citep{CifarelliRegazzini1990,HjortOngaro2005}, along with recent connections between admixture moments and product-mixture representations \citep{DoEtAl2025}, provide additional tools for analyzing latent mixing proportions. Related work has also investigated Dirichlet parameter estimation in admixture models \citep{Minka2012,GeorgeDoss2018}, while our information-theoretic arguments draw on observed-score projections associated with \citep{Louis1982}. By combining these techniques with our document-level amplification approach, we establish separation-dependent inverse inequalities, document-level distributional bounds, and convergence rates for jointly recovering topic locations and Dirichlet parameters. 

\subsection{Contributions}
This paper addresses the challenges of latent parameter recovery in Gaussian admixture models by establishing inverse inequalities that exploit the shared topic structure and the hierarchical dependence among observations. These inequalities relate density discrepancies to errors in recovering topic locations and Dirichlet parameters, while explicitly accounting for topic separation and document length. Combined with minimax lower bounds, our results characterize how latent recovery depends on the geometric configuration of Gaussian topics, the number of observations within each document, and the number of independent documents. Our main contributions are summarized as follows.
\begin{enumerate}
    \item \textbf{Hierarchical amplification and distinct information scales.} We develop a novel majority-test amplification technique that exploits conditional independence within documents to establish a $\sqrt{m}$ amplification factor in the inverse inequalities, even when the latent mixing-proportion distributions are unknown and differ between models. In contrast, we show that increasing document length does not yield a corresponding improvement in the estimation scale of Dirichlet parameters. Our information-theoretic analysis establishes that, topic locations and Dirichlet parameters exhibit distinct information scales of $nm$ and $n$, corresponding to estimation rates of $(nm)^{-1/2}$ and $n^{-1/2}$, respectively.
    
    \item \textbf{Separation-dependent inverse inequalities for latent parameter recovery.} We establish deterministic inverse inequalities relating errors in recovering Gaussian topic locations and Dirichlet parameters to discrepancies between document distributions. For arbitrary topic geometry, the separation exponents are $2K-2$ and $2K-1$, improving to $2q-2$ and $2q-1$ under the multi-cluster condition, where $q$ is the largest cluster size. 

\item \textbf{Sharp separation exponents through minimax lower bounds.}
We further establish matching minimax lower bounds that demonstrate the sharpness of the separation exponents in our inverse inequalities for jointly recovering Gaussian topic locations and Dirichlet parameters. In particular, the optimal separation exponents are $2q-2$ for topic locations and $2q-1$ for Dirichlet parameters. Our lower-bound constructions employ Dirichlet partition representations and moment-preserving perturbations to account for within-document dependence. 

\end{enumerate}

Throughout this paper, we consider independent documents containing repeated observations generated from shared Gaussian topics and document-specific latent proportions. This hierarchical structure distinguishes the problem from ordinary Gaussian mixture estimation, where all observations are independent draws from a common mixing distribution. Our results demonstrate that latent recovery depends not only on the total number of observations, but also on the geometric arrangement of Gaussian topics and the distinct roles of within-document and across-document replication. 

\textbf{Notation.} We let $\|x\|$ denotes the Euclidean norm of $x\in\mathbb R^d$, and $B_d(R):=\{x\in\mathbb R^d:\|x\|\leq R\}$
denotes the closed Euclidean ball of radius $R$ centered at the origin. For any positive integer $r$, we define $[r]:=\{1,\ldots,r\}$. Let $\mathbb S_K = \left\{\pi\in[0,1]^K: \sum_{j=1}^K\pi_j=1\right\} $ denote the $(K-1)$-dimensional probability simplex. Let $\mathrm{Dir}(\alpha)$ denote the Dirichlet distribution on the probability simplex $\mathbb{S}_K$ with concentration parameter $\alpha = (\alpha_1, \ldots, \alpha_K) \in (0,\infty)^K$.
For any integrable function $f$, we write $\|f\|_1:=\int |f(x)| \mathrm{d} x$ for its $L^1$ norm. Lastly, for any two probability density functions $p,q$ dominated by the Lebesgue measure $\mu$, we denote $h^2(p,q) = \frac 1 2 \int (\sqrt p - \sqrt q)^2 \dd\mu$ as their squared Hellinger distance and $TV(p,q) = \frac 1 2 \int |p-q| \dd\mu$ as their Total Variation distance. For $r\geq 1$ and $\nu\in\mathbb N^r$, we denote $|\nu|=\sum_{\ell=1}^r\nu_\ell$, $\nu!=\prod_{\ell=1}^r\nu_\ell!$, and $t^\nu=\prod_{\ell=1}^rt_\ell^{\nu_\ell}$. For a polynomial $Q(t)=\sum_{|\nu|\leq s}q_\nu t^\nu$, we define its coefficient norm as $|Q|_{\mathrm{coef}}:=\sum_{|\nu|\leq s}|q_\nu|$.

\section{Preliminaries}
\label{sec:preliminaries}

In this section, we first introduce the Gaussian admixture model, where topic locations are shared across documents, latent mixing proportions are independently drawn for each document, and the Dirichlet parameters characterize the population distribution of these proportions. We then introduce a permutation-invariant loss for topic-location recovery based on the 1-Wasserstein distance between the uniform support measures of the true and fitted topics. Subsequently, we introduce topic separation and multi-cluster conditions, together with the probability-distance conventions used in our inverse inequalities. Next, we clarify the identifiability of Gaussian admixture models. Finally, we establish a density estimation bound for a maximum likelihood estimator, which, combined with the inverse inequalities, yields statistical recovery guarantees for the underlying latent parameters.

\subsection{Gaussian Admixture Models}
\label{subsec:gaussian_admixture}

\textbf{Model parameters.}
Let $K\geq 2$ denote the number of Gaussian topics and $d\geq 1$ the dimension of the observation space. A Gaussian admixture model is parameterized by the pair $(a,\alpha)$, where $a=(a_1,\ldots,a_K)\in(\mathbb R^d)^K$ denotes the Gaussian topic locations and $\alpha=(\alpha_1,\ldots,\alpha_K)\in(0,\infty)^K$ is the Dirichlet parameter vector. The topic locations are shared across all documents, whereas each document has its own latent mixing proportions. A document is generated by first drawing a latent composition vector
\begin{equation}
\Pi\sim\operatorname{Dir}(\alpha),    
\end{equation}
and then generating $m$ conditionally independent observations according to
\begin{equation}
X_1,\ldots,X_m\mid\Pi
\overset{\mathrm{i.i.d.}}{\sim}
\sum_{j=1}^K
\Pi_j\mathcal N_d(a_j,I_d),
\label{eq:gaussian_admixture_model}
\end{equation}
where $I_d$ is the $d$-dimensional identity matrix. Equivalently, introducing latent topic assignments $Z\in[K] = \{1,\ldots,K\}$, the generative process satisfies
\[
\mathbb P_{(a,\alpha)}(Z=j\mid\Pi)=\Pi_j,
\qquad
X\mid Z=j\sim\mathcal N_d(a_j,I_d).
\]
For ease of exposition, we write
\[
\alpha_0:=\sum_{j=1}^K\alpha_j,
\qquad
w_j(\alpha):=\frac{\alpha_j}{\alpha_0},
\qquad
w_{\min}(\alpha):=\min_{j\in[K]}w_j(\alpha)>0, \qquad \lambda(\alpha) = \dfrac{1}{1 + \alpha_0}.
\]
Here, $\alpha_0$ denotes the total Dirichlet concentration, while $w_j(\alpha)=\mathbb E_\alpha[\Pi_j]$ represents the mean proportion assigned to topic $j$. Importantly, the topic proportions within individual documents are allowed to approach zero, even though their population mean weights remain strictly positive.

\noindent\textbf{Observed data.}
We observe $n$ independent documents $X^{(1)},\ldots,X^{(n)}$ where 
\[
X^{(i)}=(X_{i1},\ldots,X_{im})
\in(\mathbb R^d)^m, \forall \, 1 \le i \le n,
\]
generated from a common true parameter $(a^*,\alpha^*)$, where $a^*=(a_1^*,\ldots,a_K^*) \in (\mathbb R^d)^K$ denotes the true Gaussian topic locations. The $i$-th document has an independent latent composition
\[
\Pi_i\overset{\mathrm{i.i.d.}}{\sim}
\operatorname{Dir}(\alpha^*),\quad 1 \le i \le n,
\]
and the observations $X_{i1},\ldots,X_{im}$ are generated according to 
$$
X_{i1}, \ldots,X_{im}\mid \Pi_i  \overset{\mathrm{i.i.d.}}{\sim}
\sum_{j=1}^K
(\Pi_i)_j\mathcal N_d(a_j^*,I_d),
$$
share the same latent mixing proportions $\Pi_i$. Let $P_{a,\alpha}^{(m)}$ denote the distribution of a single document, and let $\mathbb P_{a,\alpha}$ denote probabilities under the corresponding model. The joint distribution of the observed data is then given by $\left(P_{a,\alpha}^{(m)}\right)^{\otimes n}$.
Although documents are independent, observations within each document remain dependent due to their shared latent mixing proportions. Throughout this paper, we fix the number of topics $K$, while allowing the number of documents $n$, document length $m$, and topic separation $\Delta$ to vary. These two forms of replication serve distinct purposes: increasing $m$ provides additional observations under the same latent topic proportions, whereas increasing $n$ introduces additional independent draws of these proportions.

\noindent\textbf{Observation density.}
Let $ \phi_d(x):=(2\pi)^{-d/2}\exp\left(-\|x\|^2/2\right)$
denote the standard Gaussian density on $\mathbb R^d$. Conditional on a latent composition $\Pi=\pi$, the density of a document $x_{1:m}=(x_1,\ldots,x_m)$ is
\[
p_{a,\alpha}^{(m)}(x_{1:m}\mid\pi)
=
\prod_{r=1}^m
\left(
\sum_{j=1}^K
\pi_j\phi_d(x_r-a_j)
\right).
\]
Integrating out the latent composition yields the document density
\begin{equation}
p_{a,\alpha}^{(m)}(x_{1:m})
=
\int_{\mathbb S_K}
\prod_{r=1}^m
\left(
\sum_{j=1}^K
\pi_j\phi_d(x_r-a_j)
\right)
\operatorname{Dir}_{\alpha}(d\pi).
\label{eq:document_density}
\end{equation}
When $m=1$, The one-observation marginal density is therefore
$
p_{a,\alpha}^{(1)}(x)
=
\sum_{j=1}^K
w_j(\alpha)\phi_d(x-a_j).$
For $m\geq2$, however, the document density in \eqref{eq:document_density} is generally not the product of these marginal densities, since all observations share the same latent composition. This dependence is central to the statistical distinction between within-document and across-document replication.

\noindent\textbf{Parameter space and model assumptions.}
For a fixed radius $R>0$, suppose that the true topic locations $a^*=(a_1^*,\ldots,a_K^*)\in B_d(R)^K$ and satisfy $a_i^*\neq a_j^*$ for all distinct $i,j\in[K]$. Furthermore, the Dirichlet parameter $\alpha^*$ belongs to the compact set $\mathcal A:=[\underline\alpha ,\overline\alpha]^K$, where $0<\underline\alpha<\overline\alpha<\infty.$ 
The compactness assumption on the parameter space is crucial to facilitate the analysis of statistical convergence rates.

\subsection{Topic Recovery Loss}
\label{subsec:latent_loss}

Since Gaussian topics are interchangeable, simultaneously permuting the topic locations and their associated Dirichlet parameters leaves the document distribution unchanged. We therefore investigate topic recovery loss using a permutation-invariant distance between the true and fitted topic locations.

\noindent\textbf{Uniform topic support measures.}
For any topic locations $a=(a_1,\ldots,a_K)$, define its uniform support measure by
\begin{equation}
G_a
:=
\frac1K\sum_{j=1}^K\delta_{a_j},
\label{eq:uniform_support}
\end{equation}
where $\delta_x$ denotes the Dirac measure at $x\in\mathbb R^d$. We use the 1-Wasserstein distance between $G_{a^*}$ and $G_{\widehat a}$ as the primary loss for recovering Gaussian topic locations:
\begin{equation}
W_1(G_{a^*},G_{\widehat a})
:=
\inf_{\gamma\in\Pi(G_{a^*},G_{\widehat a})}
\int_{\mathbb R^d\times\mathbb R^d}
\|x-y\|\,d\gamma(x,y),
\label{eq:wasserstein_loss}
\end{equation}
where $\Pi(G_{a^*},G_{\widehat a})$ denotes the set of couplings with marginals $G_{a^*}$ and $G_{\widehat a}$. Since both measures assign equal mass to exactly $K$ topic slots, the 1-Wasserstein distance admits the following representation
\begin{equation}
W_1(G_{a^*},G_{\widehat a})
=
\frac1K
\min_{\tau\in\mathfrak S_K}
\sum_{j=1}^K
\|\widehat a_{\tau(j)}-a_j^*\|,
\label{eq:optimal_assignment}
\end{equation}
where $\mathfrak S_K$ is the permutation group on $[K]$. We also denote $\tau^*$ as the optimal permutation that minimizes the matching distance $W_1(G_{a^*},G_{\widehat a})$. This permutation-based formulation allows the estimated topic locations to coincide with the true topic locations. 

We consider the uniform support measure $G_a$ rather than the population-weighted measure $G_{a,\alpha}:=\sum_{j=1}^K w_j(\alpha)\delta_{a_j}$, as our Wasserstein loss aims to measure the recovery error of all topic locations equally, regardless of their population weights. In contrast, the Wasserstein distance between population-weighted measures may assign a small cost to inaccurately estimated topics with low population weights. Thus, the uniform support measure allows us to evaluate topic-location recovery independently of mixing-weight estimation.

\noindent\textbf{Label alignment.}
For a fitted parameter $(\widehat a,\widehat \alpha)$ and a optimal location assignment $\tau^*\in\mathfrak S_K$, define the aligned Dirichlet parameters as
$\widehat \alpha^{\tau^*}:=(\widehat \alpha_{\tau^*(1)},\ldots,\widehat \alpha_{\tau^*(K)}).$
The same permutation is applied to both topic locations and their associated Dirichlet parameters, so the latter cannot be matched independently. Accordingly, we measure parameter estimation errors by comparing $\widehat \alpha^{\tau^*}$ with $\alpha^*$ under the corresponding location assignment $\tau^*$.
\subsection{Topic Separation and Clustering}\label{subsec:geometry_condition}
\label{subsec:topic_separation}

The inverse inequalities \eqref{eq:inverse_inequality} depend on the geometric configuration of the true Gaussian topic locations. In particular, the minimum separation between distinct topics does not fully characterize the sensitivity of latent recovery, since configurations with the same minimum separation may contain different numbers of closely approaching topics. We capture this distinction by considering both arbitrary topic geometry and the multi-cluster condition.

For the true topic location $a^*=(a_1^*,\ldots,a_K^*)$, we define
\begin{equation}
\Delta
:=
\min_{\substack{i \ne j\in[K]}}
\|a_i^*-a_j^*\|>0.
\label{eq:minimum_separation}
\end{equation}
as the minimum pairwise separation. We also consider the following multi-cluster geometric condition as follows
\begin{definition}[Multi-cluster Geometric Regime.]\label{def:multi_cluster}
    Suppose that $[K]$ admits a partition $[K]=I_1\cup\cdots\cup I_L$, with $L\geq 2$, into nonempty, pairwise disjoint subsets. We assume that
\[\label{eq:multi_cluster_condition}
\begin{aligned}
    \|a_i^* - a_j^*\| &\le C_0\Delta, \forall \, i\ne j \in I_{\ell}, 1 \le \ell \le L; \\
    \|a_i^* - a_j^*\| & \ge D_0 > 0, \forall\,  i \in I_{\ell_1}, j \in I_{\ell_2}, 1 \le \ell_1 \ne \ell_2 \le L.
\end{aligned}
\]
where $C_0,D_0$ are constants independent of $\Delta$.
\end{definition}
For each $\ell\in[L]$, let $s_\ell:=|I_\ell|$ and $q:=\max_{\ell\in[L]}s_\ell$
denote the number of topics in cluster $\ell$ and the largest cluster size, respectively. In the arbitrary regime, we have $q=K$. These quantities characterize the separation exponents in our inverse inequalities. While within-cluster distances may introduce powers of the vanishing separation $\Delta$, between-cluster distances remain bounded below by $D_0$ and thus affect only the multiplicative constants. Consequently, the worst-case separation exponent in the multi-cluster regime depends on $q$ rather than the total number of topics $K$.

\subsection{Identifiability of the Gaussian Admixture Model}
\label{subsec:alpha_identifiability}

For two Gaussian admixture models $(a,\alpha)$ and $(b,\beta)$, define
\begin{equation}
d_m((a,\alpha),(b,\beta))
:=
\left\|
p_{a,\alpha}^{(m)}
-
p_{b,\beta}^{(m)}
\right\|_1
=
2\operatorname{TV}
\left(
P_{a,\alpha}^{(m)},
P_{b,\beta}^{(m)}
\right).
\label{eq:density_distance}
\end{equation}
When the two models share the same fixed Dirichlet parameter $\beta = \alpha$, we abbreviate the distance by $d_m(a,b)$. 
For mixing topic proportion $\Pi\sim\operatorname{Dir}(\alpha)$, the mean
vector and covariance matrix are given by
\begin{equation}
    \mathbb E_\alpha[\Pi]=w(\alpha),
    \qquad
    \operatorname{Cov}_\alpha(\Pi)
    =
    \lambda(\alpha)
    \left[
    \operatorname{diag}(w(\alpha))
    -
    w(\alpha)w(\alpha)^\top
    \right],
    \label{eq:alpha_dirichlet_covariance}
\end{equation}
where $w(\alpha)=(w_1(\alpha),\ldots,w_K(\alpha))$
denotes the vector of mean topic proportions. For any parameter $(a,\alpha)$, define the weighted mean topic location and the covariance of the topic locations by
\begin{equation}
    \mu_{a,\alpha}
    :=
    \sum_{j=1}^K w_j(\alpha)a_j,
    \qquad
    \mathcal V_{a,\alpha}
    :=
    \sum_{j=1}^K
    w_j(\alpha)
    (a_j-\mu_{a,\alpha})
    (a_j-\mu_{a,\alpha})^\top.
    \label{eq:alpha_topic_covariance}
\end{equation}
The corresponding total topic variance satisfies
\begin{equation}
    V_{a,\alpha} :=
    \operatorname{tr}(\mathcal V_{a,\alpha})=
    \sum_{j=1}^K
    w_j(\alpha)\|a_j-\mu_{a,\alpha}\|^2=
    \sum_{1\le j<k\le K}
    w_j(\alpha)w_k(\alpha)
    \|a_j-a_k\|^2.
\label{eq:alpha_topic_variance}
\end{equation}
Since $w_j(\alpha)>0$ for all $j\in[K]$,
we have $V_{a,\alpha}>0$ whenever at least
two topic locations are distinct, even if
$\mathcal V_{a,\alpha}$ is singular. With these definitions in place, we establish the identifiability of the Gaussian Admixture model.
\begin{theorem}[Identifiability of Gaussian Admixture Model]
\label{thm:alpha_identifiability}
Suppose there exist $\widehat a\in(\mathbb R^d)^K$ and $\widehat\alpha\in(0,\infty)^K$ satisfying $p_{a^*,\alpha^*}^{(m)} = p_{\widehat a,\widehat\alpha}^{(m)}.$
\begin{itemize}
    \item For $m=1$, the topic locations and their mean
weights are identifiable up to permutation.
Specifically, there exists $\tau\in\mathfrak S_K$
such that
\[
\widehat a_{\tau(j)}=a_j^*,
\qquad
w_{\tau(j)}(\widehat\alpha)=w_j(\alpha^*), \qquad \forall \,j \in [K].
\]
However, the Dirichlet concentration
$\alpha_0^*$ is not identifiable from the
one-observation distribution. 
\item For every $m\ge2$, the full parameter
$(a^*,\alpha^*)$ is identifiable up to
a simultaneous permutation. In particular,
there exists $\tau\in\mathfrak S_K$ such that
\[
\widehat a_{\tau(j)}=a_j^*,
\qquad
\widehat\alpha_{\tau(j)}=\alpha_j^*,
\qquad \forall \, j\in[K].
\]
\end{itemize}
\end{theorem}
The distinction between $m=1$ and $m\ge2$ arises from the dependence induced by the shared latent topic proportions within each document. For $m=1$, the one-observation marginal distribution $\sum_{j=1}^K w_j(\alpha)\phi(x-a_j)$ is invariant under the transformation $\alpha \mapsto c\alpha$ for any $c>0$.
For $m\ge2$, the covariance identities in
\eqref{eq:alpha_dirichlet_covariance}
determine $\lambda(\alpha^*)$, and hence
$\alpha_0^*$, whenever $V_{a^*,\alpha^*}>0$.
Thus, identifiability does not require the
topic locations to be affinely independent
or the topic covariance matrix
$\mathcal V_{a^*,\alpha^*}$ to have full rank.
The proof is deferred to
Appendix~\ref{app:identifiability}.

\begin{remark}[Relation to Dirichlet Parameter Estimation]
Dirichlet parameter estimation has been studied
in the original LDA framework \citep{BleiNgJordan2003},
through empirical-Bayes methods \citep{GeorgeDoss2018},
and when latent topic proportions are directly observed
\citep{Minka2012}. In contrast, we consider joint
identifiability of unknown topic locations and Dirichlet
parameters, including configurations with arbitrarily
small topic separation. Our covariance-based argument
exploits the Gaussian observation model, whereas
categorical admixture models typically require
different moment-based techniques
\citep{AnandkumarEtAl2012,DoEtAl2025}.
\end{remark}

\subsection{Density Estimation}
\label{subsec:density_estimation}

To quantify discrepancies between the fitted and true observation distributions, we use the document-level $L^1$ distance.  Now, let $(\widehat a,\widehat\alpha)$ denote a data-dependent fitted parameter and suppose that, for some $\varepsilon_{n,m,d}(\eta)>0$,
\begin{equation}
\mathbb P_{a,\alpha}
\left\{
d_m((a^*,\alpha^*),(\widehat a,\widehat\alpha))
\leq\varepsilon_{n,m,d}(\eta)
\right\}
\geq1-\eta.
\label{eq:generic_density_guarantee}
\end{equation}
Applying our deterministic inverse inequalities  \eqref{eq:inverse_inequality} to \eqref{eq:generic_density_guarantee} yields high-probability bounds on the estimation errors of topic locations and Dirichlet parameters. These bounds explicitly characterize how latent parameter recovery depends on the distributional estimation error $\varepsilon_{n,m,d}(\eta)$ and the minimum topic separation $\Delta$.

\textbf{Finite-sample estimation.} To establish density estimation rates, we consider the maximum likelihood estimator (MLE) over the joint parameter space $\Theta_K(R,\mathcal{A}) := B_d(R)^K\times\mathcal{A}$. Given the $n$ independent documents $X^{(1)},\ldots,X^{(n)}$, we define the MLE $\widehat{\theta}_{n,m}=(\widehat{a},\widehat{\alpha})$ by
\begin{equation}\label{eq:mle}
  \widehat{\theta}_{n,m}\in\operatorname*{arg\,max}_{\theta\in\Theta_K(R,\mathcal{A})}\ \sum_{i=1}^{n}\log p^{(m)}_{\theta}\big(X^{(i)}\big).
\end{equation}
Since $\Theta_K(R,\mathcal{A})$ is compact and the document density in~\eqref{eq:document_density} is positive and continuous in $\theta$, the maximum in~\eqref{eq:mle} is attained, and a maximizer can be chosen as a measurable function of the documents (Appendix~\ref{app:proof-prop1}). The subsequent results hold for any measurable selection of the maximizer, regardless of its uniqueness. Our analysis adopts the likelihood-ratio approach to maximum likelihood estimation via bracketing entropy \citep{wong1995probability,Vandegeer-2000,ghosal2001entropies}. Specifically, we construct a finite collection of upper envelopes for the document densities in $\Theta_K(R,\mathcal A)$, each having an integral sufficiently close to one. The cardinality of this collection then controls the Hellinger estimation error of the MLE. This approach establishes a document-density estimation guarantee without imposing any separation condition on the true Gaussian topic locations.

\begin{proposition}[Finite-sample density estimation]\label{prop:density}
There exists a constant $C>0$, depending only on $K$, $R$, and the Dirichlet parameter bounds $\underline{\alpha}$ and $\overline{\alpha}$, such that for every $n,m\geq1$ and $\eta\in(0,1)$, the MLE~\eqref{eq:mle} satisfies
\begin{equation}\label{eq:density-rate}
  \mathbb{P}_{a^*,\alpha^*}\Big\{d_m\big((a^*,\alpha^*),(\widehat{a},\widehat{\alpha})\big)>\varepsilon_{n,m,d}(\eta)\Big\}\leq\eta,
\end{equation}
where $\varepsilon_{n,m,d}(\eta) := C\sqrt{\dfrac{Kd\log(2+nmd)+K\log(2+n)+\log(2/\eta)}{n}}$.
\end{proposition}

The proof is provided in Appendix~\ref{app:proof-prop1}. Proposition~\ref{prop:density} establishes a density estimation rate of order $n^{-1/2}$ up to logarithmic factors $\log(nmd)$, without requiring separation among the true Gaussian topics or distinct fitted locations. In the proof, we discretize the topic locations at a scale proportional to $m^{-1}$ and the Dirichlet parameters at a scale independent of $m$. As a result, the dependence of the estimation rate on the document length appears only through a logarithmic factor. Combining the resulting density estimation rate with our deterministic inverse inequalities then establishes the parameter recovery rates for both topic locations and Dirichlet parameters. More specifically, on the event $\mathcal{E}_{n,m} := \big\{d_m\big((a^*,\alpha^*),(\widehat{a},\widehat{\alpha})\big)\leq\varepsilon_{n,m,d}(\eta)\big\}$, which holds with probability at least $1-\eta$, the inverse inequality \eqref{eq:inverse_inequality} gives, provided $\varepsilon_{n,m,d}(\eta)<c_G$,
\[
  W_1(G_{\widehat{a}},G_{a^*})\leq\frac{\varepsilon_{n,m,d}(\eta)}{c_G\sqrt{m}\Delta^{2q-2}}, \qquad \|\widehat \alpha^{\tau^*} - \alpha^*\| \le \dfrac{\varepsilon_{n,m,d}(\eta)}{c_G\Delta^{2q-1}}
\]
where $c_G$ is the constant in the inverse inequality. Thus, the resulting recovery rate depends explicitly on document length and topic separation.

\section{Inverse Stability of Topic Location}
\label{sec:topic_separation_inverse_stability}

In this section, we establish deterministic inverse inequalities relating the document-level distributional distance to errors in recovering Gaussian topic locations. Recall $a^*=(a_1^*,\ldots,a_K^*)\in B_d(R)^K$ denote the pairwise distinct true topic locations, and $\widehat a=(\widehat a_1,\ldots,\widehat a_K)\in(\mathbb R^d)^K$ denote an arbitrary fitted model, whose topic locations need not be distinct. Throughout this section, we allow the true and fitted latent topic proportions to follow arbitrary probability distributions $\Lambda^*$ and $\Lambda$ on $\mathbb S_K$, respectively, without requiring $\Lambda^*=\Lambda$. In particular, for any topic locations $a$ and mixing distribution $\Lambda$, the document density is defined as
\begin{equation}
p_{a,\Lambda}^{(m)}(x_{1:m})
:=
\int_{\mathbb S_K}
\prod_{h=1}^m
\left(\sum_{j=1}^K\pi_j\phi_d(x_h-a_j)\right)
\Lambda(\dd\pi).
\end{equation}
Furthermore, suppose there exists a fixed $w_{\min}>0$ such that
\begin{equation}
\min\left\{
\min_{j\in[K]}\mathbb E_{\Lambda^*}[\Pi_j],
\min_{j\in[K]}\mathbb E_\Lambda[\Pi_j]
\right\}\ge w_{\min}.
\label{eq:alpha_mean_weight_floor}
\end{equation}
This condition imposes a uniform positive lower bound on the mean topic weights under both mixing distributions, without requiring the individual topic proportions to be bounded away from zero.

Although both two models contain $K$ topic locations, multiple fitted topics may concentrate near the same true topic, leaving other true topics without nearby fitted locations. The separation dependence is determined by the geometry of the true support. In particular, topics belonging to the same cluster become difficult to distinguish as their separation decreases, whereas topics in different clusters remain separated by a fixed distance. Our inverse inequalities capture this geometric distinction and explicitly characterize the dependence on document length $m$. We therefore derive inverse inequalities under both the cluster geometry condition defined in Subsection~\ref{subsec:topic_separation} and the unrestricted setting without this condition.

\noindent\textbf{Arbitrary Geometric Regime.} We first establish an inverse inequality for arbitrary configurations of the true topic locations, without imposing any geometric condition on the true support.

\begin{theorem}[Inverse inequality without a cluster condition]
\label{thm:inverse_topic_inverse}
For every $\widehat a\in(\mathbb R^d)^K$, distribution $\Lambda$ on $\mathbb S_K$, and $m\ge1$, we have 
\begin{equation}
d_m\bigl((a^*,\Lambda^*),(\widehat a,\Lambda)\bigr)
\ge C\left(
1\wedge\sqrt m\,\Delta^{2K-2}
W_1(G_{a^*},G_{\widehat a})
\right),
\label{eq:inverse_topic_inverse}
\end{equation}
where $C>0$ depends only on $K$, $R$, and $w_{\min}$.
\end{theorem}
The proof is given in the Appendix~\ref{app:inverse_inverse_bound_without_cluster_condition}. The bound does not require any restriction on the diameter or the minimum separation among fitted topics. In particular, it remains valid even when the true $(\Delta/4)$-neighborhood of a true topic location contains no fitted topic. The proof handles such configurations by constructing a bounded test function from Gaussian kernels that vanishes at all fitted locations while taking a nonzero value at the unmatched true topic.

\noindent\textbf{Multi-cluster Topic Geometry.} When the true topics form several separated clusters, the exponent in \eqref{eq:inverse_topic_inverse} depends on the size of the largest cluster rather than on $K$. Recall the multi-cluster Definition ~\ref{def:multi_cluster}, with partition $[K]=I_1\cup\cdots\cup I_L$, cluster sizes $s_\ell=|I_\ell|$, and $q=\max_{\ell}s_\ell$. 

\begin{theorem}[Inverse inequality under separated clusters]
\label{thm:cluster_inverse_topic_inverse}
Suppose the true topic locations satisfy the multi-cluster definition~\ref{eq:multi_cluster_condition} with fixed parameters $C_0,D_0>0$. Then, for every $\widehat a\in(\mathbb R^d)^K$, distribution $\Lambda$ on $\mathbb S_K$, and $m\ge1$, we have 
\begin{equation}
d_m\bigl((a^*,\Lambda^*),(\widehat a,\Lambda)\bigr)
\ge C\left(
1\wedge\sqrt m\,\Delta^{2q-2}
W_1(G_{a^*},G_{\widehat a})
\right),
\label{eq:cluster_inverse_topic_inverse}
\end{equation}
where $C$ depends only on $K$, $R$, $w_{\min}$, $C_0$, and $D_0$.
\end{theorem}
The proof is deferred to the Appendix~\ref{app:inverse_inverse_bound_with_cluster_condition}. In this regime, the main challenge is that the fitted topic configuration may have different numbers of topics within the corresponding clusters. When a cluster contains fewer fitted topics than true topics, we construct a nonnegative test function to detect this discrepancy. When the number of fitted and true topics in each cluster is equal, the inverse bound can be established by comparing their locations within each cluster. This establishes the exponent $2q-2$ uniformly over all fitted configurations, without requiring the cluster counts to be correctly specified in advance.

\noindent\textbf{Separation exponents and cluster geometry.}
Theorems~\ref{thm:inverse_topic_inverse} and~\ref{thm:cluster_inverse_topic_inverse} have the same document-length factor but different separation exponents. Without a cluster assumption, the inverse exponent is $2K-2$. Under separated clusters, it improves to $2q-2$, where $q$ is the largest number of topics that approach one another. For example, four topics arranged in two well-separated clusters of size two have separation factor $\Delta^2$, whereas four topics in a single cluster have factor $\Delta^6$. If all clusters are singletons, $q=1$ and the separation penalty disappears. Thus, the minimum separation $\Delta$ alone does not determine the stability of topic recovery.

The truncation in the inverse inequalities is necessary because $d_m\bigl((a^*,\Lambda^*),(\widehat a,\Lambda)\bigr) \le 2$, whereas an untruncated lower bound proportional to $\sqrt m$ may exceed this upper limit as \(m\) increases. Furthermore, the lower bound on the mean topic weights in \eqref{eq:alpha_mean_weight_floor} is necessary for the established spatial inverse stability. For instance, consider $K=2$, $a^*=(0,e_1)$, $\widehat a=(0,2e_1)$, and $\Lambda^*=\Lambda=\delta_{\big(1/(1+\epsilon),\epsilon/(1+\epsilon)\big)}$ for $\epsilon>0$. Then $W_1(G_{\widehat a},G_{a^*})=1/2$, whereas $d_1((a^*,\Lambda^*),(\widehat a,\Lambda))\le 2\epsilon/(1+\epsilon)\to0$ as $\epsilon\to0$. Hence, the existence of the inverse constant requires the mean topic weights to be strictly greater than zero. 

Finally, the constants in the established inverse inequalities depend only on $K$, the true support radius $R$, and the mean-weight lower bound $w_{\min}$, together with $C_0$ and $D_0$ under the multi-cluster condition. In particular, they are independent of the parameter dimension $d$, document length $m$, true-topic separation $\Delta$, and fitted-topic configuration $\widehat a$, including its minimum pairwise separation. The dimension independence applies to the deterministic inverse inequalities, whereas density-estimation rates may still depend on $d$ through the covering complexity of the topic parameter space, as illustrated in Proposition~\ref{prop:density}.

\section{Inverse Stability of Dirichlet Topic-Proportion Parameters}
\label{sec:learning_topic_proportions}

The preceding section establishes spatial inverse inequalities relating topic-location errors to the document-level density discrepancy. We now investigate the inverse stability of the Dirichlet parameters governing the latent topic proportions. We first derive bounds for the total concentration and individual mean topic weights, and then combine them to control the full Dirichlet parameter vector. Throughout this section, we suppose $\alpha^*,\widehat\alpha\in\mathcal A:=[\underline\alpha,\overline\alpha]^K$, where $0<\underline\alpha<\overline\alpha<\infty$. 
The compactness assumption ensures uniform positive lower bounds on the mean topic weights and transformed concentration.

\subsection{Stability of the Total Dirichlet Concentration}
\label{subsec:alpha_total_concentration_stability}

We first establish inverse stability of the total Dirichlet concentration $\alpha_0=\sum_{j=1}^K\alpha_j$ as follows
\begin{proposition}[Stability of the total concentration]
\label{prop:alpha_total_concentration_stability}
Suppose $m,K\ge2$. There exist constants $c_0,C>0$, depending only on $K$, $R$, and $\mathcal A$ such that for every $\widehat a\in(\mathbb R^d)^K$ satisfying $d_m\bigl((a^*,\alpha^*),(\widehat a,\widehat\alpha)\bigr)<c_0$, we have 
\begin{equation}
    |\widehat\alpha_0-\alpha_0^*|
    \le
    C V_{a^*,\alpha^*}^{-1}(1+\alpha_0^*)(1+\widehat\alpha_0)d_m\bigl((a^*,\alpha^*),(\widehat a,\widehat\alpha)\bigr),
    \label{eq:alpha_total_concentration_stability}
\end{equation}
where $V_{a^*,\alpha^*}
    =
    \sum_{1\le i<j\le K}
    w_i(\alpha^*)w_j(\alpha^*)
    \|a_i^*-a_j^*\|^2$  denotes the population topic variance.
The constants are independent of $d$, $m$, $\Delta$, and the fitted topic locations $\widehat a$.
\end{proposition}
The proof of the Proposition~\ref{prop:alpha_total_concentration_stability} is given at Appendix~\ref{app:alpha_direct_concentration}. The stability of the total concentration depends on the population topic variance $V_{a^*,\alpha^*}$. Without a multi-cluster condition, we have $V_{a^*,\alpha^*}\gtrsim\Delta^2$, with $V_{a^*,\alpha^*}\asymp\Delta^2$ when $\max_{i\ne j}\|a_i^*-a_j^*\|=O(\Delta)$. Thus, the stability bound in \eqref{eq:alpha_total_concentration_stability} may incur a separation penalty of order $\Delta^{-2}$. In contrast, under the multi-cluster condition with at least two clusters separated by a fixed distance $D_0>0$, we have $V_{a^*,\alpha^*}\gtrsim D_0^2$. Consequently, the total concentration admits a stability bound independent of the within-cluster separation $\Delta$, even as topics within each cluster approach one another.
\subsection{Stability of Dirichlet parameter Under Topic Matching}
\label{subsec:alpha_mean_weight_stability}

We next establish inverse stability of the individual mean topic weights $w_j(\alpha)=\alpha_j/\alpha_0$. Unlike the total concentration, recovering individual weights requires matching the corresponding true and fitted topic locations. Suppose there exists a permutation $\tau\in\mathfrak S_K$ such that
\begin{equation}\label{eq:matching_condition_1}
    \max_{j\in[K]}
    \|\widehat a_{\tau(j)}-a_j^*\|
    \le\frac{\Delta}{4}.
\end{equation}
Without a cluster condition, let $s_j=K$ for every $j\in[K]$. Under the multi-cluster condition, let $s_j=|I_\ell|$ whenever $j\in I_\ell$. The following proposition establishes the relation between the Dirichlet individual weights with the topic locations. 

\begin{proposition}[Stability of individual mean topic weights]
\label{prop:alpha_mean_weight_stability}
If there exists a permutation $\tau$ satisfying the matching condition \eqref{eq:matching_condition_1}, then, for every $m\ge1$ and $j\in[K]$ with $s_j\ge2$, we have 
\begin{equation}
|w_{\tau(j)}(\widehat\alpha)-w_j(\alpha^*)|\le C\min\left\{
    \Delta^{-(2s_j-1)}\delta_m,\,
    \Delta^{-(s_j-1)}
    \left(
    \delta_m+
    \max_{k\in[K]}
    \|\widehat a_{\tau(k)}-a_k^*\|
    \right)
    \right\},
    \label{eq:alpha_mean_weight_combined_stability}
\end{equation}
where $\delta_m := d_m\bigl((a^*,\alpha^*),(\widehat a,\widehat\alpha)\bigr)$. 
For $s_j=1$, the corresponding bound is
\begin{equation}
    |w_{\tau(j)}(\widehat\alpha)-w_j(\alpha^*)|
    \le C\delta_m.
    \label{eq:alpha_singleton_weight_stability}
\end{equation}
The constant $C>0$ depends only on $K$, $R$, and the fixed cluster parameters $C_0,D_0$ when applicable, and is independent of $d$, $m$, $\Delta$, and the fitted minimum topic separation.
\end{proposition}

Inequality~\eqref{eq:alpha_mean_weight_combined_stability} provides two complementary bounds: a density-only term of order $\Delta^{-(2s_j-1)}\delta_m$ and a location-dependent term of order $\Delta^{-(s_j-1)}\bigl(\delta_m+\max_{k\in[K]}\|\widehat a_{\tau(k)}-a_k^*\|\bigr)$. The latter yields a smaller separation penalty when the topic-location error is sufficiently small. Under the multi-cluster condition, these exponents depend on the local cluster size $s_j$ rather than $K$. In particular, for singleton clusters ($s_j=1$), the mean-weight error is bounded by $C\delta_m$, independently of $\Delta$. The proof of Proposition~\ref{prop:alpha_mean_weight_stability} is given in Appendix~\ref{app:individual_mean_weight}. 

Combining the inverse inequalities for the total concentration and individual mean topic weights yields componentwise stability of the Dirichlet parameters under topic matching.

\begin{corollary}[Componentwise Dirichlet parameter stability under topic matching]
\label{cor:alpha_coordinate_inverse_stability}
Under the assumptions of matching condition \eqref{eq:matching_condition_1}, suppose $m\ge2$ and $\delta_m := d_m\bigl((a^*,\alpha^*),(\widehat a,\widehat\alpha)\bigr)<c_0$, where $c_0$ is the constant in Proposition~\ref{prop:alpha_total_concentration_stability}. Let $\tau$ denote the matching permutation and $s_j$ the cluster size defined in Subsection~\ref{subsec:alpha_mean_weight_stability}. Then, for every $j\in[K]$ with $s_j\ge2$, we have 
\begin{equation}
    \begin{aligned}
    |\widehat\alpha_{\tau(j)}-\alpha_j^*|
    \le C\Bigg[
    V_{a^*,\alpha^*}^{-1}\delta_m
    +\min\left\{
    \Delta^{-(2s_j-1)}\delta_m,\,
    \Delta^{-(s_j-1)}
    \left(
    \delta_m+
    \max_{k\in[K]}
    \|\widehat a_{\tau(k)}-a_k^*\|
    \right)
    \right\}
    \Bigg].
    \end{aligned}
    \label{eq:alpha_coordinate_inverse_stability}
\end{equation}
For $s_j=1$, the corresponding bound is $|\widehat\alpha_{\tau(j)}-\alpha_j^*|
    \le
    C\left(V_{a^*,\alpha^*}^{-1}+1\right)\delta_m.$
The constant depends only on $K$, $R$, $\mathcal A$, and the fixed cluster parameters $C_0, D_0$ when applicable.
\end{corollary}

\subsection{Global Inverse Stability of Gaussian Admixture Parameters}
\label{subsec:alpha_joint_inverse_stability}

The preceding bounds require topic matching to align the individual Dirichlet coordinates. We next establish a global inverse inequality that remains valid for arbitrary fitted topic configurations. For any fitted topic vector $\widehat a$, let $\tau^*$ denote an optimal assignment attaining $W_1(G_{a^*},G_{\widehat a})$. We use the same permutation to align the fitted Dirichlet coordinates, writing $\widehat\alpha^{\tau^*}:=(\widehat\alpha_{\tau^*(1)},\ldots,\widehat\alpha_{\tau^*(K)})$.

\begin{theorem}[Global Inverse Stability of Gaussian Admixture Parameters]
\label{thm:alpha_joint_inverse_stability}
Suppose $K\ge2$. Let $q=K$ without a cluster condition, or $q=\max_{\ell\in[L]}|I_\ell|$ under the multi-cluster condition. Then there exists a constant $c_G>0$ such that, for every $\widehat a\in(\mathbb R^d)^K$ and $m\ge2$,
\begin{equation}\label{eq:joint_inverse_dirichlet}
    \delta_m
    \ge c_G\Bigg(
    1\wedge\Big\{
    \sqrt m\,\Delta^{2q-2}
    W_1(G_{\widehat a},G_{a^*})+
    \Delta^{2q-1}
    \|\widehat\alpha^{\tau^*}-\alpha^*\|_1
    \Big\}
    \Bigg).
\end{equation}
The constant $c_G$ depends only on $K$, $R$, $\mathcal A$, and the fixed cluster parameters $C_0,D_0$ when applicable. In particular, it is independent of $d$, $m$, $\Delta$, and the minimum separation among fitted topic locations.
\end{theorem}
The proofs for Corollary~\ref{cor:alpha_coordinate_inverse_stability} and Theorem~\ref{thm:alpha_joint_inverse_stability} are given in Appendix~\ref{app:inverse_bound_dirichlet_param}. When $\delta_m<c_G$, Theorem~\ref{thm:alpha_joint_inverse_stability} implies $\|\widehat\alpha^{\tau^*}-\alpha^*\|_1
    \le
    c_G\Delta^{-(2q-1)}\delta_m.$ Thus, the full Dirichlet parameter vector admits a global stability bound without requiring one-to-one topic matching. Under the multi-cluster condition, the separation exponent is determined by the largest cluster size $q$ rather than the total number of topics $K$.

\section{Parameter Estimation Rates and Information Scale}
\label{sec:parameter_estimation_rates}

\subsection{Finite-Sample Parameter Estimation Rates}
\label{subsec:alpha_joint_estimation_rates}

We now derive finite-sample convergence rates for the
joint estimator $(\widehat a,\widehat\alpha)$ by combining
the density estimation guarantee established in
Subsection~\ref{subsec:density_estimation} with the deterministic
inverse inequalities established in Sections~\ref{sec:topic_separation_inverse_stability} and~\ref{sec:learning_topic_proportions}. Recall that, for any $\eta\in(0,1)$, the Gaussian admixture density estimation
result guarantees
\begin{equation}
    \mathbb P\left(
    d_m\bigl((a^*,\alpha^*),
    (\widehat a,\widehat\alpha)\bigr)
    \le\varepsilon_{n,m,d}(\eta)
    \right)
    \ge1-\eta,
    \label{eq:alpha_joint_density_event}
\end{equation}
where $\varepsilon_{n,m,d}(\eta) := C \sqrt{ \dfrac{ Kd\log(2+nmd) + K\log(2+n) +\log(2/\eta)}{n}}.$
Consequently, on the event in
\eqref{eq:alpha_joint_density_event}, the inverse
inequalities from Sections~\ref{sec:topic_separation_inverse_stability} and~\ref{sec:learning_topic_proportions} apply whenever
$\varepsilon_{n,m,d}(\eta)$ is sufficiently small. Let $q=K$ in the absence of a cluster condition, and $q=\max_{\ell\in[L]}|I_\ell|$ under the multi-cluster
condition.
\begin{theorem}[Joint parameter convergence]
\label{thm:alpha_joint_convergence}
Let $\eta\in(0,1)$ and suppose $m\ge2$.
If $\varepsilon_{n,m,d}(\eta)<c_G$, then, with probability
at least $1-\eta$, we have 
\begin{align*}
    W_1(G_{a^*},G_{\widehat a})
    \le
    \frac{\varepsilon_{n,m,d}(\eta)}
    {c_G \sqrt m\,\Delta^{2q-2}}, \qquad 
    \|\widehat\alpha^{\tau_*}-\alpha^*\|_1
    \le \frac{ \varepsilon_{n,m,d}(\eta)}{c_G\Delta^{2q-1}},
\end{align*}
where $\tau_*$ is an optimal assignment attaining
$W_1(G_{a^*},G_{\widehat a})$. The constant $c_G$ depends only on $K$, $R$, $\mathcal A$,
and the fixed cluster parameters $C_0, D_0$ when applicable.
\end{theorem}
Theorem~\ref{thm:alpha_joint_convergence} follows directly
from the density convergence guarantee and the inverse
inequalities established in Sections~\ref{sec:topic_separation_inverse_stability} and~\ref{sec:learning_topic_proportions}. The dependence on the minimum separation $\Delta$ quantifies the geometric conditioning of joint parameter recovery. Thus, the conditioning of topic-location recovery and individual Dirichlet parameter recovery is governed by the respective separation exponents $2q-2$ and $2q-1$. Consequently, as $\Delta\to0$, the recovery of individual Dirichlet parameters becomes more sensitive to distributional discrepancies than that of topic locations, incurring an additional factor of $\Delta^{-1}$ in the inverse bounds.

If the density estimation error is sufficiently small such that $\varepsilon_{n,m,d}(\eta) < \dfrac{c_G}{4K}\sqrt m\,\Delta^{2q-1}$, then the global inverse inequality yields
\[
    \max_{j\in[K]}
    \|\widehat a_{\tau_*(j)}-a_j^*\|
    \le K W_1(G_{a^*},G_{\widehat a})
    \le
    \frac{K\varepsilon_{n,m,d}(\eta)}
    {c_G\sqrt m\,\Delta^{2q-2}}
    <\frac{\Delta}{4}.
\]
Consequently, the fitted topic locations satisfy the matching condition, allowing us to apply the inverse inequalities Proposition~\ref{prop:alpha_mean_weight_stability} or Corollary~\ref{cor:alpha_coordinate_inverse_stability} to derive sharper componentwise estimation rates for the Dirichlet parameters.

\subsection{Information Scales}
\label{subsec:alpha_lower_benchmarks}

The preceding estimation results reveal distinct information
scales for recovering the topic locations and the Dirichlet
parameters. In this section, we provide an asymptotic characterization of this distinction by investigating how the available information evolves as the number of documents $n$ and the document length $m$ increase. Suppose that the established density estimation
bound satisfies $\varepsilon_{n,m,d}(\eta)=\widetilde O_{\mathbb{P}}(n^{-1/2})$,  with the $\log(nmd)$ factor omitted.
For a fixed topic configuration with pairwise distinct locations,
all separation-dependent factors $\Delta$ in 
Theorem~\ref{thm:alpha_joint_convergence} are constants.
Consequently, the topic locations admit the estimation rate $W_1(G_{a^*},G_{\widehat a})
    =\widetilde O_{\mathbb P}\bigl((nm)^{-1/2}\bigr)$,
whereas the Dirichlet parameters satisfy $\|\widehat\alpha^{\tau_*}-\alpha^*\|_1
    =\widetilde O_{\mathbb P}(n^{-1/2}).$ Here,
$\widetilde O_{\mathbb P}$ suppresses the logarithmic factors
inherited from the density estimation bound. 

This distinction follows from the hierarchical sampling
structure. Each document shares a latent topic-proportion vector across $m$ observations, yielding an additional $\sqrt m$ factor in the inverse inequality.
In contrast, each independent document contributes only
one draw from the population distribution of the latent
topic proportions. Therefore, the information available
for estimating the Dirichlet parameters is governed
by the number of independent documents $n$, rather than
the total number of observations $nm$. Hence, increasing $m$
improves topic-location recovery but does not yield a
corresponding $m^{-1/2}$ improvement in the estimation
of the Dirichlet parameters.

We next establish that the $n^{-1/2}$ estimation scale
for the Dirichlet parameters cannot generally be
improved by increasing the document length.

\begin{proposition}[Document-count lower bound]
\label{prop:alpha_document_lower_bound}
Fix a bounded true topic $a^*$ with pairwise
distinct locations and let $\alpha^0$ belong to the
interior of $\mathcal A$. There exist constants
$c,c'>0$ such that, for every $m\ge1$ and all
sufficiently large $n$, one can choose
$\alpha^1\in\mathcal A$ satisfying
$\|\alpha^1-\alpha^0\|_2=c/\sqrt n$ and
\begin{equation}
    \inf_{\widehat\alpha}
    \max_{\nu\in\{0,1\}}
    \mathbb E_{a^*,\alpha^\nu}
    \|\widehat\alpha-\alpha^\nu\|_2
    \ge
    \frac{c'}{\sqrt n}.
    \label{eq:alpha_document_count_lower_bound}
\end{equation}
The infimum is taken over all estimators based on the
$n$ observed documents, including estimators given
the true topic locations. The constants are independent
of $m$.
\end{proposition}
More generally, the same $n^{-1/2}$ lower scale applies to any differentiable, nonconstant functional $T(\alpha)$ under suitable local perturbations. Specifically, for an interior point $\alpha^0\in\mathcal A$, consider local alternatives $\alpha^1=\alpha^0+hv/\sqrt n$, where $v\in\mathbb R^K$ satisfies $\nabla T(\alpha^0)^\top v\neq0$ and $h>0$ is sufficiently small. Then, we have
$|T(\alpha^1)-T(\alpha^0)|\asymp n^{-1/2},$
and the corresponding two-point lower bound yields
\[
\inf_{\widehat T}\max_{\nu\in\{0,1\}}
\mathbb E_{a^*,\alpha^\nu}
\left|\widehat T-T(\alpha^\nu)\right|
\ge \frac{c_T}{\sqrt n},
\]
for any $m\ge2$. This applies, in particular, to the total concentration $T(\alpha)=\alpha_0=\sum_{j=1}^K\alpha_j$ and each mean-weight functional $T(\alpha)=w_j(\alpha)=\alpha_j/\alpha_0$, since their gradients are nonzero for $K\ge2$. Although the total concentration is not identifiable when $m=1$, identifiability is restored for $m\ge2$ without improving the $n^{-1/2}$ lower scale. The proof is given in Appendix~\ref{app:alpha_document_lower_bound}.

The information limitation for the Dirichlet
parameters can also be understood through the
limiting document-level distribution as $m\to\infty$.

\begin{theorem}[Long-document limit]
\label{thm:alpha_long_document_limit}
Fix $K\ge2$, positive Dirichlet parameters
$\alpha^*,\widehat\alpha$, and a true topic vector
$a^*$ with pairwise distinct locations.
\begin{enumerate}[i)]
    \item If $G_{a^*}\ne G_{\widehat a}$, then
\begin{equation}
    \lim_{m\to\infty}
    d_m\bigl(
    (a^*,\alpha^*),
    (\widehat a,\widehat\alpha)
    \bigr)
    =2.
    \label{eq:alpha_long_document_different_supports}
\end{equation}
    \item If $G_{a^*}=G_{\widehat a}$, let $\tau$ be a
permutation satisfying
$\widehat a_{\tau(j)}=a_j^*$ for every $j\in[K]$.
Then
\begin{equation}
    \begin{aligned}
    &\lim_{m\to\infty}
    d_m\bigl(
    (a^*,\alpha^*),
    (\widehat a,\widehat\alpha)
    \bigr)=
    \bigl\|
    \operatorname{Dir}(\alpha^*)
    -
    \operatorname{Dir}(\widehat\alpha^\tau)
    \bigr\|_1
    <2,
    \end{aligned}
    \label{eq:alpha_long_document_same_support}
\end{equation}
and this limit is zero if and only if
$\widehat\alpha^\tau=\alpha^*$.
\end{enumerate}
\end{theorem}
Theorem~\ref{thm:alpha_long_document_limit} characterizes the limiting document-level discrepancy as $m\to\infty$, where the proof is given at Appendix~\ref{app:long_document_limit}. Consequently, distinct topic supports satisfy $\lim_{m\to\infty}d_m=2$, whereas for coinciding supports, the limiting discrepancy is given by $\|\operatorname{Dir}(\alpha^*)-\operatorname{Dir}(\widehat\alpha^{\tau_*})\|_1$, which is independent of $m$. Moreover, for fixed topic locations $a^*$, Lemma~\ref{lem:joint_relative_entropy} gives
\[
\operatorname{KL}\left(
P_{a^*,\alpha^0}^{(m)}
\,\middle\|\,
P_{a^*,\alpha^1}^{(m)}
\right)
\le
\operatorname{KL}\left(
\operatorname{Dir}(\alpha^0)
\,\middle\|\,
\operatorname{Dir}(\alpha^1)
\right),\forall \,  m\ge1.
\]
Consequently, even as $m\to\infty$, the information about Dirichlet parameter $\alpha$ contained in $n$ independent documents cannot exceed that obtained from $n$ independent draws from $\operatorname{Dir}(\alpha)$.

\subsection{Fisher Information for Joint Parameters}
\label{subsec:alpha_information_scales}

We further examine the two information scales using the Fisher information of the joint model. Let $\psi_1$ denote the trigamma function. The Fisher information about $\alpha$ carried by a single draw $\Pi\sim\mathrm{Dir}(\alpha)$ is 
\begin{equation}
    \mathcal I_D(\alpha)
    :=
    \operatorname{diag}
    \bigl(\psi_1(\alpha_1),\ldots,\psi_1(\alpha_K)\bigr)
    -
    \psi_1(\alpha_0)\boldsymbol 1\boldsymbol 1^\top.
    \label{eq:alpha_dirichlet_information}
\end{equation}
For $K\ge2$ and $\alpha\in(0,\infty)^K$, this matrix
is positive definite.

\begin{theorem}[Efficient information for joint parameters]
\label{thm:alpha_two_information_scales}
Suppose $K\ge2$, $a^*\in B_d(R)^K$ has pairwise distinct locations, and $\alpha^*\in(0,\infty)^K$. For every $m\ge2$, the joint model $p_{a^*, \alpha^*}^{(m)}(X_{1:m})$ is differentiable in quadratic mean, with a positive definite Fisher information matrix
\[
\mathcal I_m=
\begin{pmatrix}
\mathcal I_{aa,m} & \mathcal I_{a\alpha,m}\\
\mathcal I_{\alpha a,m} & \mathcal I_{\alpha\alpha,m}
\end{pmatrix}
\succ0.
\]
Here, all information matrices are evaluated at $(a^*,\alpha^*)$.
Define the efficient Fisher information matrices for the topic locations and Dirichlet parameters, respectively, by the Schur complements
\[
\begin{aligned}
\mathcal I_{a\mid\alpha,m}
&:=
\mathcal I_{aa,m}
-\mathcal I_{a\alpha,m}
\mathcal I_{\alpha\alpha,m}^{-1}
\mathcal I_{\alpha a,m},\\
\mathcal I_{\alpha\mid a,m}
&:=
\mathcal I_{\alpha\alpha,m}
-\mathcal I_{\alpha a,m}
\mathcal I_{aa,m}^{-1}
\mathcal I_{a\alpha,m}.
\end{aligned}
\]
Then the following statements hold.

\begin{enumerate}[(i)]
    \item For every $u=(u_1,\ldots,u_K)\in(\mathbb R^d)^K$, we have 
    \begin{equation}
    c(K,R)m
    \left(
    \sum_{j=1}^K
    w_j(\alpha^*)
    \prod_{k\ne j}
    \|a_j^*-a_k^*\|^2
    \|u_j\|
    \right)^2\le
    u^\top\mathcal I_{a\mid\alpha,m}u
    \le
    m\sum_{j=1}^K
    w_j(\alpha^*)\|u_j\|^2.
    \label{eq:alpha_efficient_location_information}
    \end{equation}

    \item The efficient Fisher information for the Dirichlet parameters satisfies
    \begin{equation}
    0\prec
    \mathcal I_{\alpha\mid a,m}
    \preceq
    \mathcal I_{\alpha\alpha,m}
    \preceq
    \mathcal I_D(\alpha^*).
    \label{eq:alpha_information_ceiling}
    \end{equation}

    \item When $m\to \infty$, we have 
    \begin{equation}
    \lim_{m\to\infty}
    \mathcal I_{\alpha\mid a,m}
    =
    \mathcal I_D(\alpha^*).
    \label{eq:alpha_efficient_information_limit}
    \end{equation}
\end{enumerate}
For $m=1$, the joint Fisher information matrix is singular, with $(0,\alpha^*)$ belonging to its null space, corresponding to the nonidentifiability of the total Dirichlet concentration.
\end{theorem}
Theorem~\ref{thm:alpha_two_information_scales} establishes distinct Fisher information scales for the topic locations and Dirichlet parameters, where the proof is given in Appendix~\ref{app:fisher}. Since $\prod_{k\ne j}\|a_j^*-a_k^*\|^2\ge\Delta^{2K-2}$, inequality~\eqref{eq:alpha_efficient_location_information} implies that 
\begin{equation}
\begin{aligned}
c(K,R)m\Delta^{4K-4}
\left(\min_{j\in[K]}w_j(\alpha^*)\right)^2
\|u\|^2\le
u^\top\mathcal I_{a\mid\alpha,m}u
\le m\|u\|^2.
\end{aligned}
\label{eq:alpha_location_information_scale}
\end{equation}
Consequently, for fixed $a^*$ with $\Delta>0$ and fixed $\alpha^*$, the efficient Fisher information for the topic locations is of order $m$. By contrast, \eqref{eq:alpha_information_ceiling} and \eqref{eq:alpha_efficient_information_limit} imply
$$
0\prec\mathcal I_{\alpha\mid a,m}
\preceq\mathcal I_D(\alpha^*),
\qquad
\lim_{m\to\infty}
\mathcal I_{\alpha\mid a,m}
=\mathcal I_D(\alpha^*).$$
Thus, the efficient information for $\alpha^*$ remains uniformly bounded in $m$ and converges to the Fisher information of one directly observed Dirichlet vector, even when the topic locations are unknown.

For $n$ independent documents, the corresponding efficient Fisher information matrices are $n\mathcal I_{a\mid\alpha,m}$ and $n\mathcal I_{\alpha\mid a,m}$. Therefore, for fixed pairwise distinct topic locations and fixed positive Dirichlet parameters, the two parameters have information scales $nm$ and $n$, respectively. These correspond to the local parametric estimation scales $(nm)^{-1/2}$ and $n^{-1/2}$, 
consistent with the estimation bounds established in the preceding sections.

The location-information lower bound in \eqref{eq:alpha_location_information_scale} depends explicitly on $\Delta^{4K-4}$ and therefore does not provide a uniform positive lower bound as $\Delta\to0$. In particular, the information-scale characterization is established for fixed separated topic configurations and does not imply uniform $(nm)^{-1/2}$ convergence over configurations with vanishing topic separations.

\section{Minimax Lower Bound for Topic Separation}
\label{sec:minimax-optimality}

The preceding sections establish inverse inequalities, estimation upper bounds, and Fisher-information results for topic locations and Dirichlet parameters. In particular, when $\delta_m=d_m\big((a^*,\alpha^*),(\widehat a,\widehat\alpha)\big)$ is sufficiently small, the inverse inequalities yield
\[
W_1(G_{\widehat a},G_{a^*})\lesssim\frac{\delta_m}{\sqrt m\,\Delta^{2q-2}},
\qquad
\|\widehat\alpha^{\tau^*}-\alpha^*\|_1\lesssim\frac{\delta_m}{\Delta^{2q-1}}.
\]
These bounds indicate that, in the topic collision case, where $\Delta$ is sufficiently small, the separation exponents $2q-2$ and $2q-1$ can substantially deteriorate the estimation rates. In this section, we establish minimax lower bounds that demonstrate the sharpness of these exponents and characterize the statistical difficulty of recovering topic locations and Dirichlet parameters under topic collisions.

For a parameter class $\Theta$, a target functional
$T(a,\alpha)$, and a nonnegative loss function
$\mathcal L$, define the minimax risk
\begin{equation}
\mathfrak R_{n,m}(\Theta,\mathcal L)
:=
\inf_{\widehat T}
\sup_{(a,\alpha)\in\Theta}
\mathbb E_{a,\alpha}
\left[
\mathcal L\big(\widehat T,T(a,\alpha)\big)
\right],
\label{eq:minimax-risk-definition}
\end{equation}
where the infimum is taken over all measurable
estimators based on $n$ independent documents,
each containing $m$ observations.

The minimax lower bounds are derived using the
P\'olya-urn representation of the Dirichlet
admixture model. Let $\mathcal P_m$ denote
the random partition of $[m]$ induced by this
representation, with concentration parameter
$\alpha_0$. For each integer $r\ge1$, define
the expected $r$-th block-size moment
\begin{equation}
\begin{aligned}
L_{m,r}(\alpha_0)
:=
\mathbb E_{\alpha_0}
\left[
\sum_{B\in\mathcal P_m}|B|^r
\right]=
\sum_{\ell=1}^{\min(r,m)}
\left\{\begin{matrix}r\\\ell\end{matrix}\right\}
(m)_{\ell\downarrow}
\frac{(\ell-1)!}
{(\alpha_0+1)_{\ell-1\uparrow}}.
\end{aligned}
\label{eq:minimax-block-factors}
\end{equation}
Here the braces denote Stirling numbers of the
second kind, while $(\cdot)_{\ell\downarrow}$
and $(\cdot)_{\ell\uparrow}$ denote falling
and rising factorials, respectively.
In particular, $L_{m,1}(\alpha_0)=m$, and
for each fixed $r\ge1$ and $\alpha_0$
in a compact subset of $(0,\infty)$,
\[
L_{m,r}(\alpha_0)\asymp m^r.
\]
The P\'olya-urn construction and the combinatorial
identity in \eqref{eq:minimax-block-factors} are
established in Appendix~\ref{app:minimax-polya}. 

We establish minimax lower bounds for estimating topic locations and Dirichlet parameters considering both arbitrary topic configurations and the multi-cluster setting. In particular, we characterize the dependence of these lower bounds on the topic separation $\Delta$, while retaining explicit dependence on the document length $m$. The bounds are obtained by constructing local perturbations within the full parameter space.

\begin{theorem}[Minimax lower bounds for topic locations and Dirichlet mean weights]
\label{thm:minimax-local-lower}
Suppose $K\ge2$. We take $q=K$ for arbitrary topic configurations and let $q$ denote the maximum cluster size in the multi-cluster setting. There exists a sub parameter space 
$\Theta_{\alpha_0}\subset B_d(R)^K\times\mathcal A$, with total
Dirichlet concentration fixed at $\widehat \alpha_0 =\alpha_0$, such that
the following minimax lower bounds hold uniformly over
$n,m\ge1$.
\begin{enumerate}[i)]
    \item For the topic locations,
\begin{equation}
\mathfrak R_{n,m}(\Theta_{\alpha_0},W_1)
\ge
c\Delta\min\left\{
1,\,
\frac{e^{-Cm\Delta^2}}
{\sqrt{nL_{m,2q-1}(\alpha_0)}
\,\Delta^{2q-1}}
\right\},
\label{eq:minimax-local-location-unknown}
\end{equation}
where $W_1 := W_1(G_{\widehat a}, G_{a})$ denotes the Wasserstein distance between
the estimated and true uniform topic-support measures.
\item For the Dirichlet mean weights,
\begin{equation}
\mathfrak R_{n,m}
\left(\Theta_{\alpha_0},\|w(\widehat\alpha^{\tau^*})-w(\alpha)\|_1\right)
\ge
c\min\left\{
1,
\frac{e^{-Cm\Delta^2}}
{\sqrt{nL_{m,2q-1}(\alpha_0)}
\,\Delta^{2q-1}}
\right\},
\label{eq:minimax-local-weights-moving}
\end{equation}
where $\tau^*$ denotes the location-based topic matching that minimizing the Wasserstein distance. 
\end{enumerate}
The constants
$c,C>0$ depend only on $R$, $K$, $\mathcal{A}$ and cluster
parameters and are independent of $n$, $m$, and $\Delta$.
\end{theorem}
The proof of Theorem~\ref{thm:minimax-local-lower} is provided in Appendix~\ref{app:minimax-local-lower-bounds}. The lower bounds are established by restricting the full parameter space $B_d(R)^K \times \mathcal{A}$ to suitable local paramater space $\Theta_{\alpha_0}$ in which both topic locations and Dirichlet mean weights are perturbed while the total concentration remains fixed. In $\Theta_{\alpha_0}$, since $\widehat \alpha^{\tau^*} - \alpha = \alpha_0(w(\widehat \alpha^{\tau^*} ) - w(\alpha))$, we also obtain that 
\begin{equation}
\mathfrak R_{n,m}
\left(\Theta_{\alpha_0},\|\widehat \alpha^{\tau^*} - \alpha\|_1\right)
\ge
c\min\left\{
1,
\frac{e^{-Cm\Delta^2}}
{\sqrt{nL_{m,2q-1}(\alpha_0)}
\,\Delta^{2q-1}}
\right\}.
\end{equation}
Now,
for bounded $m$ and $\Delta\to 0$ is sufficiently small, the factors $L_{m,2q-1}(\alpha_0)$ and $e^{-Cm\Delta^2}$ are bounded independently of $\Delta$. Together with $\Theta_{\alpha_0} \subset B_d(R)^K \times \mathcal{A}$, Theorem~\ref{thm:minimax-local-lower} implies
\[
\begin{aligned}
\mathfrak R_{n,m}\left(B_d(R)^K\times\mathcal A,W_1\right) \ge \mathfrak R_{n,m}\left(\Theta_{\alpha_0},W_1\right)
&\gtrsim\min\left\{\Delta,n^{-1/2}\Delta^{-(2q-2)}\right\},\\
\mathfrak R_{n,m}\left(B_d(R)^K\times\mathcal A,\|\widehat\alpha^{\tau_*}-\alpha\|_1\right) \ge \mathfrak R_{n,m}\left(\Theta_{\alpha_0},\|\widehat\alpha^{\tau_*}-\alpha\|_1\right)
&\gtrsim\min\left\{1,n^{-1/2}\Delta^{-(2q-1)}\right\}.
\end{aligned}
\]
These bounds recover the separation exponents $2q-2$ and $2q-1$ for topic locations and Dirichlet parameters, respectively, consistent with the inverse stability bounds established in Theorem~\ref{thm:alpha_joint_inverse_stability}. Although the minimax risks are taken over the full parameter space, the lower bounds are established through specific local perturbations with prescribed geometric configurations. They therefore characterize worst-case statistical obstructions associated with topic collisions, rather than the estimation difficulty at every parameter configuration. 
\section{Empirical Analysis}
\label{sec:numerical_experiments}

In this section, we perform numerical experiments to empirically demonstrate our theoretical results on the recovery of topic locations and Dirichlet parameters, and on how the estimation errors depend on the number of documents $n$, the document length $m$, and the topic separation $\Delta$.

\noindent\textbf{Data generation and setup.}
We generate $n$ independent documents of length $m$ from the Gaussian admixture model~\eqref{eq:gaussian_admixture_model} with $d=2$ and $K=4$ topics. We consider two topic configurations with minimum separation $\Delta$. In the Arbitrary Regime, the four topics form a square of side length $\Delta$, with $q=K=4$. In the Multi-Cluster Regime, they form two well-separated clusters with within-cluster separation $\Delta$, yielding $q=2$. Detailed data generation procedures, parameter configurations, and experimental settings are provided in Appendix~\ref{app:experimental_setup}.

\noindent\textbf{Training procedure.}
The topic locations and Dirichlet parameter are estimated jointly by maximum likelihood. In the Multi-Cluster Regime, we exploit the separation between topic clusters to approximately factorize the likelihood, with negligible cluster misclassification error, and optimize it using L-BFGS-B~\citep{byrd1995limited}. In the Arbitrary Regime, we employ stochastic approximation EM (SAEM)~\citep{delyon1999convergence}. All procedures are initialized near the ground-truth parameters to examine local estimation behavior. We report the mean errors $W_1(G_{\widehat a_n},G_{a^*})$ and $\|\widehat\alpha_n^{\tau^*}-\alpha^*\|_1$ over independent replications, where $\tau^*$ is the optimal assignment. Full implementation details are deferred to Appendix~\ref{app:exp_mle}.

\begin{figure}[t]
    \centering
    \captionsetup[subfigure]{justification=centering}
    \begin{subfigure}[t]{0.35\textwidth}
        \centering
        \includegraphics[width=\linewidth]{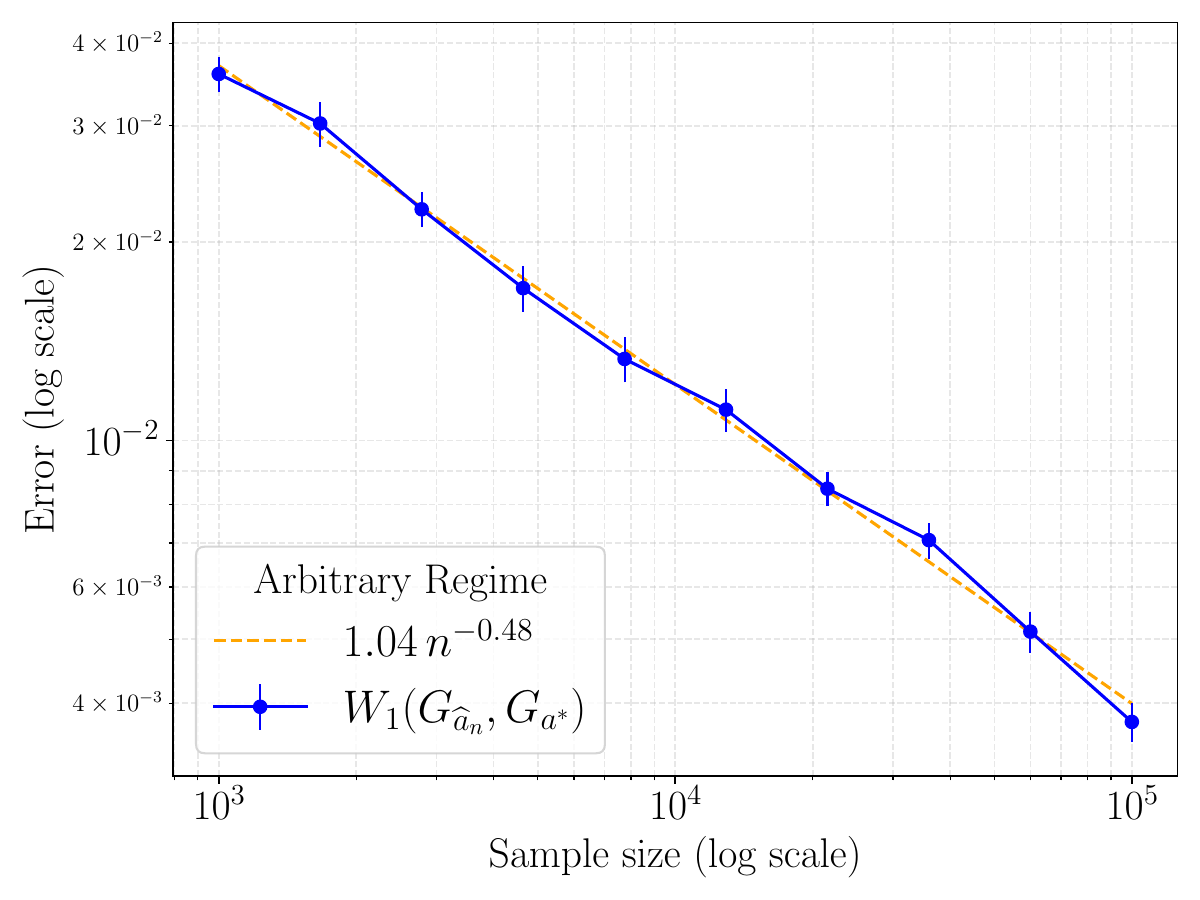}
        \caption{Topic location error versus $n$}
        \label{fig:arbitrary_W1_n}
    \end{subfigure}
    \begin{subfigure}[t]{0.35\textwidth}
        \centering
        \includegraphics[width=\linewidth]{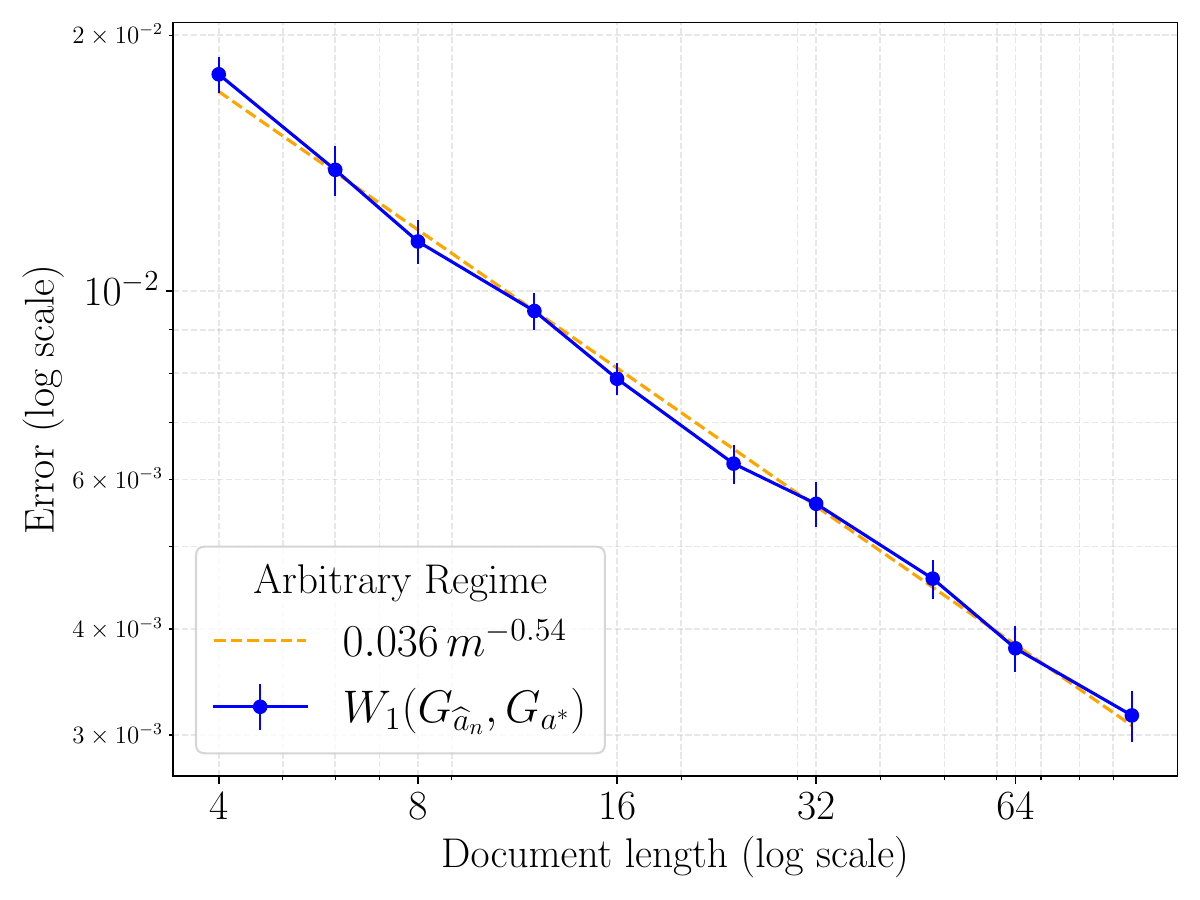}
        \caption{Topic location error versus $m$}
        \label{fig:arbitrary_W1_m}
    \end{subfigure}
    \begin{subfigure}[t]{0.35\textwidth}
        \centering
        \includegraphics[width=\linewidth]{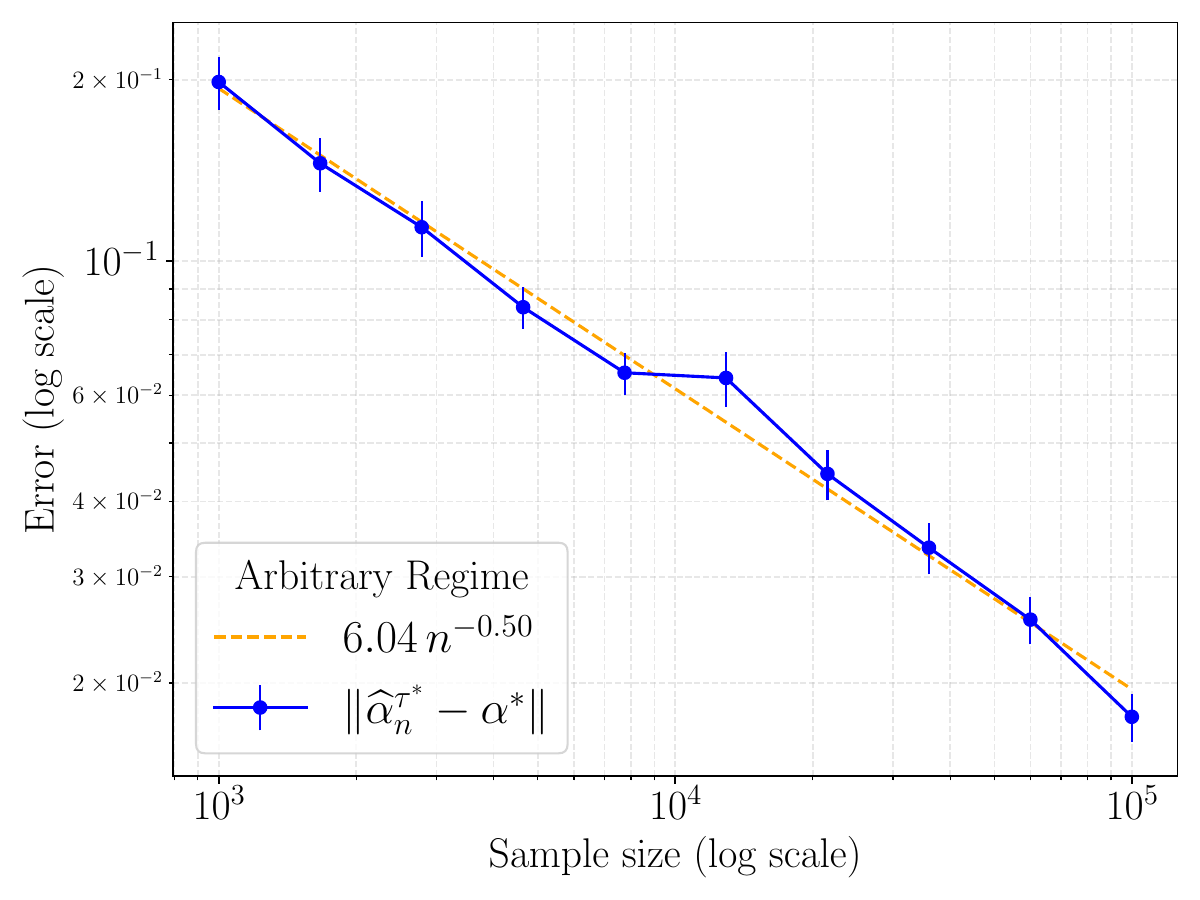}
        \caption{Dirichlet parameter error versus $n$}
        \label{fig:arbitrary_alpha_n}
    \end{subfigure}
    \begin{subfigure}[t]{0.35\textwidth}
        \centering
        \includegraphics[width=\linewidth]{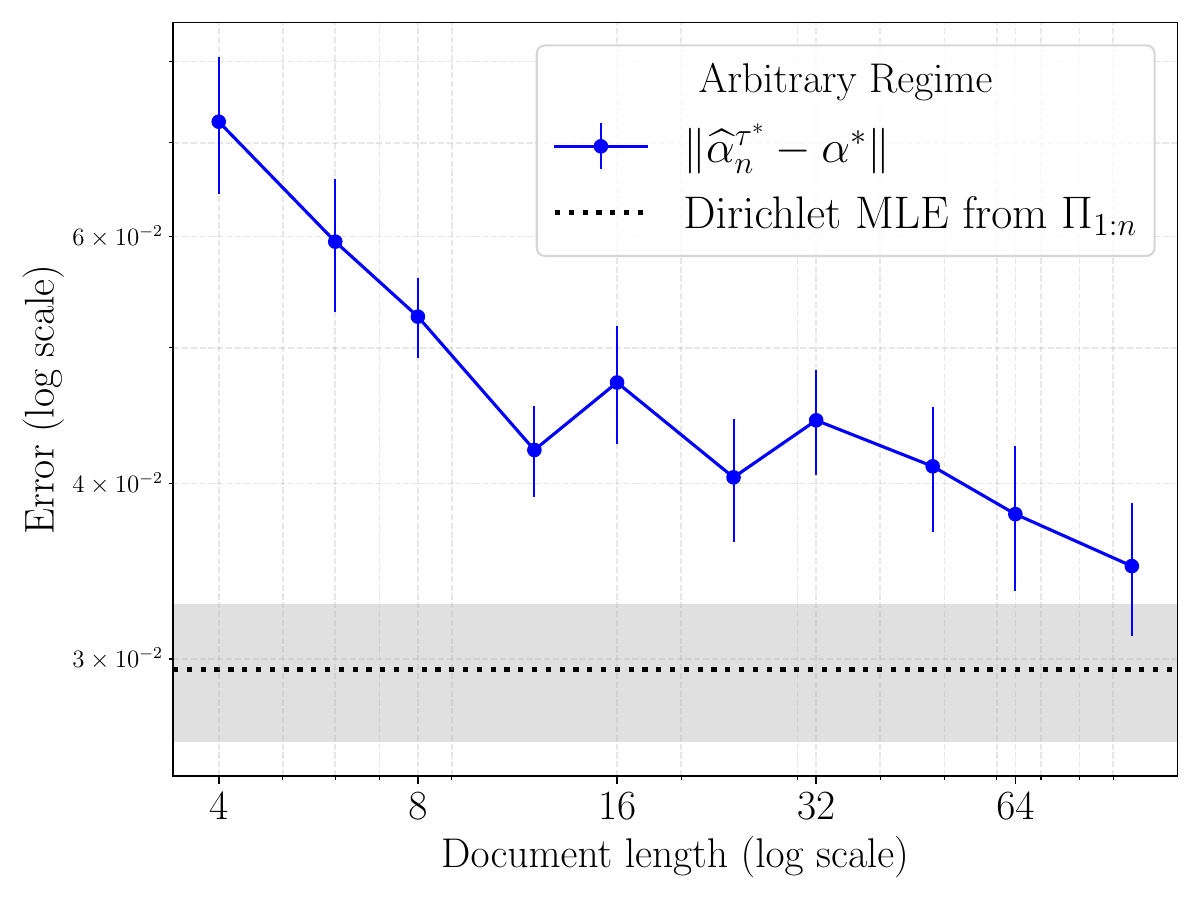}
        \caption{Dirichlet parameter error versus $m$}
        \label{fig:arbitrary_alpha_m}
    \end{subfigure}
    \caption{Log-log plots of empirical convergence in the Arbitrary Regime. The top and bottom rows show topic location and Dirichlet parameter errors, respectively. The left column varies $n$ ($m=16$, $\Delta=2$), while the right column varies $m$ ($n=10^4$, $\Delta=3$). Dashed lines indicate power-law fits, and error bars represent standard error. The dotted line in (d) indicates the estimation error of the Dirichlet MLE based on the latent proportions $\Pi_1,\ldots,\Pi_n$.}
    \label{fig:numerical_arbitrary}
\end{figure}

\begin{figure}[t]
    \centering
    \captionsetup[subfigure]{justification=centering}
    \begin{subfigure}[t]{0.32\textwidth}
        \centering
        \includegraphics[width=\linewidth]{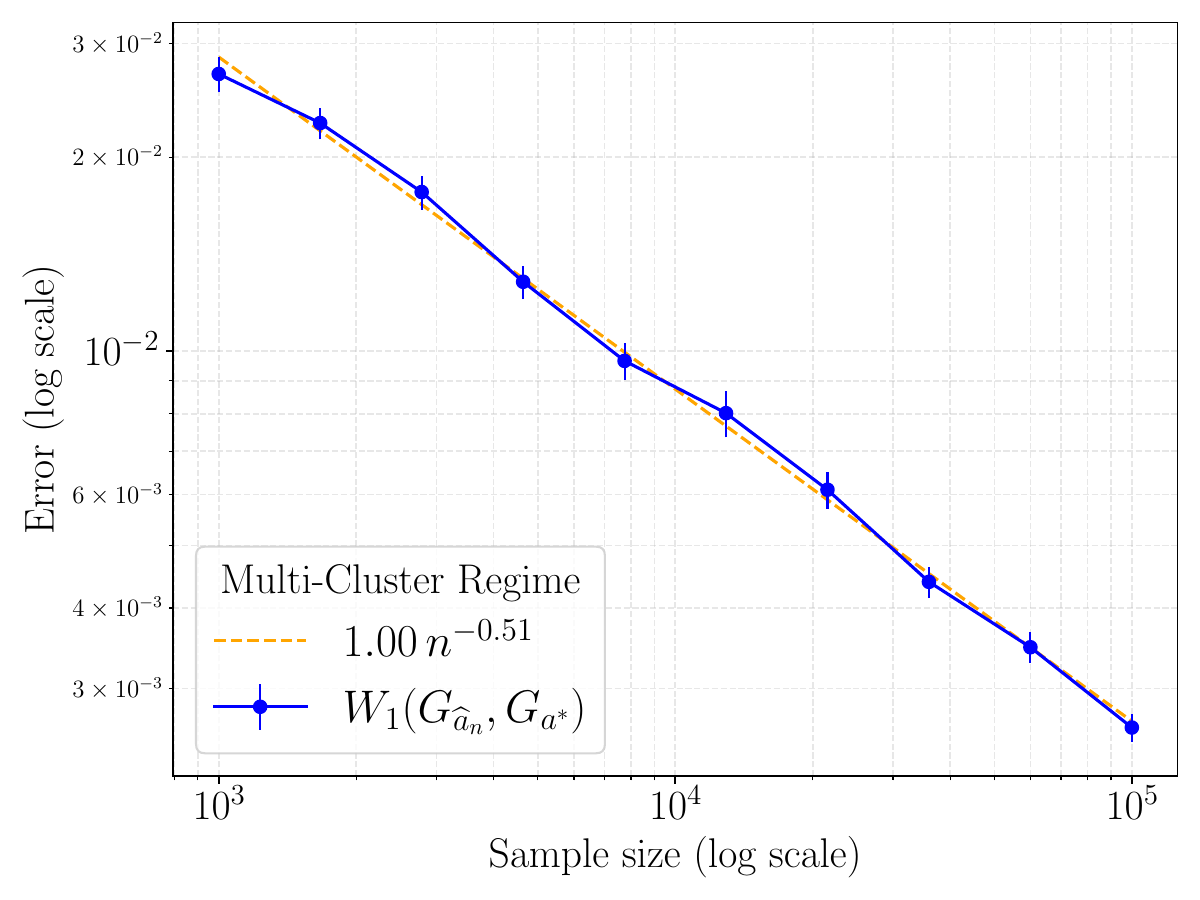}
        \caption{Topic location error versus $n$}
        \label{fig:multicluster_W1_n}
    \end{subfigure}
    \hfill
    \begin{subfigure}[t]{0.32\textwidth}
        \centering
        \includegraphics[width=\linewidth]{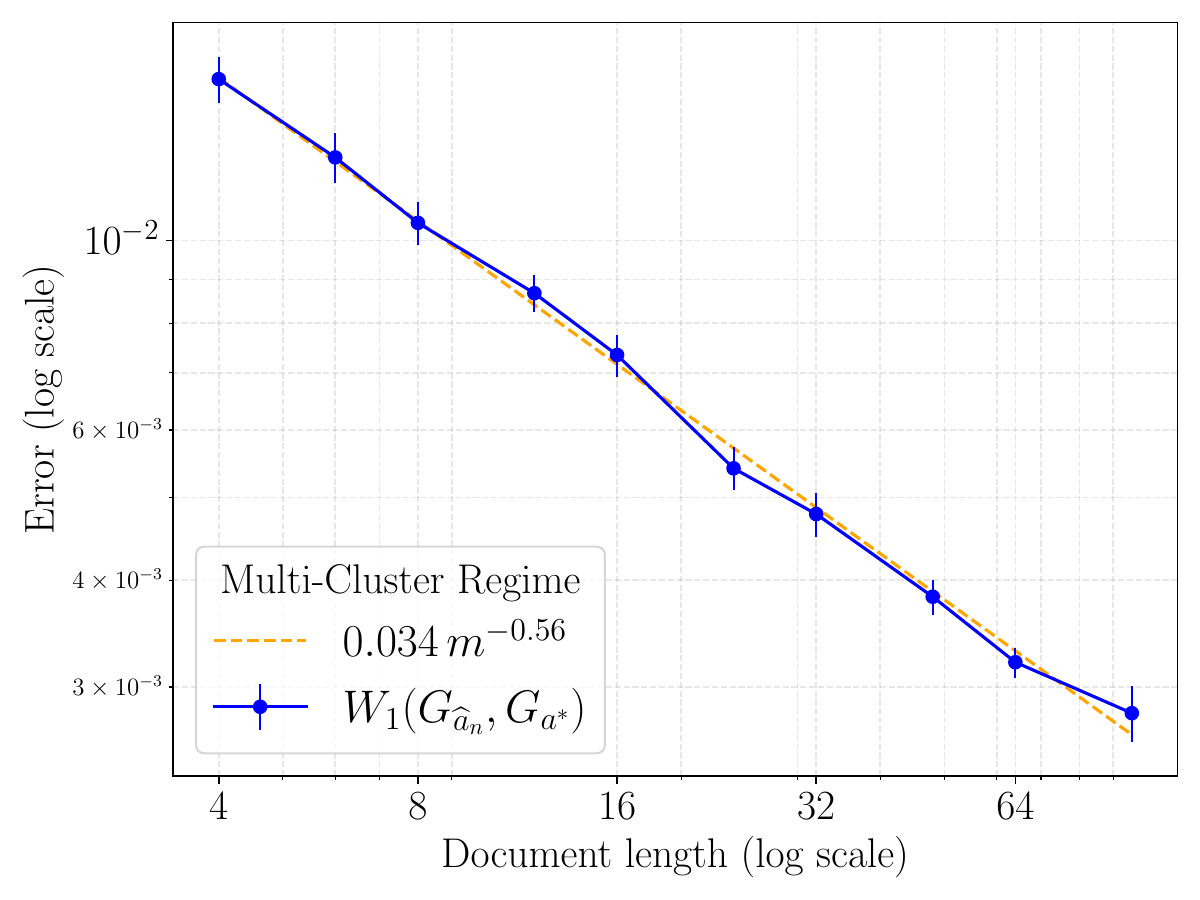}
        \caption{Topic location error versus $m$}
        \label{fig:multicluster_W1_m}
    \end{subfigure}
    \hfill
    \begin{subfigure}[t]{0.32\textwidth}
        \centering
        \includegraphics[width=\linewidth]{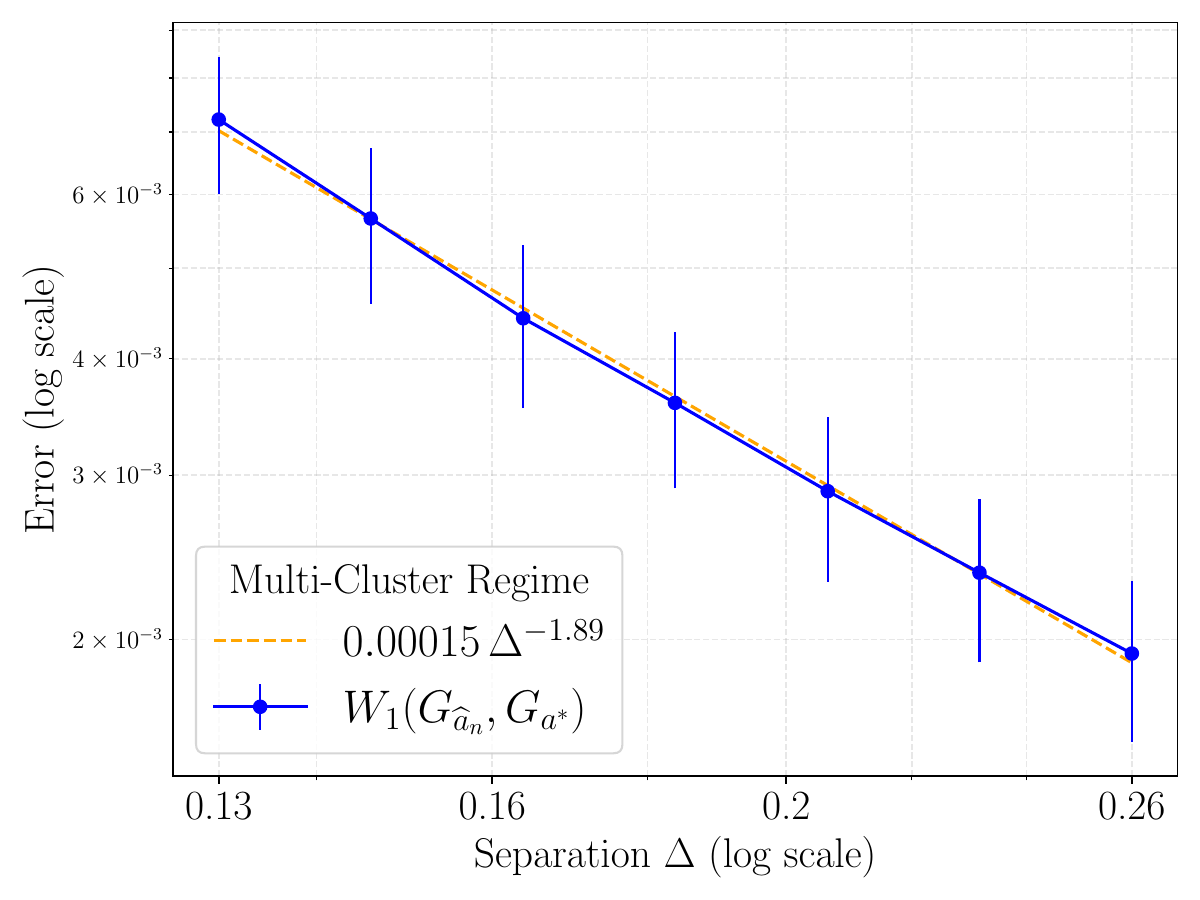}
        \caption{Topic location error versus $\Delta$}
        \label{fig:multicluster_W1_delta}
    \end{subfigure}

    \vspace{0.5em}
    \begin{subfigure}[t]{0.32\textwidth}
        \centering
        \includegraphics[width=\linewidth]{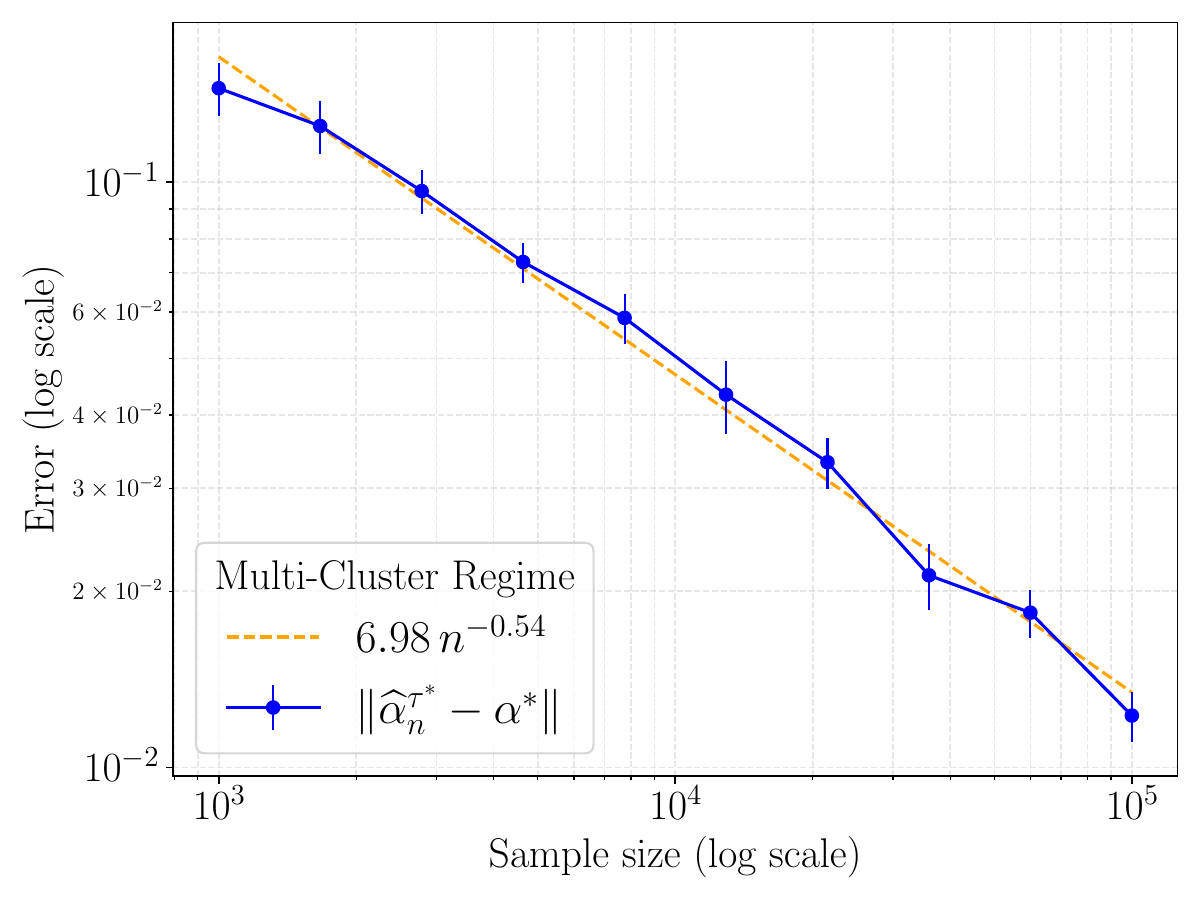}
        \caption{Dirichlet parameter error versus $n$}
        \label{fig:multicluster_alpha_n}
    \end{subfigure}
    \hfill
    \begin{subfigure}[t]{0.32\textwidth}
        \centering
        \includegraphics[width=\linewidth]{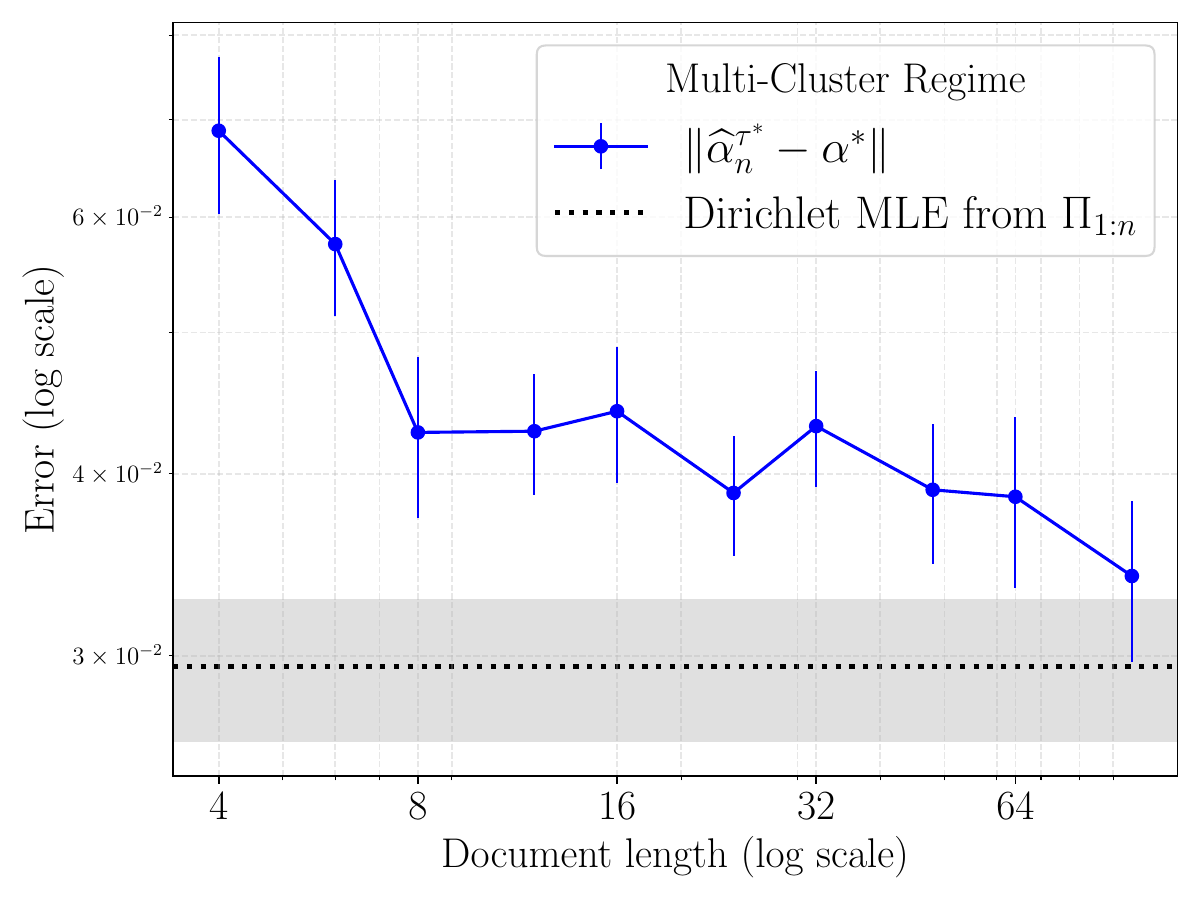}
        \caption{Dirichlet parameter error versus $m$}
        \label{fig:multicluster_alpha_m}
    \end{subfigure}
    \hfill
    \begin{subfigure}[t]{0.32\textwidth}
        \centering
        \includegraphics[width=\linewidth]{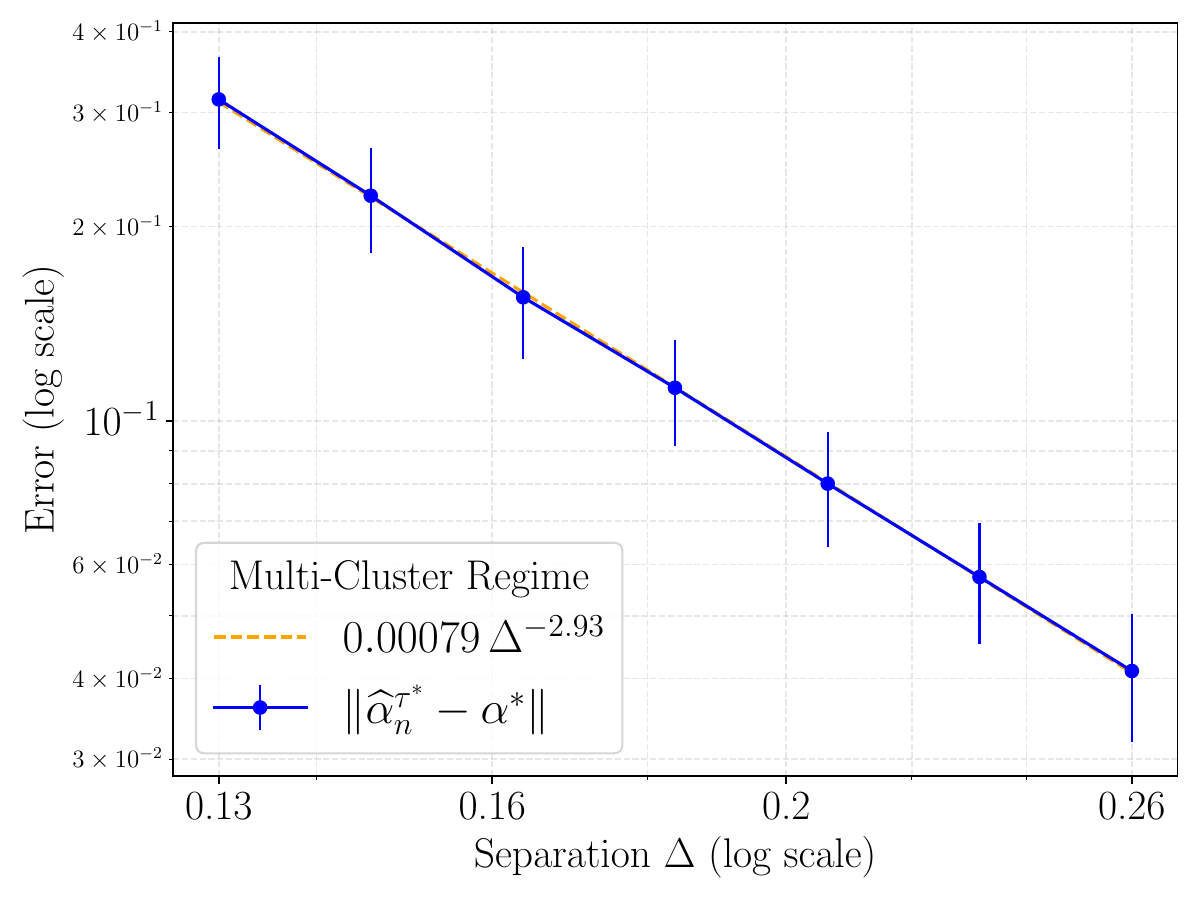}
        \caption{Dirichlet parameter error versus $\Delta$}
        \label{fig:multicluster_alpha_delta}
    \end{subfigure}
\caption{Log-log plots of empirical convergence in the Multi-cluster Regime. The top and bottom rows display the topic location and Dirichlet parameter errors, respectively. The left, middle, and right columns examine the effects of varying $n$ ($m=16$, $\Delta=2$), $m$ ($n=10^4$, $\Delta=3$), and $\Delta$ ($m=16$, $n=2\cdot 10^7$), respectively. Dashed lines indicate power-law fits, while error bars represent the standard error of the mean across independent runs. The dotted line in (e) corresponds to the estimation error of the Dirichlet MLE based on the latent proportions $\Pi_1,\ldots,\Pi_n$.}
    \label{fig:numerical_multicluster}
\end{figure}

\noindent\textbf{Results.}
Figures~\ref{fig:numerical_arbitrary} and~\ref{fig:numerical_multicluster} show the empirical convergence of the topic location and Dirichlet parameter errors. As the number of documents $n$ increases, the topic location loss converges at rates of approximately $\mathcal O(n^{-0.48})$ and $\mathcal O(n^{-0.51})$ in the Arbitrary and Multi-Cluster Regimes, respectively, and the Dirichlet parameter loss at rates of approximately $\mathcal O(n^{-0.50})$ and $\mathcal O(n^{-0.54})$, closely matching the parametric rate $n^{-1/2}$ predicted by Theorem~\ref{thm:alpha_joint_convergence}.

Increasing the document length $m$ improves topic-location recovery at rates of approximately $\mathcal O(m^{-0.54})$ and $\mathcal O(m^{-0.56})$, in agreement with the information scale $nm$ in Theorem~\ref{thm:alpha_two_information_scales}. In contrast, the Dirichlet parameter error approaches that of the Dirichlet MLE based on the latent proportions (dotted lines), consistent with the efficient Fisher information for $\alpha^*$ being bounded above by $\mathcal I_D(\alpha^*)$. Thus, within-document replication improves topic location recovery, whereas Dirichlet parameter recovery remains limited by the number of independent documents.

As $\Delta$ decreases, the topic location and Dirichlet parameter errors grow approximately as $\Delta^{-1.89}$ and $\Delta^{-2.93}$, respectively, with exponents close to the theoretical values $2q-2=2$ and $2q-1=3$ for $q=2$. However, these sharp separation exponents are expected to be observed only over a restricted range of $\Delta$. First, since $\varepsilon_{n,m,d}(\eta)\asymp n^{-1/2}$, the bounds in Theorem~\ref{thm:alpha_joint_convergence} are informative only when the Dirichlet parameter error bound $\varepsilon_{n,m,d}(\eta)\Delta^{-(2q-1)}$ is smaller than the trivial bound $\operatorname{diam}(\mathcal A)=O(1)$. These conditions require $n\gtrsim\Delta^{-(4q-2)}$. Second, the lower bounds in Theorem~\ref{thm:minimax-local-lower} contain the factor $e^{-Cm\Delta^2}$, so their dependence on $\Delta$ matches that of the upper bounds when $m\Delta^2\lesssim1$. Combining these conditions yields $n^{-1/(4q-2)}\lesssim\Delta\lesssim m^{-1/2}$. For $q=2$, $m=16$, and $n=2\cdot10^7$, this range is approximately $[0.06,0.25]$, and we consider $\Delta\in[0.13,0.26]$. In the Arbitrary Regime, where $q=K=4$, the range becomes $n\gtrsim\Delta^{-14}$, making numerical verification computationally intractable. We therefore restrict this experiment to the Multi-cluster Regime.

\section{Discussion}
\label{sec:discussion}

Our results characterize how hierarchical replication and the geometric configuration of Gaussian topics jointly influence latent parameter recovery. In particular, the inverse inequalities and minimax lower bounds reveal that accurate estimation of document distributions does not necessarily translate into accurate recovery of topic locations and Dirichlet parameters. We discuss the implications of these findings and outline several directions for further investigation.

\subsection{Geometric Stability and Latent Parameter Recovery}

A central finding of this work is that the stability of latent parameter recovery depends critically on the geometry of Gaussian topic locations. Our inverse inequalities show that the separation exponents depend on the total number of topics $K$ under arbitrary geometry, but improve to depend only on the largest cluster size $q$ under the multi-cluster condition. Specifically, topic-location recovery incurs a separation penalty of $\Delta^{-(2q-2)}$, whereas Dirichlet parameter recovery incurs a larger penalty of $\Delta^{-(2q-1)}$. These inequalities remain valid for arbitrary fitted configurations without requiring prior topic matching. Matching minimax lower bounds further establish the sharpness of these exponents for bounded document length, highlighting the role of cluster geometry in determining the statistical difficulty of latent recovery.

\subsection{Hierarchical Replication and Statistical Information}

Document length $m$ and the number of independent documents $n$ play distinct roles in latent parameter recovery. While increasing $m$ provides repeated observations sharing the same latent topic proportions, increasing $n$ introduces additional independent draws from the Dirichlet distribution. For fixed distinct topic locations, our Fisher information analysis shows that topic locations benefit from within-document replication, yielding an estimation scale of $(nm)^{-1/2}$, whereas Dirichlet parameters remain limited to the $n^{-1/2}$ scale. Even as $m\to\infty$, the statistical information about Dirichlet parameters cannot exceed that obtained by directly observing one latent composition vector per document.

However, these information scales apply to fixed topic configurations and do not directly characterize estimation rates when the minimum topic separation $\Delta$ approaches zero. In this regime, the inverse inequalities introduce separation-dependent penalties that increase as $\Delta$ decreases. For bounded document length, our matching minimax lower bounds establish that these penalties are sharp, showing that the deterioration in parameter recovery is an intrinsic feature of nearly coinciding Gaussian topics. Moreover, although the constants in the inverse inequalities are independent of the observation dimension $d$, statistical estimation rates still depend on $d$ through the complexity of the parameter space.

\subsection{Limitations and Open Problems}

Several questions remain concerning the interplay between document length, topic separation, and unknown Dirichlet parameters. Although our inverse inequalities and minimax lower bounds characterize the separation exponents, they do not yet establish matching dependence on the document length $m$ as it increases. Establishing sharp minimax rates when $m$ and $\Delta$ vary jointly requires further investigation. In particular, deriving matching upper and lower bounds across different document length regimes remains an important direction for future research.

Another challenge is to extend our analysis beyond the prescribed multi-cluster conditions. General topic configurations may exhibit multiple separation scales that vanish at different rates, rather than a single microscopic scale $\Delta$ and fixed macroscopic separation. Understanding how these scales affect inverse stability and minimax rates could yield sharper recovery guarantees that depend on individual cluster sizes and configurations rather than only the largest cluster.

From a computational perspective, although our theoretical analysis establishes recovery guarantees for the maximum likelihood estimator, optimizing the likelihood can be challenging due to its nonconvexity and the presence of latent mixing proportions. Developing efficient optimization algorithms with provable statistical guarantees, particularly when topic separation and cluster structure are unknown, remains an important direction.

Finally, extending the framework to unknown or heterogeneous Gaussian covariance matrices, an unknown number of topics, and over-specified models introduces further challenges for identifiability and convergence analysis. Establishing distributional limits and uncertainty quantification when $n$, $m$, $d$, and $\Delta$ vary jointly would also provide a more complete understanding of statistical inference in hierarchical Gaussian admixture models.

\clearpage
\appendix

\startcontents[appendices]


\begin{center}
    {\large\bfseries Appendices for}\\[6pt]

    {\large\bfseries ``The Geometry of Latent Recovery in Gaussian Admixture Models''
    }
\end{center}

\vspace{1cm}


\noindent\textbf{\large Table of Contents}

\vspace{0.3cm}
\hrule
\vspace{0.3cm}

\printcontents[appendices]{}{0}{
    \setcounter{tocdepth}{2}
}

\vspace{0.3cm}
\hrule

\clearpage


\section{Useful Lemmas}
In this section, we present several useful lemmas used throughout the paper.
\subsection{Bounded Gaussian RKHS Representation}

\begin{lemma}[Multivariate polynomial--Gaussian representation]
\label{lem:RKHS}
For $s,t\in\mathbb R^r$, consider the Gaussian convolution kernel
\begin{equation}\label{eq:app_rkhs_kernel}
\mathcal K_r(s,t)
:=
\int_{\mathbb R^r}
\phi_r(x-s)\phi_r(x-t)\,\mathrm dx
=
(2\sqrt{\pi})^{-r}e^{-\|s-t\|^2/4},
\end{equation}
where $\phi_r$ denotes the standard Gaussian density on $\mathbb R^r$. Let $\mathcal H_{\mathcal K_r}$ denote the associated reproducing kernel Hilbert space (RKHS). For any $D$-degree polynomial $Q(t)=\sum_{|\nu|\leq D}q_\nu t^\nu$, define
\[
F_Q(t):=e^{-\|t\|^2/4}Q(t),
\qquad
f_Q(x):=2^{r/2}e^{-\|x\|^2/2}
\sum_{|\nu|\leq D}q_\nu\mathsf H_\nu(x),
\]
where $\mathsf H_\nu(x):=\prod_{\ell=1}^r\mathsf H_{\nu_\ell}(x_\ell)$, with
$\mathsf H_k(x)
:=
(-1)^ke^{x^2}\frac{\mathrm d^k}{\mathrm dx^k}e^{-x^2}$
denoting the Hermite polynomial of degree $k$ in the physicists' convention. By Gaussian integration and the orthogonality properties of Hermite polynomials, we obtain
\begin{align}
\mathbb E_{X\sim\mathcal N_r(t,I_r)}[f_Q(X)]
&=F_Q(t),\\
\|f_Q\|_\infty
&\leq A_{r,D}|Q|_{\mathrm{coef}},\\
\|F_Q\|_{\mathcal H_{\mathcal K_r}}^2
=
\|f_Q\|_{L_2(\mathbb R^r)}^2
&=
(2\sqrt{\pi})^r
\sum_{|\nu|\leq D}2^{|\nu|}\nu!q_\nu^2,
\end{align}
where $A_{r,D}<\infty$ depends only on $r$ and $D$. In particular, $f_Q\in L_\infty(\mathbb R^r)\cap L_2(\mathbb R^r)$ and $F_Q\in\mathcal H_{\mathcal K_r}$.

Furthermore, for any compactly supported finite signed measure $\xi$ on $\mathbb R^r$, we can write $p_\xi(x):=\int_{\mathbb R^r}\phi_r(x-t)\,\mathrm d\xi(t)$. Then, we have 
\begin{align}
\|p_\xi\|_2^2
&=
\iint_{\mathbb R^r\times\mathbb R^r}
\mathcal K_r(s,t)\,\mathrm d\xi(s)\,\mathrm d\xi(t),\\
\int_{\mathbb R^r}F_Q(t)\,\mathrm d\xi(t)
&=
\int_{\mathbb R^r}f_Q(x)p_\xi(x)\,\mathrm dx.
\end{align}
\end{lemma}

\begin{proof}[Proof of Lemma~\ref{lem:RKHS}]
For Hermite polynomials, we recall the generating identity as follows
$$ \exp(2xz-z^2) = \sum_{k=0}^\infty \mathsf H_k(x)\frac{z^k}{k!}.$$
Indeed, using $\phi_1(x-t)=(2\pi)^{-1/2}e^{-(x-t)^2/2}$ and completing the square, we obtain
\begin{align*}
&\int_{\mathbb R}\phi_1(x-t)\sqrt{2}e^{-x^2/2}\exp(2xz-z^2)\dd x\\
&\quad=\frac{1}{\sqrt{\pi}}\int_{\mathbb R}
\exp\left[-\left(x-\frac{t}{2}-z\right)^2-\frac{t^2}{4}+tz\right]\dd x\\
&\quad=\exp\left(-\frac{t^2}{4}+tz\right),
\end{align*}
where the last equality follows from the standard Gaussian integral $\int_{\mathbb R}e^{-u^2}\,du=\sqrt{\pi}$. 
Differentiating both sides $k$ times with respect to $z$ and evaluating at $z=0$, with differentiation under the integral justified by Gaussian domination, yields
\begin{equation}
\int_{\mathbb R}
\phi_1(x-t)\sqrt{2}\,e^{-x^2/2}
\mathsf H_k(x)\,\mathrm dx
=
e^{-t^2/4}t^k.
\label{eq:app_rkhs_hermite_moment}
\end{equation}
Since the components of $X\sim\mathcal N_r(t,I_r)$ are independent, applying \eqref{eq:app_rkhs_hermite_moment} to each component yields
\begin{align*}
\mathbb E_{X\sim\mathcal N_r(t,I_r)}[f_Q(X)]
&=\sum_{|\nu|\le D}q_\nu
\prod_{\ell=1}^r
\int_{\mathbb R}
\phi_1(x_\ell-t_\ell)\sqrt{2}e^{-x_\ell^2/2}
H_{\nu_\ell}(x_\ell)\dd x_\ell\\
&=\sum_{|\nu|\le D}q_\nu
\prod_{\ell=1}^r e^{-t_\ell^2/4}t_\ell^{\nu_\ell}\\
&=e^{-\|t\|^2/4}\sum_{|\nu|\le D}q_\nu t^\nu
=e^{-\|t\|^2/4}Q(t)=F_Q(t).
\end{align*}
Since $e^{-x^2/2}\mathsf H_k(x)$ is bounded
for every fixed $k$, we obtain
\begin{align}
\|f_Q\|_\infty
\leq 2^{r/2}
\sum_{|\nu|\leq D}|q_\nu|
\prod_{\ell=1}^r
\sup_{x\in\mathbb R}
e^{-x^2/2}|\mathsf H_{\nu_\ell}(x)|\leq A_{r,D}|Q|_{\mathrm{coef}},
\label{eq:app_rkhs_bounded_test}
\end{align}
where $A_{r,D}<\infty$ depends only on $r$ and $D$. Next, to compute the $L^2$ norm of $f_Q$, we use the generating identity
\[
\int_{\mathbb R}
e^{-x^2}e^{2xu-u^2}e^{2xv-v^2}\,\mathrm dx
=
\sqrt{\pi}\,e^{2uv}.
\]
Comparing the coefficients of $u^kv^h$ yields the Hermite orthogonality relation
\[
\int_{\mathbb R}
e^{-x^2}\mathsf H_k(x)\mathsf H_h(x)\,\mathrm dx
=
\sqrt{\pi}\,2^k k!\,
\mathbf 1_{\{k=h\}}.
\]
Applying this identity across the $r$ coordinates, all cross terms involving distinct multi-indices vanish. Therefore, we have 
\begin{equation}
\|f_Q\|_{L^2(\mathbb R^r)}^2
=
(2\sqrt{\pi})^r
\sum_{|\nu|\leq D}
2^{|\nu|}\nu!q_\nu^2.
\label{eq:app_rkhs_l2_norm}
\end{equation}
Next, expanding the Gaussian kernel in \eqref{eq:app_rkhs_kernel} gives
\begin{equation}
\mathcal K_r(s,t)
=
\sum_{\nu\in\mathbb N^r}
e_\nu(s)e_\nu(t), \text{ where }
e_\nu(t)
:=
\frac{e^{-\|t\|^2/4}t^\nu}
{(2\sqrt{\pi})^{r/2}
\sqrt{2^{|\nu|}\nu!}}.
\label{eq:app_rkhs_feature_expansion}
\end{equation}
To see that this expansion is injective, suppose that $\sum_{\nu\in\mathbb N^r}c_\nu e_\nu(t)=0$, for all $t\in\mathbb R^r$, where $\sum_\nu c_\nu^2<\infty$. Multiplying both sides by $e^{\|t\|^2/4}$ gives a power series that vanishes identically, implying $c_\nu=0$ for every $\nu$. Thus, the functions $\{e_\nu\}_{\nu\in\mathbb N^r}$ form an orthonormal basis of $\mathcal H_{\mathcal K_r}$, and the RKHS norm of $F_Q$ is given by
\begin{equation}
\|F_Q\|_{\mathcal H_{\mathcal K_r}}^2
=
(2\sqrt{\pi})^r
\sum_{|\nu|\leq D}
2^{|\nu|}\nu!q_\nu^2
=
\|f_Q\|_{L^2(\mathbb R^r)}^2.
\label{eq:app_rkhs_norm_identity}
\end{equation}
Combining this identity with \eqref{eq:app_rkhs_bounded_test}, we conclude that $f_Q\in L_\infty(\mathbb R^r)\cap L_2(\mathbb R^r)$ and $F_Q\in\mathcal H_{\mathcal K_r}$.

Finally, let $\xi$ be a compactly supported finite signed
measure on $\mathbb R^r$, and define
\[
p_\xi(x)
:=
\int_{\mathbb R^r}
\phi_r(x-t)\,\mathrm d\xi(t).
\]
Since $\xi$ is a finite signed measure and the Gaussian kernel is bounded, we can apply Fubini theorem. Using the kernel identity in \eqref{eq:app_rkhs_kernel}, we obtain that 
\begin{align*}
\|p_\xi\|_2^2
&=
\int_{\mathbb R^r}
\left(
\int_{\mathbb R^r}
\phi_r(x-s)\,\mathrm d\xi(s)
\right)
\left(
\int_{\mathbb R^r}
\phi_r(x-t)\,\mathrm d\xi(t)
\right)
\mathrm dx\\
&=
\iint_{\mathbb R^r\times\mathbb R^r}
\left(
\int_{\mathbb R^r}
\phi_r(x-s)\phi_r(x-t)\,\mathrm dx
\right)
\mathrm d\xi(s)\,\mathrm d\xi(t)\\
&=
\iint_{\mathbb R^r\times\mathbb R^r}
\mathcal K_r(s,t)\,
\mathrm d\xi(s)\,\mathrm d\xi(t).
\end{align*}
Similarly, using the Gaussian expectation identity
$F_Q(t)=\int_{\mathbb R^r}
f_Q(x)\phi_r(x-t)\,\mathrm dx$
established above, we have
\begin{align*}
\int_{\mathbb R^r}F_Q(t)\,\mathrm d\xi(t)
&=
\int_{\mathbb R^r}
\left(
\int_{\mathbb R^r}
f_Q(x)\phi_r(x-t)\,\mathrm dx
\right)
\mathrm d\xi(t)\\
&=
\int_{\mathbb R^r}
f_Q(x)
\left(
\int_{\mathbb R^r}
\phi_r(x-t)\,\mathrm d\xi(t)
\right)
\mathrm dx\\
&=
\int_{\mathbb R^r}
f_Q(x)p_\xi(x)\,\mathrm dx.
\end{align*}
This completes the proof. 
\end{proof}

\subsection{Uniform Majority Response Bound}\label{app:uniform_majority_response_bound}
In this part, we establish a lower bound for the majority response of independent Bernoulli observations. This result quantifies how a small deviation from the success probability $1/2$ can be amplified through $m$ independent trials. In particular, the majority response increases at least at the scale of $\sqrt m$ times the initial deviation, up to a constant. Let $S\sim\operatorname{Bin}(m,p)$ and define
\[
M_m(p)
:=
\mathbb P_p(S>m/2)
+\frac12\mathbb P_p(S=m/2),
\qquad
\beta_m(u)
:=
M_m\left(\frac{1+u}{2}\right)-\frac12.
\]
Here, $M_m(p)$ represents the probability that a majority of the $m$ trials are successful, with probability $1/2$ assigned to each outcome when the numbers of successes and failures are equal. When $m$ is odd, the event $S=m/2$ is impossible, so the second term $\mathbb P_p(S=m/2)$ is zero. Moreover, when $p=1/2$, the binomial distribution is symmetric about $m/2$, implying $\mathbb P_{1/2}(S>m/2)=\mathbb P_{1/2}(S<m/2)$ and hence $M_m(1/2)=1/2$. Next, the following lemma provides a uniform lower bound on $\beta_m(u)$.

\begin{lemma}
\label{lem:majority}
For every integer $m\geq1$ and $u\in[0,1]$, we have 
\begin{equation}
\beta_m(u)
\geq
\frac1{16}(1\wedge\sqrt m\,u).
\label{eq:app_majority_lower_bound}
\end{equation}
\end{lemma}

\begin{proof}[Proof of Lemma~\ref{lem:majority}]
We first consider odd $m=2r+1\geq3$. Since $S=m/2$ is impossible, the majority response is given by
\[
M_m(p)
=
\sum_{k=r+1}^{m}
\binom{m}{k}p^k(1-p)^{m-k}.
\]
Differentiating with respect to $p$ and using the identities $k\binom{m}{k}
=
m\binom{m-1}{k-1}$ and $
(m-k)\binom{m}{k}
=
m\binom{m-1}{k},$
we obtain that 
\begin{align*}
M_m'(p)
&=
m\sum_{k=r}^{m-1}
\binom{m-1}{k}
p^k(1-p)^{m-1-k}-
m\sum_{k=r+1}^{m-1}
\binom{m-1}{k}
p^k(1-p)^{m-1-k}\\
&=
m\binom{m-1}{r}p^r(1-p)^{m-1-r}=
m\binom{2r}{r}[p(1-p)]^r \geq
\frac{m}{2\sqrt r}[4p(1-p)]^r,
\end{align*}
since $\binom{2r}{r}\geq\frac{4^r}{2\sqrt r}$. Now, for $p\in[1/2,1/2+1/(4\sqrt m)]$, we have $4p(1-p)\geq1-1/(4m)$. Applying Bernoulli's inequality yields
$
[4p(1-p)]^r
\geq
1-\frac{r}{4m}
\geq\frac78$. Therefore, we deduce  
\[
M_m'(p)
\geq
\frac{7m}{16\sqrt r}
\geq
\frac7{16}\sqrt m.
\]
For even $m\geq4$, the randomized treatment of $S=m/2$ gives $M_m(p)=M_{m-1}(p)$, yielding $M_m'(p)\geq\sqrt m/4$. Since this bound trivially holds for $m=1,2$, we conclude that, for every $m\geq1$,
\[
M_m'(p)\geq\frac{\sqrt m}{4},\forall \, 
\frac12\leq p\leq
\frac12+\frac1{4\sqrt m}.
\]
Now, if $0\leq u\leq1/(2\sqrt m)$, integrating the derivative bound gives us
\[
\begin{aligned}
\beta_m(u)
=
\int_{1/2}^{(1+u)/2}M_m'(p)\,\mathrm dp \geq
\frac{\sqrt m}{4}\cdot\frac u2
=
\frac{\sqrt m\,u}{8}.
\end{aligned}
\]
For $u>1/(2\sqrt m)$, the monotonicity of $M_m$ implies
\[
\beta_m(u)
\geq
\beta_m\left(\frac1{2\sqrt m}\right)
\geq\frac1{16}.
\]
Combining these two cases, we conclude that 
$\beta_m(u)
\geq
\frac1{16}(1\wedge\sqrt m\,u),$
which completes the proof.
\end{proof}

\subsection{Centered Smooth Extraction via Group Interpolation}
\label{app:centered_smooth}

In this part, we establish an interpolation result for finite subsets of the real line. The objective is to construct a function that vanishes on one set, remains nonnegative on another, and takes a prescribed positive value at a point separated from the first set. The main ingredient is a polynomial interpolation bound that takes into account the distribution of the interpolation points. In particular, when these points can be divided into groups separated by a fixed positive distance, the coefficient bound depends on the largest number of points within a group, while the separation between groups affects only the multiplicative constant. The lemma is stated as follows:
\begin{lemma}[Centered smooth extraction]
\label{lem:centered-smooth}
Let $\mathcal A,\mathcal B\subset[-M,M]$ be two finite sets, each containing at most $K$ distinct points. Write the elements of their union $\mathcal A \cup \mathcal B$ in increasing order as $t_1<\cdots<t_N$, where $N\le 2K$. Suppose there exist an integer $L>1$ and a sequence of indices $0=n_0<n_1<\cdots<n_L=N$ such that
\[
t_{n_\ell+1}-t_{n_\ell}
\ge\delta_0, \forall \ell = 1,\ldots,L-1,
\]
for some fixed $\delta_0>0$. Thus, the ordered points are partitioned into $L$ groups, with group $\ell$ consisting of $t_{n_{\ell-1}+1},\ldots,t_{n_\ell}$. Let $N_\ell:=n_\ell-n_{\ell-1}$ denote the number of points in group $\ell$, and define
\[
N_*:=\max_{1\le\ell\le L} \max(N_\ell-2,0).
\]
When $L=1$, the separation condition is not required. 

Now, suppose there exists $y\in\mathcal B$ such that $\operatorname{dist}(y,\mathcal A) := \min_{a \in A} |y-a|\ge\gamma $ for some $0<\gamma\le1$. Then there exists
a bounded measurable function
$f:\mathbb R\to\mathbb R$ whose Gaussian convolution $F(t):=
\mathbb E_{X\sim\mathcal N(t,1)}[f(X)]$
satisfies
$$
F(t)=0 ,\forall\, t \in \mathcal A,
\qquad
F(t)\ge 0,\forall\, t \in\mathcal B,
\qquad
F(y)=\gamma, \qquad \text{ and } \qquad \|f\|_\infty\le C\gamma^{-N_*},
$$
where $C>0$ depends only on $K$, $M$, and $\delta_0$. Consequently, we obtain that 
$ \dfrac{F(y)}{\|f\|_\infty}
\ge c\gamma^{N_*+1},$ for some constant $c>0$ depends only on $K$, $M$, and $\delta_0$. 
\end{lemma}
\begin{proof}

\noindent\textbf{Step 1.} We begin by establishing an interpolation bound for points distributed across separated groups. Let $t_1<\cdots<t_N$, with $N\le 2K$, be the distinct points of $\mathcal A\cup\mathcal B$, ordered increasingly. Consider a smooth function $g$ on $[-M,M]$ satisfying $\|g\|_\infty\le C_0$ and 
$$\|g^{(j)}\|_\infty \le C_j\gamma^{-(j-1)}, \forall \, 1\le j\le 2K-1$$
where the constants $C_j$ do not depend on $\gamma$. Let $Q$ denote the unique interpolating polynomial of degree at most $N-1$ satisfying $Q(t_i)=g(t_i)$ for all $i\in[N]$. We establish the bound
\begin{equation}
|Q|_{\mathrm{coef}}
\le C\gamma^{-N_*},
\label{eq:app_block_interpolation}
\end{equation}
where $C>0$ depends only on $K$, $M$, $\delta_0$, and the constants in the derivative bounds for $g$. For the distinct interpolation points
$t_1<\ldots<t_N$, define the divided differences recursively by
\[
g[t_i]:=g(t_i),
\qquad
g[t_i,\ldots,t_{i+j}]
:=
\frac{
g[t_{i+1},\ldots,t_{i+j}]
-
g[t_i,\ldots,t_{i+j-1}]
}{
t_{i+j}-t_i
},
\]
for all $i, j\ge1$. The interpolating polynomial $Q$ can then be expressed in Newton form as
\[
Q(t)
=
\sum_{j=0}^{N-1}
g[t_1,\ldots,t_{j+1}]
\prod_{\ell=1}^{j}(t-t_\ell),
\]
where the empty product for $j=0$ is defined to be one.

We bound these divided differences according to whether their points belong to a single group or span multiple groups. Suppose first that $t_i,\ldots,t_{i+j}$, where $j \ge 1$, belong to
the same group $\ell$. Then, the generalized mean value theorem for divided differences gives
\[
|g[t_i,\ldots,t_{i+j}]| = \dfrac{|g^{(j)}(\xi)|}{j!} (\xi \in [t_i, t_{i+j}])
\le
\frac{\|g^{(j)}\|_\infty}{j!}
\le
\frac{C_j}{j!}\gamma^{-(j-1)}.
\]
Since group $\ell$ contains $N_\ell$ distinct points, we have $j\le N_\ell-1$. Consequently, we deduce that 
$j-1\le \max(N_\ell-2,0)\le N_*$, and hence
\[
|g[t_i,\ldots,t_{i+j}]|
\le C\gamma^{-N_*}.
\]
The same bound holds for $j=0$ by the uniform
boundedness of $g$. 

Now suppose that the points $t_i,\ldots,t_{i+j}$ span at least two groups. The divided-difference recurrence gives
\[
g[t_i,\ldots,t_{i+j}]
=
\frac{
g[t_{i+1},\ldots,t_{i+j}]
-
g[t_i,\ldots,t_{i+j-1}]
}{
t_{i+j}-t_i
}.
\]
Since the first and last points belong to different groups, the separation condition ensures that $t_{i+j}-t_i\ge\delta_0$. By induction on $j\le 2K-1$, the recurrence and
$t_{i+j}-t_i\ge\delta_0$ yield
$$|g[t_i,\ldots,t_{i+j}]|\le \dfrac{C_1}{\delta_0}\gamma^{-N_*}$$
uniformly over all consecutive sets of interpolation points, where $C_1$ is independent of $\gamma$.

Next, since $|t_i|\le M$, the coefficient
norm of each Newton basis polynomial satisfies
\[
\left|
\prod_{\ell=1}^{j}(t-t_\ell)
\right|_{\mathrm{coef}}
\le
\prod_{\ell=1}^{j}(1+|t_\ell|)
\le
(1+M)^{2K-1}.
\]
Combining this estimate with the bounds on the
divided differences and the fact that $N\le 2K$,
we conclude that
\[
|Q|_{\mathrm{coef}}
\le
\sum_{j=0}^{N-1}
|g[t_1,\ldots,t_{j+1}]|
\left|
\prod_{\ell=1}^{j}(t-t_\ell)
\right|_{\mathrm{coef}}
\le C\gamma^{-N_*}.
\]

\noindent\textbf{Step 2.} We now construct a function satisfying the prescribed conditions on $\mathcal A$ and $\mathcal B$. Choose a fixed smooth function $\chi:\mathbb R\to[0,1]$ such that $\chi(0)=0$ and $\chi(u)=1$ whenever $|u|\ge1$. Writing the distinct reference points as
$\mathcal A=\{a_1,\ldots,a_J\}$, we define
\[
u_\gamma(t)
:=
\gamma\prod_{j=1}^{J}
\chi\left(\frac{t-a_j}{\gamma}\right).
\]
The function $u_\gamma$ is nonnegative and vanishes at every reference points $a_j$ because $\chi(0)=0$. Moreover, the assumption $\operatorname{dist}(y,\mathcal A)\ge\gamma$ implies $|y-a_j|/\gamma\ge1$ for every $j$. Thus, each factor in the product equals one at $y$, giving $u_\gamma(y)=\gamma$. Since $\chi$ is fixed and has bounded derivatives, the product rule gives us 
\[
\|u_\gamma\|_\infty\le\gamma,
\qquad
\|u_\gamma^{(j)}\|_\infty
\le C_{K,j}\gamma^{1-j},\qquad \forall \,  1\le j\le 2K-1.
\]
To apply the Gaussian representation in
Lemma~\ref{lem:RKHS}, define $g(t):=e^{t^2/4}u_\gamma(t)$. On the fixed interval $[-M,M]$, the function $e^{t^2/4}$ and all its derivatives are uniformly bounded. Therefore, Leibniz's rule and $0<\gamma\le1$ imply
\[
\|g\|_\infty\le C_0,
\qquad
\|g^{(j)}\|_\infty
\le C_j\gamma^{-(j-1)},
\quad \forall\, 1\le j\le2K-1.
\]
Let $Q$ interpolate $g$ at all distinct points of $\mathcal A\cup\mathcal B$. Since $g$ satisfies the preceding derivative bounds, the interpolation estimate \eqref{eq:app_block_interpolation} established in Step 1 gives
\[
|Q|_{\mathrm{coef}}\le C\gamma^{-N_*}.
\]
By the one-dimensional Gaussian representation in Lemma~\ref{lem:RKHS}, there exists a bounded measurable function $f:\mathbb R\to\mathbb R$ whose Gaussian convolution satisfies
\[
F(t)
=
\mathbb E_{X\sim\mathcal N(t,1)}[f(X)]
=
e^{-t^2/4}Q(t),\forall\, t\in\mathbb R,
\]
with $ \|f\|_\infty \lesssim |Q|_{\mathrm{coef}} \le C\gamma^{-N_*}.$ By the interpolation property, $Q(t)=g(t)=e^{t^2/4}u_\gamma(t)$ at every point $t\in\mathcal A\cup\mathcal B$. Consequently, $F(t)=u_\gamma(t)$ at all these nodes. Since $u_\gamma$ vanishes on $\mathcal A$, is nonnegative on $\mathcal B$, and satisfies $u_\gamma(y)=\gamma$, we obtain
\[
F(t)=0,\forall \, t\in\mathcal A,
\qquad
F(t)\ge0,\forall \, t\in\mathcal B,
\qquad
F(y)=\gamma.
\]
This completes the proof.
\end{proof}

\subsection{P\'olya-Urn Representation and Block-Size Moments}
\label{app:minimax-polya}

We first recall the P\'olya-urn representation
of the Dirichlet admixture model and establish
the combinatorial identity used in
\eqref{eq:minimax-block-factors}. Let $H_{a,\alpha}$ denote the population-weighted
topic distribution as
\[
H_{a,\alpha}
=
\sum_{j=1}^K w_j(\alpha)\delta_{a_j}, \text{ where }
w_j(\alpha)=\frac{\alpha_j}{\alpha_0},
\alpha_0=\sum_{j=1}^K\alpha_j.
\]
Integrating out the Dirichlet proportions
$\Pi\sim\operatorname{Dir}(\alpha)$ yields
the P\'olya-urn predictive distribution
\citep{BlackwellMacQueen1973}:
\[
\mathbb P(Z_r=j\mid Z_{1:r-1})
=
\frac{
\alpha_j+\sum_{i=1}^{r-1}
\mathbf 1\{Z_i=j\}
}{
\alpha_0+r-1
},\forall\, j\in[K].
\]
Equivalently, the latent topic allocations
admit a Blackwell--MacQueen P\'olya-urn
representation with concentration parameter
$\alpha_0$ and base distribution
$H_{a,\alpha}$.

Let $\mathcal P_m$ denote the random partition
of $[m]$ generated by the following sequential
scheme. The first index forms a singleton block.
For each $i=2,\ldots,m$, conditional on the
partition of $[i-1]$, index $i$ joins an
existing block $B$ with probability
$\dfrac{|B|}{\alpha_0+i-1},$
or creates a new block with probability
$
\dfrac{\alpha_0}{\alpha_0+i-1}.
$
Each block is independently assigned a topic
location drawn from $H_{a,\alpha}$.
Conditional on the partition and the assigned
block locations, the observations are independent,
with $X_i\sim\mathcal N_d(a_j,I_d)$ whenever
the block containing $i$ is assigned location $a_j$.

Integrating out the partition and the block
locations recovers the original Dirichlet
admixture distribution of $X_{1:m}$.
Since $H_{a,\alpha}$ has finite support,
distinct blocks may be assigned the same
topic location. Consequently, $\mathcal P_m$
is an auxiliary P\'olya-urn partition, which
need not coincide with the partition induced
by the latent topic labels.

The distribution of $\mathcal P_m$ depends
only on the total concentration $\alpha_0$.
For each integer $r\ge1$, define
\begin{equation}
L_{m,r}(\alpha_0)
:=
\mathbb E_{\alpha_0}
\left[
\sum_{B\in\mathcal P_m}|B|^r
\right].
\label{eq:minimax-block-moment-definition}
\end{equation}
For completeness, recall that the Stirling
number of the second kind
$\left\{\begin{smallmatrix}r\\\ell\end{smallmatrix}\right\}$
counts the number of partitions of an
$r$-element set into exactly $\ell$
nonempty, unlabeled subsets. The falling
and rising factorials are defined by
\[
(x)_{\ell\downarrow}
=
\prod_{j=0}^{\ell-1}(x-j),
\qquad
(x)_{\ell\uparrow}
=
\prod_{j=0}^{\ell-1}(x+j),
\]
with both products equal to $1$ when
$\ell=0$.

We now derive the exact formula for
$L_{m,r}(\alpha_0)$. Since each block
$B$ contributes $|B|^r$ ordered
$r$-tuples of indices, we have
\[
\sum_{B\in\mathcal P_m}|B|^r
=
\sum_{(i_1,\ldots,i_r)\in[m]^r}
\mathbf 1
\left\{
i_1,\ldots,i_r
\text{ belong to the same block}
\right\}.
\]
Expanding $|B|^r$ as the number of ordered
$r$-tuples of indices belonging to $B$,
where repeated indices are allowed, we
group these tuples by the number $\ell$
of distinct indices they contain.
The number of such tuples is
$\left\{\begin{smallmatrix}r\\\ell\end{smallmatrix}\right\}
(m)_{\ell\downarrow}$,
where the Stirling number of the second kind
counts partitions of the $r$ positions into
$\ell$ nonempty groups, and the falling
factorial counts assignments of distinct
indices from $[m]$ to these groups.
\[
\begin{aligned}
L_{m,r}(\alpha_0)
=
\sum_{\ell=1}^{\min(r,m)}
\left\{\begin{matrix}r\\\ell\end{matrix}\right\}
(m)_{\ell\downarrow}\times
\mathbb P_{\alpha_0}
\left(
\text{$\ell$ specified distinct indices
belong to one block}
\right).
\end{aligned}
\]
By exchangeability and sampling consistency
of the P\'olya-urn partition, the probability
that $\ell$ specified distinct indices
belong to the same block equals the
probability that the first $\ell$
indices form a single block. Under the
sequential P\'olya-urn construction,
this probability is
\[
\begin{aligned}
\mathbb P_{\alpha_0}
\left(
\text{$\ell$ indices belong to one block}
\right)
=
\prod_{i=2}^{\ell}
\frac{i-1}{\alpha_0+i-1}=
\frac{(\ell-1)!}
{(\alpha_0+1)_{\ell-1\uparrow}}.
\end{aligned}
\]
Hence, it follows that 
\begin{equation}
L_{m,r}(\alpha_0)
=
\sum_{\ell=1}^{\min(r,m)}
\left\{\begin{matrix}r\\\ell\end{matrix}\right\}
(m)_{\ell\downarrow}
\frac{(\ell-1)!}
{(\alpha_0+1)_{\ell-1\uparrow}},
\end{equation}
which proves \eqref{eq:minimax-block-factors}. For $r=1$, every observation belongs to
exactly one block, and hence
\[
L_{m,1}(\alpha_0)
=
\mathbb E_{\alpha_0}
\left[
\sum_{B\in\mathcal P_m}|B|
\right]
=m.
\]
For fixed $r\ge2$, the term corresponding
to $\ell=r$ is
\[
(m)_{r\downarrow}
\frac{(r-1)!}
{(\alpha_0+1)_{r-1\uparrow}},
\]
which is of order $m^r$ as $m\to\infty$.
Moreover, since the block sizes sum to $m$,
\[
\sum_{B\in\mathcal P_m}|B|^r
\le m^r.
\]
Therefore, for each fixed $r\ge1$ and
$\alpha_0$ in a compact subset of
$(0,\infty)$,
\[
L_{m,r}(\alpha_0)\asymp m^r,
\]
where the implicit constants are uniform
over the specified compact set of
concentration parameters.

\section{Auxiliary Results}
\subsection{Joint Relative Entropy Bound for Gaussian Admixtures}
\label{app:joint_relative_entropy}

We establish a relative entropy bound for Gaussian admixture models when both topic locations and Dirichlet parameters are allowed to vary. 

\begin{lemma}[Joint relative entropy bound]
\label{lem:joint_relative_entropy}
Let $a,b\in(\mathbb R^d)^K$ and
$\alpha,\beta\in\mathcal A=
[\underline\alpha,\overline\alpha]^K$.
Then, for every $m\geq1$, we have 
\begin{equation}\label{eq:joint_relative_entropy_bound}
\mathrm{KL}
\left(
P_{a,\alpha}^{(m)}
\,\middle\|\,
P_{b,\beta}^{(m)}
\right)
\leq
\frac m2
\sum_{j=1}^K
w_j(\alpha)\|a_j-b_j\|^2
+
\frac{L_\alpha}{2}
\|\alpha-\beta\|_2^2,
\end{equation}
where
$L_\alpha:=\psi_1(\underline\alpha)$
and $\psi_1$ is the trigamma function.
\end{lemma}
\begin{proof}
We divide the proof into two steps.
 
\noindent\textbf{Step 1: Complete-data relative entropy.}
Let $Q_{a,\alpha}^{(m)}$ denote the joint distribution of the observed document $x_{1:m}$, latent Dirichlet proportions $\Pi$, and topic assignments $z_{1:m}$, with complete-data density given by
\[
q_{a,\alpha}(\pi,z_{1:m},x_{1:m})
=
\Dir_\alpha(\pi)
\prod_{r=1}^m
\pi_{z_r}\phi_d(x_r-a_{z_r}),
\]
where $\Dir_\alpha (\pi) := \dfrac{\Gamma(\alpha_0)}{\prod_{j=1}^K\Gamma (\alpha_j)}\prod_{j=1}^K\pi_j^{\alpha_j-1}$ denotes the Dirichlet density with topic proportion $\alpha$. Since the conditional distribution of $z_{1:m}$ given $\Pi$ is identical under both parameters, the complete-data log-likelihood ratio satisfies
\begin{align*}
    \log\frac{q_{a,\alpha}(\pi,z_{1:m},x_{1:m})}
{q_{b,\beta}(\pi,z_{1:m},x_{1:m})}
&= \log \frac{\Dir_\alpha(\pi)
\prod_{r=1}^m
\pi_{z_r}\phi_d(x_r-a_{z_r})}{\Dir_\beta(\pi)
\prod_{r=1}^m
\pi_{z_r}\phi_d(x_r-b_{z_r})}\\
&= \log\frac{\Dir_\alpha(\pi)}{\Dir_\beta(\pi)}
+
\sum_{r=1}^m
\log\frac{\phi_d(x_r-a_{z_r})}
{\phi_d(x_r-b_{z_r})}.
\end{align*}
For Gaussian distributions with identity covariance, we have 
$\mathrm{KL}\bigl(\mathcal N_d(a_j,I_d)\| \mathcal N_d(b_j,I_d)\bigr) = \frac12\|a_j-b_j\|^2.$ Taking expectations under $Q_{a,\alpha}^{(m)}$ and using $\mathbb P_{a,\alpha}(Z_r=j)=\mathbb E_\alpha[\Pi_j]=w_j(\alpha)$, we obtain
$$
\mathrm{KL}\bigl(Q_{a,\alpha}^{(m)}
\|Q_{b,\beta}^{(m)}
\bigr)=
\mathrm{KL}\bigl(
\operatorname{Dir}(\alpha)
\|
\operatorname{Dir}(\beta)
\bigr)
+
\frac m2\sum_{j=1}^K
w_j(\alpha)\|a_j-b_j\|^2.
$$
Since the observed document distribution is obtained by marginalizing over $(\Pi,z_{1:m})$, the data-processing inequality gives
\begin{equation}
\begin{aligned}
\mathrm{KL}\bigl(
P_{a,\alpha}^{(m)}
\|
P_{b,\beta}^{(m)}
\bigr)
&\leq
\mathrm{KL}\bigl(
Q_{a,\alpha}^{(m)}
\|
Q_{b,\beta}^{(m)}
\bigr)\\
&=
\mathrm{KL}\bigl(
\operatorname{Dir}(\alpha)
\|
\operatorname{Dir}(\beta)
\bigr)
+
\frac m2\sum_{j=1}^K
w_j(\alpha)\|a_j-b_j\|^2.
\end{aligned}
\label{eq:observed_data_kl_bound}
\end{equation}

\noindent\textbf{Step 2: Dirichlet relative-entropy bound.}
Recall that $\alpha,\beta\in\mathcal A=[\underline\alpha,\overline\alpha]^K$. Define the Dirichlet log-partition function as follows
\[
B(\alpha):=\sum_{j=1}^K\log\Gamma(\alpha_j)-\log\Gamma(\alpha_0), \text{ where }
\alpha_0:=\sum_{j=1}^K\alpha_j.
\]
By the exponential-family representation of the Dirichlet distribution, we have
\[
\mathrm{KL}\left(\operatorname{Dir}(\alpha)\middle\|\operatorname{Dir}(\beta)\right)
=
B(\beta)-B(\alpha)-\nabla B(\alpha)^\top(\beta-\alpha).
\]
Moreover, the Hessian of $B$ is given by
\[
\nabla^2B(\alpha)
=
\operatorname{diag}\big(\psi_1(\alpha_1),\ldots,\psi_1(\alpha_K)\big)
-\psi_1(\alpha_0)\mathbf 1\mathbf 1^\top,
\]
where $\psi_1$ denotes the trigamma function. Since $B$ is convex and $\psi_1$ is positive and decreasing on $(0,\infty)$, we obtain
\[
0\preceq \nabla^2B(\alpha+t(\beta-\alpha))
\preceq L_\alpha I_K, \forall \, t\in[0,1],
\]
where $L_\alpha:=\psi_1(\underline\alpha)$. Applying Taylor's theorem with integral remainder yields
\begin{align*}
\mathrm{KL}\left(\operatorname{Dir}(\alpha)\middle\|\operatorname{Dir}(\beta)\right)
&=
\int_0^1(1-t)(\beta-\alpha)^\top
\nabla^2B(\alpha+t(\beta-\alpha))
(\beta-\alpha)\mathrm{d}t \\
&\leq L_\alpha
\|\alpha-\beta\|_2^2\cdot \int_0^1(1-t)\mathrm{d}t = \frac{L_\alpha}{2}\|\alpha-\beta\|_2^2.
\label{eq:dirichlet_kl_bound}
\end{align*}
Combining this inequality with \eqref{eq:observed_data_kl_bound} completes the proof.
\end{proof}

\subsection{Majority-Test Amplification}

We now apply Lemma~\ref{lem:majority} to derive a lower bound on the document-level distributional distance using a bounded test function. The result quantifies how differences in Gaussian expectations contribute to the separation between document distributions as the document length increases.

\begin{lemma}[One-sided test-function amplification]
\label{lem:amplification}
Consider two Gaussian admixture models with topic locations $a$ and $b$, respectively, whose latent mixing proportions follow arbitrary distributions $\Lambda$ and $\widehat\Lambda$ on $\mathbb S_K$, which are not necessarily equal. Let $\widehat w_j:=\mathbb E_{\widehat\Lambda}[\Pi_j]$ and $\widehat w_{\min}:=\min_{j\in[K]}\widehat w_j$. Suppose a measurable function $f:\mathbb R^d\to\mathbb R$ satisfies $\|f\|_\infty\leq B$ for some $B>0$, and define $F(t):=\mathbb E_{X\sim N_d(t,I_d)}[f(X)].$
If $F(a_j)=0$ and $F(b_j)\geq0$ for all $j\in[K]$, then, for every $m\geq1$,
\begin{align}
d_m\bigl((a,\Lambda),(b,\widehat\Lambda)\bigr)
\geq
\frac18\sum_{j=1}^K
\widehat w_j
\left(
1\wedge\frac{\sqrt m F(b_j)}{B}
\right)\geq
\frac{\widehat w_{\min}}8
\left(
1\wedge
\frac{\sqrt m}{B}
\max_{j\in[K]}F(b_j)
\right).
\end{align}
The same bounds hold with $(a,\Lambda)$ and $(b,\widehat\Lambda)$ interchanged, provided $F(b_j)=0$ and $F(a_j)\geq0$ for all $j\in[K]$, with the mean weights $w_j:=\mathbb E_\Lambda[\Pi_j]$ in place of $\widehat w_j$.
\end{lemma}

\begin{proof}[Proof of Lemma~\ref{lem:amplification}]
We construct a randomized test from the observed document $X_{1:m}$. Conditional on $X_{1:m}$, let $Y_1,\ldots,Y_m$ be independent Bernoulli variables with
\begin{equation}
Y_i\mid X_{1:m}
\sim
\operatorname{Bern}\left(
\frac{1+f(X_i)/B}{2}
\right), \forall \, 1 \le  i\le m.
\label{eq:app_amplification_randomization}
\end{equation}
Under model with topic locations $a$, the conditional density of each observation given $\Pi = \pi$ is $X\mid \Pi=\pi \sim \sum_{j=1}^K\pi_j\phi_d(X-a_j)$. Consequently, by the definition of $F$, we have 
\begin{align*}
\mathbb E_{a,\Lambda}[f(X_i)\mid\Pi=\pi]
&=
\int_{\mathbb R^d}
f(x)\sum_{j=1}^K\pi_j\phi_d(x-a_j)\,\mathrm dx\\
&=
\sum_{j=1}^K\pi_j
\int_{\mathbb R^d}f(x)\phi_d(x-a_j)\,\mathrm dx\\
&=
\sum_{j=1}^K\pi_jF(a_j)
=0,
\end{align*}
where the last equality follows from $F(a_j)=0$ for all $j\in[K]$. By the conditional distribution in \eqref{eq:app_amplification_randomization}, we obtain
\begin{align*}
\mathbb P_{a, \Lambda}(Y_i=1\mid\Pi=\pi)
&=
\mathbb E_{a, \Lambda}\left[
\mathbb P(Y_i=1\mid X_{1:m})
\mid\Pi=\pi
\right]\\
&=
\mathbb E_{a, \Lambda}\left[
\frac12+\frac{f(X_i)}{2B}
\middle|\Pi=\pi
\right]\\
&=
\frac12+
\frac1{2B}
\mathbb E_{a, \Lambda}[f(X_i)\mid\Pi=\pi]=\frac12.
\end{align*}
Since $X_1,\ldots,X_m$ are conditionally independent given $\Pi$ and the variables $Y_1,\ldots,Y_m$ are generated independently given $X_{1:m}$, they are also conditionally independent given $\Pi$. Moreover, each $Y_i$ follows $\operatorname{Bern}(1/2)$ conditionally on $\Pi=\pi$, for every $\pi$. Therefore,
\[
(Y_1,\ldots,Y_m)\mid\Pi=\pi
\sim
\operatorname{Bern}(1/2)^{\otimes m}.
\]
Integrating over $\Pi\sim\Lambda$, we obtain $Y_1,\ldots,Y_m
\overset{\mathrm{i.i.d.}}{\sim}
\operatorname{Bern}(1/2)$ for any probability distribution $\Lambda$ on $\mathbb S_K$. Equivalently, the reference distribution remains unchanged when $\Lambda$ and $\widehat\Lambda$ differ.

Similarly, under the model with topic locations $b$, conditional on $\Pi=\pi$, the observations $X_1,\ldots,X_m$ are independent with the distribution $\sum_{j=1}^K\pi_j\mathcal \phi(X-b_j)$. Consequently, the auxiliary variables $Y_1,\ldots,Y_m$ are also conditionally independent, with
\[
\begin{aligned}
\mathbb P_{b, \widehat \Lambda}(Y_i=1\mid\Pi=\pi)
=
\frac12+\frac1{2B}
\sum_{j=1}^K\pi_jF(b_j)=
\frac{1+u(\pi)}2,
\end{aligned}
\]
where $ u(\pi):=\sum_{j=1}^K\pi_j \dfrac{F(b_j)}{B}.$ 
Thus, conditional on $\Pi=\pi$, the number of successes
$S_Y:=\sum_{i=1}^mY_i$ follows
$\operatorname{Bin}(m,(1+u(\pi))/2)$. Consider the majority test that rejects the reference model when $S_Y>m/2$ and rejects with probability $1/2$ when $S_Y=m/2$. By the definition of $M_m$ and $\beta_m$ in Section~\ref{app:uniform_majority_response_bound}, its conditional rejection probability under $b$ is
\[
M_m\left(\frac{1+u(\pi)}2\right)
=
\frac12+\beta_m(u(\pi)).
\]
Averaging over $\widehat\Lambda$, the rejection probability under the alternative model $(b,\widehat\Lambda)$ is $\frac12+\mathbb E_{\widehat\Lambda}[\beta_m(u(\Pi))]$.
In contrast, under the reference model $a$, the rejection probability is $1/2$, as established above. Therefore, the difference in rejection probabilities between the two models is $E_{\widehat\Lambda}[\beta_m(u(\Pi))]$. Since the majority test is based on a randomized transformation of the observed document, the variational characterization of Total Variation distance gives
\[
\begin{aligned}
d_m\left((a,\Lambda),(b,\widehat \Lambda)\right) \geq
2\mathbb E_{\widehat \Lambda}[\beta_m(u(\Pi))]\geq
\frac18\mathbb E_{\widehat \Lambda}
\left[
1\wedge
\sqrt m\sum_{j=1}^K\Pi_j\dfrac{F(b_j)}{B}
\right],
\end{aligned}
\label{eq:app_amplification_tv}
\]
where the second inequality follows from Lemma~\ref{lem:majority}. Since $t\mapsto1\wedge\sqrt m\,t$ is concave on $[0,\infty)$ and $\sum_{j=1}^K\Pi_j=1$, Jensen's inequality gives
\[
1\wedge\sqrt m\sum_{j=1}^K\Pi_j\dfrac{F(b_j)}{B}
\geq
\sum_{j=1}^K\Pi_j
(1\wedge\sqrt m\cdot\dfrac{F(b_j)}{B}).
\]
Taking expectations with respect to $\widehat\Lambda$ and using $\widehat w_j=\mathbb E_{\widehat\Lambda}[\Pi_j]$, we obtain
\begin{equation}
d_m(a,b)
\geq
\frac18\sum_{j=1}^K
\widehat w_j
\left(
1\wedge
\frac{\sqrt m F(b_j)}B
\right).
\label{eq:app_amplification_weighted}
\end{equation}
Finally, using $w_j\geq w_{\min}$ and selecting an index maximizing $F(b_j)$ yields
\begin{equation}
d_m(a,b)
\geq
\frac{\widehat w_{\min}}8
\left(
1\wedge
\frac{\sqrt m}{B}
\max_{j\in[K]}F(b_j)
\right).
\label{eq:app_amplification_max}
\end{equation}
The corresponding bounds follow by interchanging $(a,\Lambda)$ and $(b,\widehat \Lambda)$ under the stated conditions.
\end{proof}

\subsection{Moment-Preserving Perturbation Paths}
\label{app:minimax-perturbations}

We construct local perturbations of topic locations and Dirichlet mean weights that preserve the first $2q-2$ moments of the population-weighted topic distribution. These perturbations provide the parameter alternatives used in the proof of Theorem~\ref{thm:minimax-local-lower}.

\begin{lemma}[Moment-preserving perturbation paths]
\label{lem:minimax-perturbation-paths}
For every integer $q\ge2$, there exist a reference configuration $(a,\alpha)$ satisfying the multi-cluster condition with a cluster $I_\ell$ of size $q$, and a smooth local path $(a(t),\alpha(t))$, $|t|\le t_0$, such that $(a(0),\alpha(0))=(a,\alpha)$ and the following properties hold:
\begin{enumerate}[i)]
\item The perturbation is restricted to $I_\ell$, with $\alpha_0(t)=\alpha_0$ and all parameters outside $I_\ell$ unchanged.

\item The first $2q-2$ moments of the population-weighted topic distribution remain unchanged:
\begin{equation}
\sum_{j=1}^K w_j(\alpha(t))a_j(t)^{\otimes k}
=
\sum_{j=1}^K w_j(\alpha)(a_j)^{\otimes k},
\qquad k=0,\ldots,2q-2.
\label{eq:minimax-local-path-moments}
\end{equation}

\item For sufficiently small $|t|$, the topic locations $a_j(t)$ remain pair-wise distinct, the Dirichlet parameters $\alpha(t)$ remain in $\mathcal A$, and
\begin{equation}
W_1(G_{a(t)},G_{a})\asymp\Delta|t|,
\qquad
\|w(\alpha(t))-w(\alpha)\|_1\asymp|t|.
\label{eq:minimax-local-path-separation}
\end{equation}
\end{enumerate}
The constants in these comparisons depend only on the fixed model and cluster parameters and are independent of $t$ and $\Delta$.
\end{lemma}

\begin{proof}
Fix a cluster $I_\ell\subseteq[K]$ with $|I_\ell|=q$ and a unit vector $e_1\in\mathbb R^d$. Choose distinct, uniformly bounded scalars $\xi_j$, $j\in I_\ell$, satisfying  $\min_{j \ne k \in I_\ell}|\xi_j-\xi_k|=1$, and set $a_j=\Delta\xi_je_1$. If $L>1$, choose the remaining clusters so that all between-cluster distances are bounded below by a positive constant independent of $\Delta$.

We construct a smooth path $(\xi_j(t),\alpha_j(t))_{j\in I_\ell}$ satisfying $(\xi_j(0),\alpha_j(0))=(\xi_j,\alpha_j)$ and
\begin{equation}
\sum_{j\in I_\ell}\alpha_j(t)\xi_j(t)^k
=
\sum_{j\in I_\ell}\alpha_j\xi_j^k,
\qquad \forall \, k=0,\ldots,2q-2.
\label{eq:minimax-normalized-moment-matching}
\end{equation}
To establish the existence of such a path, consider the $2q-1$ moment constraints in \eqref{eq:minimax-normalized-moment-matching} as functions of the $2q$ variables $(\alpha_j,\xi_j)_{j\in I_\ell}$. Their Jacobian at $(\alpha_j,\xi_j)_{j\in I_\ell}$ has rows
\begin{equation}
\left(
\big(\xi_j^k\big)_{j\in I_\ell},
\big(k\alpha_j\xi_j^{k-1}\big)_{j\in I_\ell}
\right),
\qquad \forall \, k=0,\ldots,2q-2,
\label{eq:minimax-confluent-jacobian}
\end{equation}
where the second block is zero for $k=0$.
We claim that this Jacobian has full row rank $2q-1$. Otherwise, there would exist coefficients $c_0,\ldots,c_{2q-2}$, not all zero, such that
\[
\sum_{k=0}^{2q-2}c_k\xi_j^k=0,
\qquad
\sum_{k=1}^{2q-2}kc_k\alpha_j\xi_j^{k-1}=0,
\qquad \forall \, j\in I_\ell.
\]
Since $\alpha_j>0$, the polynomial $P(x)=\sum_{k=0}^{2q-2}c_kx^k$ satisfies $P(\xi_j)=P'(\xi_j)=0$ for every $j\in I_\ell$. Hence $P$ has at least $2q$ roots counted with multiplicity, which is impossible for a nonzero polynomial of degree at most $2q-2$. Therefore, the Jacobian has rank $2q-1$. By the implicit-function theorem, the solution set of \eqref{eq:minimax-normalized-moment-matching} is locally a smooth one-dimensional manifold. We may therefore choose a nonconstant smooth path $(\xi_j(t),\alpha_j(t))_{j\in I_\ell}$, defined for $|t|\le t_0$, along which all the moment constraints are preserved.

We next verify that both the normalized locations and Dirichlet coordinates vary at nonzero first-order rates. Differentiating \eqref{eq:minimax-normalized-moment-matching} at $t=0$ gives
\begin{equation}
\sum_{j\in I_\ell}
\left[\alpha_j'(0)\xi_j^k
+
k\alpha_j\xi_j^{k-1}\xi_j'(0)
\right]
=0,
\qquad \forall \, k=0,\ldots,2q-2.
\label{eq:minimax-path-tangent-equations}
\end{equation}
Suppose first that $\alpha_j'(0)=0$ for every $j\in I_\ell$. Taking $k=1,\ldots,q$ in \eqref{eq:minimax-path-tangent-equations} yields
\[
\sum_{j\in I_\ell}\alpha_j\xi_j^{k-1}\xi_j'(0)=0,
\qquad \forall \, k=1,\ldots,q.
\]
Since the $\xi_j$ are distinct and $\alpha_j>0$, the coefficient matrix is an invertible weighted Vandermonde matrix. It follows that $\xi_j'(0)=0$ for every $j\in I_\ell$, contradicting the nonzero tangent direction of the chosen path. Similarly, if $\xi_j'(0)=0$ for every $j\in I_\ell$, the equations for $k=0,\ldots,q-1$ reduce to
\[
\sum_{j\in I_\ell}\xi_j^k\alpha_j'(0)=0,
\qquad \forall \, k=0,\ldots,q-1.
\]
The corresponding Vandermonde matrix is invertible, implying $\alpha_j'(0)=0$ for every $j\in I_\ell$, again a contradiction. Consequently, we have 
\[
\sum_{j\in I_\ell}|\xi_j'(0)|>0,
\qquad
\sum_{j\in I_\ell}|\alpha_j'(0)|>0.
\]
Since the reference locations $\xi_j$ are distinct and bounded, and $\alpha\in\mathcal{A}$, there exist constants $c,C>0$ and $t_0>0$ such that, for every $|t|\le t_0$,
\[
\max_{j\in I_\ell}|\xi_j(t)|\le C,\qquad
\min_{\substack{j,k\in I_\ell\\j\neq k}}|\xi_j(t)-\xi_k(t)|\ge c,
\qquad
\underline\alpha\le\alpha_j(t)\le\overline\alpha,\forall \,  j\in I_\ell.
\]
Furthermore, since $\sum_{j\in I_\ell}|\xi_j'(0)|>0$ and $\sum_{j\in I_\ell}|\alpha_j'(0)|>0$, the first-order Taylor expansions give
\[
\begin{aligned}
\sum_{j\in I_\ell}|\xi_j(t)-\xi_j|
&=|t|\sum_{j\in I_\ell}|\xi_j'(0)|+o(|t|),\\
\sum_{j\in I_\ell}|\alpha_j(t)-\alpha_j|
&=|t|\sum_{j\in I_\ell}|\alpha_j'(0)|+o(|t|).
\end{aligned}
\]
Consequently, after reducing $t_0$ if necessary,
\begin{equation}
\begin{aligned}
c|t|
&\le\sum_{j\in I_\ell}|\xi_j(t)-\xi_j|\le C|t|,\\
c|t|
&\le\sum_{j\in I_\ell}|\alpha_j(t)-\alpha_j|\le C|t|,
\end{aligned}
\label{eq:minimax-normalized-path-separation}
\end{equation}
where $c,C>0$ are independent of $t$ and $\Delta$. We now define the perturbation of the Gaussian admixture parameters by
\[
a_j(t)=\Delta\xi_j(t)e_1,\qquad \forall j\in I_\ell,
\]
and set $a_j(t)=a_j$ and $\alpha_j(t)=\alpha_j$ for every $j\notin I_\ell$. Taking $k=0$ in \eqref{eq:minimax-normalized-moment-matching} shows that
$
\sum_{j\in I_\ell}\alpha_j(t)
=
\sum_{j\in I_\ell}\alpha_j.
$
Since the remaining Dirichlet coordinates are unchanged, we obtain $\alpha_0(t)=\alpha_0$ for every $|t|\le t_0$. Consequently, we have
\[
w_j(\alpha(t))
=
\frac{\alpha_j(t)}{\alpha_0},
\qquad \forall \, j\in[K].
\]
For every $k=0,\ldots,2q-2$, the moment identities in \eqref{eq:minimax-normalized-moment-matching} imply
\[
\begin{aligned}
\sum_{j=1}^K w_j(\alpha(t)) a_j(t)^{\otimes k}
&=
\frac{\Delta^k}{\alpha_0}
\sum_{j\in I_\ell}\alpha_j(t)\xi_j(t)^k e_1^{\otimes k}
+
\sum_{j\notin I_\ell}w_j(\alpha)a_j^{\otimes k}\\
&=
\frac{\Delta^k}{\alpha_0}
\sum_{j\in I_\ell}\alpha_j\xi_j^k e_1^{\otimes k}
+
\sum_{j\notin I_\ell}w_j(\alpha)a_j^{\otimes k}\\
&=
\sum_{j=1}^K w_j(\alpha)a_j^{\otimes k}.
\end{aligned}
\]
Thus, the first $2q-2$ moments of the population-weighted topic distribution remain unchanged, establishing \eqref{eq:minimax-local-path-moments}.

It remains to verify the parameter separation bounds. Since the normalized locations $\xi_j(t)$ remain ordered and pairwise separated, and the remaining clusters are macroscopically separated, the optimal Wasserstein matching between $G_{ a(t)}$ and $G_{a}$ pairs each perturbed location with its corresponding reference location for sufficiently small $|t|$. Therefore,
\[
\begin{aligned}
W_1(G_{ a(t)},G_{a})
=
\frac1K\sum_{j\in I_\ell}\| a_j(t)-a_j\|=
\frac{\Delta}{K}\sum_{j\in I_\ell}|\xi_j(t)-\xi_j|
\asymp\Delta|t|,
\end{aligned}
\]
where the last relation follows from \eqref{eq:minimax-normalized-path-separation}. Similarly, since $\alpha_0(t)=\alpha_0$ and $\alpha_j(t)=\alpha_j$ for $j\notin I_\ell$,
\[
\begin{aligned}
\|w(\alpha(t))-w(\alpha)\|_1
=
\frac{1}{\alpha_0}
\sum_{j\in I_\ell}|\alpha_j(t)-\alpha_j|\asymp|t|.
\end{aligned}
\]
Finally, the boundedness and smoothness of $\xi_j(t)$ and $\alpha_j(t)$ imply that, for every $|t|\le t_0$,
\[
\max_{j,k\in I_\ell}\| a_j(t)- a_k(t)\|\le C_0\Delta,
\qquad
\max_{j\in I_\ell}\left\|\frac{d}{dt}a_j(t)\right\|\le C\Delta,
\qquad
\max_{j\in I_\ell}\left|\frac{d}{dt}w_j(\alpha(t))\right|\le C.
\]
These bounds are uniform in $\Delta$ because the normalized perturbation path does not depend on $\Delta$. By choosing $\alpha \in \mathrm{int}(\mathcal{A}$ and taking $t_0$ sufficiently small, we also ensure $\alpha(t)\in\mathcal A$. Hence the constructed path satisfies all the stated properties.
\end{proof}

\subsection{Document-Level KL Comparisons}
\label{app:minimax-kl}

We first establish an upper bound on the Kullback--Leibler divergence between two document distributions by using the P\'olya-urn representation introduced in Appendix~\ref{app:minimax-polya}. The key observation is that, when the total Dirichlet concentration is unchanged, the two models induce the same distribution over the P\'olya-urn partition.

\begin{lemma}[Document-level KL comparison]
\label{lem:minimax-partition}
Let $(a,\alpha)$ and $(\widehat a,\widehat\alpha)$ be two parameter configurations satisfying $\widehat\alpha_0=\alpha_0$. Then, for every $m\ge1$,
\begin{equation}
\begin{aligned}
\mathrm{KL}\left(
p_{a,\alpha}^{(m)}
\,\middle\|\,
p_{\widehat a,\widehat\alpha}^{(m)}
\right)\le
\mathbb E_{\alpha_0}
\left[
\sum_{B\in\mathcal P_m}
\mathrm{KL}\left(
\phi_{1/|B|}*H_{a,\alpha}
\,\middle\|\,
\phi_{1/|B|}*H_{\widehat a,\widehat\alpha}
\right)
\right],
\end{aligned}
\label{eq:minimax-partition-comparison}
\end{equation}
where $\phi_{1/s}$ denotes the density of $\mathcal N_d(0,I_d/s)$ and $H_{a,\alpha}=\sum_{j=1}^K w_j(\alpha)\delta_{a_j}$. 
\end{lemma}

\begin{proof}
Under the P\'olya-urn representation, a document is generated by first sampling the random partition $\mathcal P_m$ and then independently assigning a topic location to each block according to $H_{a,\alpha}$. Conditional on the partition and the assigned locations, all observations are independent Gaussian variables with covariance $I_d$.

Since $\widehat\alpha_0=\alpha_0$, the distribution of $\mathcal P_m$ is identical under the two parameter configurations. By the data-processing inequality and the chain rule for KL divergence, we obtain that 
\[
\begin{aligned}
\mathrm{KL}\left(
p_{a,\alpha}^{(m)}
\,\middle\|\,
p_{\widehat a,\widehat\alpha}^{(m)}
\right)\le
\mathbb E_{\alpha_0}
\left[
\mathrm{KL}\left(
p_{a,\alpha}^{(m)}(\cdot\mid\mathcal P_m)
\,\middle\|\,
p_{\widehat a,\widehat\alpha}^{(m)}(\cdot\mid\mathcal P_m)
\right)
\right].
\end{aligned}
\]
Conditional on $\mathcal P_m$, the observations belonging to different blocks are independent. For a block $B$ containing $s=|B|$ observations, its sample mean has marginal density $\phi_{1/s}*H_{a,\alpha}$. Moreover, the Gaussian residuals within the block are independent of the sample mean, and their joint distribution does not depend on $(a,\alpha)$. Consequently, we have 
\[
\begin{aligned}
\mathrm{KL}\left(
p_{a,\alpha}^{(m)}(\cdot\mid\mathcal P_m)
\,\middle\|\,
p_{\widehat a,\widehat\alpha}^{(m)}(\cdot\mid\mathcal P_m)
\right)=
\sum_{B\in\mathcal P_m}
\mathrm{KL}\left(
\phi_{1/|B|}*H_{a,\alpha}
\,\middle\|\,
\phi_{1/|B|}*H_{\widehat a,\widehat\alpha}
\right).
\end{aligned}
\]
Taking expectations over $\mathcal P_m$ establishes \eqref{eq:minimax-partition-comparison}. 
\end{proof}
We next establish a KL bound for local perturbations that preserve the low-order moments of the population-weighted topic distribution. Combined with Lemma~\ref{lem:minimax-partition}, this yields an explicit dependence on the document length through the block-size moment $L_{m,r}(\alpha_0)$.

\begin{lemma}[KL bound under moment cancellation]
\label{lem:minimax-moment-kl}
Let $(a,\alpha)\in B_d(R)^K\times\mathcal A$, and consider a continuously differentiable path $(\widehat a(t),\widehat\alpha(t))$, $|t|\le t_0$, satisfying $(\widehat a(0),\widehat\alpha(0))=(a,\alpha)$ and $\widehat\alpha_0(t)=\alpha_0$. 
Suppose the perturbation is restricted to a cluster $I_\ell$ of size $q\ge2$, with all locations and Dirichlet coordinates outside $I_\ell$ unchanged. Assume that there exists a constant $C>0$, independent
of $t$ and $\Delta$, such that, for every $|t|\le t_0$,
\begin{equation}
\begin{aligned}
\max_{j,k\in I_\ell}
\|\widehat a_j(t)-\widehat a_k(t)\|
\le C_0\Delta, \qquad 
\max_{j\in I_\ell}
\left\|\frac{d}{dt}\widehat a_j(t)\right\|
\le C\Delta, \qquad 
\max_{j\in I_\ell}
\left|\frac{d}{dt}w_j(\widehat\alpha(t))\right|
\le C.
\end{aligned}
\label{eq:minimax-local-path-regularity}
\end{equation}
Furthermore, suppose that
$\widehat\alpha(t)\in\mathcal A$
for all $|t|\le t_0$. For some integer $r\ge1$, assume that the first $r-1$ moments of the population-weighted topic distribution remain unchanged along the path, namely,
\begin{equation}
\sum_{j=1}^K
w_j(\widehat\alpha(t))
\widehat a_j(t)^{\otimes k}
=
\sum_{j=1}^K
w_j(\alpha)
(a_j)^{\otimes k},\forall \,  k=0,\ldots,r-1.
\label{eq:minimax-moment-matching}
\end{equation}
Then, for every integer $s\ge1$, we have 
\begin{equation}
\begin{aligned}
\mathrm{KL}\left(
\phi_{1/s}*H_{\widehat a(t),\widehat\alpha(t)}
\,\middle\|\,
\phi_{1/s}*H_{a,\alpha}
\right)\le
Ct^2(s\Delta^2)^r e^{Cs\Delta^2}.
\end{aligned}
\label{eq:minimax-block-cancellation}
\end{equation}
Consequently, for every $m\ge1$,
\begin{equation}
\begin{aligned}
\mathrm{KL}\left(
p_{\widehat a(t),\widehat\alpha(t)}^{(m)}
\,\middle\|\,
p_{a,\alpha}^{(m)}
\right)\le
Ct^2\Delta^{2r}
L_{m,r}(\alpha_0)e^{Cm\Delta^2}.
\end{aligned}
\label{eq:minimax-document-cancellation}
\end{equation}
Both inequalities also hold with their KL arguments interchanged. The constants are independent of $t$, $s$, $m$, and $\Delta$.
\end{lemma}

\begin{proof}
Fix $s\ge1$ and choose any $j_0\in I_\ell$. Since $w_{j_0}(\alpha) >0$, we have 
$
(\phi_{1/s}*H_{a,\alpha})(x)
\ge
c\,\phi_{1/s}(x-a_{j_0}).
$
Using $\mathrm{KL}(P\|Q)\le\chi^2(P\|Q)$, we obtain
\begin{equation}
\begin{aligned}
&\mathrm{KL}\left(
\phi_{1/s}*H_{\widehat a(t),\widehat\alpha(t)}
\,\middle\|\,
\phi_{1/s}*H_{a,\alpha}
\right)\\
&\quad\le
C\int_{\mathbb R^d}
\frac{
\left[
(\phi_{1/s}*H_{\widehat a(t),\widehat\alpha(t)})(x)
-
(\phi_{1/s}*H_{a,\alpha})(x)
\right]^2
}{
\varphi_{1/s}(x-a_{j_0})
}\dd x.
\end{aligned}
\label{eq:minimax-chi-square-comparison}
\end{equation}
By the Gaussian--Hermite expansion centered at $a_{j_0}$, the integral in \eqref{eq:minimax-chi-square-comparison} equals
\begin{equation}
\begin{aligned}
\sum_{k=0}^{\infty}
\frac{s^k}{k!}
\Bigg\|
\sum_{j=1}^K
w_j(\widehat\alpha(t))
\bigl(\widehat a_j(t)-a_{j_0}\bigr)^{\otimes k}-
\sum_{j=1}^K
w_j(\alpha)
\bigl(a_j-a_{j_0}\bigr)^{\otimes k}
\Bigg\|_{\mathrm{HS}}^2.
\end{aligned}
\label{eq:minimax-hermite-expansion}
\end{equation}
Here, the zeroth tensor power is interpreted as $1$. For every $k<r$, the moment identities in
\eqref{eq:minimax-moment-matching} yield
\begin{equation}
\sum_{j=1}^K w_j(\widehat\alpha(t))
\bigl(\widehat a_j(t)-a_{j_0}\bigr)^{\otimes k}
=
\sum_{j=1}^K w_j(\alpha)
\bigl(a_j-a_{j_0}\bigr)^{\otimes k}.
\label{eq:minimax-centered-moment-matching}
\end{equation}
Indeed, expanding the tensor powers around $a_{j_0}$
expresses each centered moment of order $k$ as a
linear combination of the uncentered moments of
orders $0,\ldots,k$, all of which agree by
\eqref{eq:minimax-moment-matching}. Consequently,
the terms corresponding to $k<r$ in
\eqref{eq:minimax-hermite-expansion} are zero. Since the topic locations and mean weights outside $I_\ell$
remain unchanged, the moment difference in
\eqref{eq:minimax-hermite-expansion} reduces to
\[
\begin{aligned}
\sum_{j\in I_\ell}
\Big[
w_j(\widehat\alpha(t))
\bigl(\widehat a_j(t)-a_{j_0}\bigr)^{\otimes k}-
w_j(\alpha)
\bigl(a_j-a_{j_0}\bigr)^{\otimes k}
\Big].
\end{aligned}
\]
We first bound each summand. By the cluster diameter
condition and \eqref{eq:minimax-local-path-regularity},
for every $j\in I_\ell$ and $|t|\le t_0$, we have 
\[
\begin{aligned}
\|\widehat a_j(t)-a_{j_0}\|
\le
\|\widehat a_j(t)-\widehat a_{j_0}(t)\|
+
\|\widehat a_{j_0}(t)-a_{j_0}\|\le
C_0\Delta+C|t|\Delta
\le C\Delta.
\end{aligned}
\]
Moreover, for every integer $k\ge1$, the product rule
and the derivative of the tensor power yield
\[
\begin{aligned}
&\left\|
\frac{d}{dt}
\left[
w_j(\widehat\alpha(t))
\bigl(\widehat a_j(t)-a_{j_0}\bigr)^{\otimes k}
\right]
\right\|_{\mathrm{HS}}\\
&\quad\le
\left|\frac{d}{dt}w_j(\widehat\alpha(t))\right|
\|\widehat a_j(t)-a_{j_0}\|^k+
k\,w_j(\widehat\alpha(t))
\left\|\frac{d}{dt}\widehat a_j(t)\right\|
\|\widehat a_j(t)-a_{j_0}\|^{k-1}\\
&\quad\le
C(C\Delta)^k+Ck\Delta(C\Delta)^{k-1}\\
&\quad\le Ck(C\Delta)^k.
\end{aligned}
\]
Integrating this bound from $0$ to $t$, using
$(\widehat a(0),\widehat\alpha(0))=(a,\alpha)$,
and summing over $j\in I_\ell$ gives
\begin{equation}
\begin{aligned}
\Bigg\|
\sum_{j=1}^K
w_j(\widehat\alpha(t))
\bigl(\widehat a_j(t)-a_{j_0}\bigr)^{\otimes k} -
\sum_{j=1}^K
w_j(\alpha)
\bigl(a_j-a_{j_0}\bigr)^{\otimes k}
\Bigg\|_{\mathrm{HS}}
\le
C|t|k(C\Delta)^k,
\end{aligned}
\label{eq:minimax-moment-difference-bound}
\end{equation}
where the constant depends on the fixed cluster configurations
but is independent of $t$, $k$, and $\Delta$.

By the moment-matching condition
\eqref{eq:minimax-moment-matching}, the terms
of orders $k<r$ in the Gaussian--Hermite expansion
vanish. Substituting
\eqref{eq:minimax-moment-difference-bound}
into \eqref{eq:minimax-hermite-expansion}, we obtain
\[
\begin{aligned}
\int_{\mathbb R^d}
\frac{
\left[
(\varphi_{1/s}*H_{\widehat a(t),\widehat\alpha(t)})(x)
-
(\varphi_{1/s}*H_{a,\alpha})(x)
\right]^2
}{
\varphi_{1/s}(x-a_{j_0})
}\dd x \le
Ct^2\sum_{k=r}^{\infty}
\frac{k^2(Cs\Delta^2)^k}{k!} = Ct^2(s\Delta^2)^r e^{Cs\Delta^2}.
\end{aligned}
\]
Combining this estimate with
\eqref{eq:minimax-chi-square-comparison}
establishes \eqref{eq:minimax-block-cancellation}. Applying Lemma~\ref{lem:minimax-partition} to the two configurations $(\widehat a(t),\widehat\alpha(t))$ and $(a,\alpha)$, and using $|B|\le m$, gives
\[
\begin{aligned}
\mathrm{KL}\left(
p_{\widehat a(t),\widehat\alpha(t)}^{(m)}
\,\middle\|\,
p_{a,\alpha}^{(m)}
\right)
&\le
Ct^2\Delta^{2r}
\mathbb E_{\alpha_0}
\left[
\sum_{B\in\mathcal P_m}
|B|^r e^{C|B|\Delta^2}
\right]\\
&\le
Ct^2\Delta^{2r}e^{Cm\Delta^2}
\mathbb E_{\alpha_0}
\left[
\sum_{B\in\mathcal P_m}|B|^r
\right]=
Ct^2\Delta^{2r}
L_{m,r}(\alpha_0)e^{Cm\Delta^2},
\end{aligned}
\]
which proves \eqref{eq:minimax-document-cancellation}.
\end{proof}

\section{Proofs of Inverse Inequalities}
\label{app:inverse_inequalities}
\subsection{Proof of Inverse Bound without Cluster Condition}\label{app:inverse_inverse_bound_without_cluster_condition}
\begin{proof}[Proof of Theorem~\ref{thm:inverse_topic_inverse}]
Let $w_j^*:=\mathbb E_{\Lambda^*}[\Pi_j]$ and
$\widehat w_j:=\mathbb E_\Lambda[\Pi_j]$ denote the
mean topic weights under the true and fitted models,
respectively. By assumption \eqref{eq:alpha_mean_weight_floor}, we have 
\[
w_{\min}^*:=\min_{j\in[K]}w_j^*\ge w_{\min},
\qquad
\widehat w_{\min}:=\min_{j\in[K]}\widehat w_j
\ge w_{\min}.
\]
We first establish the inverse inequality for bounded
fitted topic locations and then extend it to arbitrary
fitted configurations.  Throughout the proof, $\Delta$ denotes the minimum pairwise separation of the true topic locations.

\noindent\textbf{Step 1. Topic matching.}
Suppose there exists a permutation $\tau\in\mathfrak S_K$ attaining the minimum transportation cost in $W_1(G_{\widehat a},G_{a^*})$ such that
\begin{equation}\label{eq:topic_matching_0}
    \|\widehat a_{\tau(j)}-a_j^*\|
\le\frac{\Delta}{4},\forall 1 \le  j\le K.
\end{equation}
Therefore, for any $j\ne k$, the triangle inequality gives
\begin{align}
\|\widehat a_{\tau(j)}-a_k^*\|
&\ge \|a_j^*-a_k^*\| - \|\widehat a_{\tau(j)} - a_j^*\| \ge \frac34\|a_j^*-a_k^*\|\label{ine:triangle_1}\\   \|\widehat a_{\tau(j)}-\widehat a_{\tau (k)}\| &\ge \|\widehat a_{\tau(j)}-a_k^*\| - \|\widehat a_{\tau(k)} - a^*_k\| \ge\frac12\|a_j^*-a_k^*\|.\label{ine:triangle_2}
\end{align}
Since $\|a_j^*\| \le R$ and $\|a_i^* - a_j^*\| \ge \Delta$ for all $1 \le i \ne j \le K$, we deduce that $\Delta \le 2R$ and $\|\widehat a_{\tau(j)
}\| \le R + \Delta/4 \le 3R/2$. 
Consequently, all fitted locations are pair-wise distinct. We now construct a polynomial whose Gaussian convolution vanishes at every true topic and takes prescribed nonnegative values at the fitted topics. For each $j$ with $\|\widehat a_{\tau(j)} - a_j^*\|>0$, define
$u_j:=\frac{\widehat a_{\tau(j)}-a_j^*}{\|\widehat a_{\tau(j)} - a_j^*\|}.$ For $k\ne j$, we define 
\begin{align}
    L_{jk}(t)
&:=
\left\langle
\frac{\widehat a_{\tau(j)}-a_k^*}
{\|\widehat a_{\tau(j)}-a_k^*\|},
t-a_k^*
\right\rangle, \label{eq:affine_1}\\ 
M_{jk}(t)
&:=
\left\langle
\frac{\widehat a_{\tau(j)}-\widehat a_{\tau(k)}}
{\|\widehat a_{\tau(j)}-\widehat a_{\tau(k)}\|},
t-\widehat a_{\tau(k)}
\right\rangle. \label{eq:affine_2}\\
\rho_j(a^*)
&:=
\prod_{k\ne j}\|a_j^*-a_k^*\|^2. \\
Q(t) &:=
\sum_{j:\|\widehat a_{\tau(j)} - a_j^*\|>0}
\frac{
\rho_j(a^*)e^{\|\widehat a_{\tau(j)}\|^2/4}
\langle u_j,t-a_j^*\rangle
\prod_{k\ne j}L_{jk}(t)M_{jk}(t)
}{
\prod_{k\ne j}
\|\widehat a_{\tau(j)}-a_k^*\|
\|\widehat a_{\tau(j)}-\widehat a_{\tau(k)}\|
}.
\end{align}
The polynomial $Q$ has degree at most $2K-1$ in $t$.  For each $j$, the factor
$\langle u_j,t-a_j^*\rangle$ vanishes at $a_j^*$,
while $L_{jk}(a_k^*)=0$ for $k\ne j$.
Similarly, $M_{jk}(\widehat a_{\tau(k)})=0$ for $k\ne j$.
Evaluating the remaining term at
$t=\widehat a_{\tau(j)}$ therefore yields
\[
Q(a_j^*)=0,
\qquad
e^{-\|\widehat a_{\tau(j)}\|^2/4}
Q(\widehat a_{\tau(j)})
=
\rho_j(a^*)\|\widehat a_{\tau(j)} - a_j^*\|,
\forall\, 1 \le j \le K.
\]
We next establish a uniform bound on the coefficients of $Q$. Inequalities \eqref{ine:triangle_1} and \eqref{ine:triangle_2} imply that
$$\prod_{k\ne j}
\|\widehat a_{\tau(j)}-a_k^*\|
\|\widehat a_{\tau(j)}-\widehat a_{\tau(k)}\|
\ge
\left(\frac38\right)^{K-1}
\prod_{k\ne j}\|a_j^*-a_k^*\|^2=
\left(\frac38\right)^{K-1}\rho_j(a^*). $$
Let $S := \mathrm{span}\{\widehat a_1, \ldots, \widehat a_K, a^*_1,\ldots, a^*_K\}$ be the linear span of the true and fitted topic locations, with $r:= \dim(S)\le 2K$. In an orthonormal basis of $S$, each normalized affine product in \eqref{eq:affine_1} or \eqref{eq:affine_2} can be written as
$L(t)=\langle v,t-c\rangle$, where $\|v\|=1$ and $\|c\|\le 3R/2$. By the Cauchy--Schwarz inequality,
\[
|L|_{\mathrm{coef}}
\le
\sum_{\ell=1}^r|v_\ell|
+|\langle v,c\rangle|
\le
\sqrt r+3R/2
\le
\sqrt{2K}+3R/2.
\] Moreover, since $\|\widehat a_{\tau(j)}\| \le 3R/2$, we have
$e^{\|\widehat a_{\tau(j)}\|^2/4}\le e^{9R^2/16}$. Each summand of $Q$ contains $2K-1$ normalized affine factors, whose coefficient norms are bounded by $\sqrt{2K}+3R/2$. Using the submultiplicativity of the coefficient norm, we obtain that 
\begin{align}\label{eq:q_coef}
|Q|_{\mathrm{coef}}
&\le
\sum_{j:h_j>0}
\frac{
\rho_j(a^*)e^{9R^2/16}
(\sqrt{2K}+3R/2)^{2K-1}
}{
\prod_{k\ne j}
\|\widehat a_{\tau(j)}-a_k^*\|
\|\widehat a_{\tau(j)}-\widehat a_{\tau(k)}\|
} \nonumber\\
&\le
K e^{9R^2/16}
\left(\frac83\right)^{K-1}
\left(\sqrt{2K}+3R/2\right)^{2K-1} \nonumber \\
&\le C(K,R).   
\end{align} 
The second inequality follows from the denominator bound, which cancels $\rho_j(a^*)$ in the numerator. Now, let $P_S$ denote the orthogonal projection onto $S$.
Applying Lemma~\ref{lem:RKHS} on $S$ and composing
the resulting function with $P_S$, we obtain a
bounded measurable function $f:\mathbb R^d\to\mathbb R$
with $\|f\|_\infty\le B_*(K,R)$, whose Gaussian
convolution $F(t):= \mathbb E_{X\sim\mathcal N_d(t,I_d)}[f(X)] = e^{-\|t\|^2/4}Q(t),\forall t\in S$ satisfies
\[
F(a_j^*)=0,
\qquad
F(\widehat a_{\tau(j)})
=
\rho_j(a^*)\|\widehat a_{\tau(j)} - a_j^*\|\ge0, \forall 1 \le j \le K.
\]
The permutation $\tau$ specifies the matching between the true and fitted topic locations, while the fitted mean weights retain their original indexing. In particular, we have 
\[
F(\widehat a_i)
=
\rho_{\tau^{-1}(i)}(a^*) \|\widehat a_i - a^*_{\tau^{-1}(i)}\|,
\forall \, 1 \le i\in K.
\]

Applying Lemma~\ref{lem:amplification} with
$(a^*,\Lambda^*)$ as the reference model and
$(\widehat a,\Lambda)$ as the alternative model,
and using $\widehat w_{\min}\ge w_{\min}$, we obtain
\begin{equation}\label{eq:topic_matching_1}
d_m\bigl((a^*,\Lambda^*),(\widehat a,\Lambda)\bigr)
\ge
\frac{\widehat w_{\min}^*}{8}
\left(
1\wedge
\frac{\sqrt m}{B_*(K,R)}
\max_{j\in[K]}\rho_j(a^*)\|\widehat a_{\tau(j)} - a_j^*\|
\right).
\end{equation}
Since all terms $\rho_j(a^*)\|\widehat a_{\tau(j)} - a_j^*\|$ are
nonnegative, we have
\begin{equation}\label{eq:topic_matching_2}
    \max_{j\in[K]}\rho_j(a^*)\|\widehat a_{\tau(j)} - a_j^*\|
\ge
\frac1K\sum_{j=1}^K\rho_j(a^*)\|\widehat a_{\tau(j)} - a_j^*\|. 
\end{equation}
Moreover,  by the definition of $\Delta$, we have $\rho_j(a^*)\ge\Delta^{2K-2}$ for all
$j\in[K]$. Since $\tau$ is the optimal assignment, we deduce that 
\begin{equation}\label{eq:topic_matching_3}
    \frac1K\sum_{j=1}^K\rho_j(a^*)\|\widehat a_{\tau(j)} - a_j^*\| \ge \Delta^{2K-2}\cdot  \frac1K \sum_{j=1}^K \|\widehat a_{\tau(j)} - a_j^*\| = \Delta^{2K-2} \cdot W_1(G_{\widehat a},G_{a^*}). 
\end{equation}
Combining all inequalities \eqref{eq:topic_matching_1}, \eqref{eq:topic_matching_2}, and \eqref{eq:topic_matching_3} together, we have
\begin{equation}\label{eq:app_global_matched_bound}
d_m\bigl((a^*,\Lambda^*),(\widehat a,\Lambda)\bigr)
\ge
c_1(K,R)w_{\min}
\left(
1\wedge
\sqrt m\,\Delta^{2K-2}
W_1(G_{\widehat a},G_{a^*})
\right),
\end{equation}
where $c_1(K,R)$ depends on $K, R$. 

\noindent\textbf{Step 2. Without topic matching.}
Suppose no matching permutation satisfies the distance condition \eqref{eq:topic_matching_0}. As a result, there exists at least one ball $B(a_j^*,\Delta/4)$, contains no fitted topic. 
\[ B(a_j^*,\Delta/4) \cap\{\widehat a_1,\ldots,\widehat a_K\} = \varnothing.
\]
Fix such an index $j$ and form the collection
\[
Z
:=
\{\widehat a_1,\ldots,\widehat a_K\}
\cup\{a_k^*:k\ne j\}.
\]

\noindent\textbf{Case 2.1.} All the fitted support $\widehat a_j$ belongs to $B_d(M)$, with $M=R+\sqrt{8\log(4/w_{\min})}$. Now, on the support span $S = \mathrm{span}\{\widehat a_1, \ldots, \widehat a_K, a_1^*, \ldots, a_K^*\}$, since $\|a_j^* - z\| \ge \Delta/4$ for $z \in Z$, we define
\[
Q_j(t)
:=
\prod_{z\in Z}
\left\langle
\frac{a_j^*-z}{\|a_j^*-z\|},
t-z
\right\rangle.
\]
Then, we have $Q_j(z) = 0, \forall \, z \in Z$ and $ Q_j(a_j^*) = \prod_{z\in Z}\|a_j^*-z\|>0.$ 
The polynomial $Q_j$ has degree $2K-1$. Since all points in $Z$ lie in $B_d(M)$ and $\dim(S)\le2K$, each normalized affine factor has coefficient norm at most $\sqrt{2K}+M$. Similar to the \eqref{eq:q_coef}, there exist a coefficient $C(K,M)$ independently of $d$ and $\Delta$ such that $|Q_j|_{\mathrm{coef}}\le C(K,M).$ By Lemma~\ref{lem:RKHS}, there exists a bounded measurable function $f_j$ whose Gaussian convolution satisfies
\[
F_j(t)
:=
\mathbb E_{X\sim\mathcal N_d(t,I_d)}[f_j(X)]
=
e^{-\|t\|^2/4}Q_j(t), \forall \, t \in S,
\]
with $\|f_j\|_\infty\le B(K,M)$. Furthermore, we also have
\[
F_j(\widehat a_i)=0, \forall \, i\in[K],
\qquad
F_j(a_k^*)=0, \forall \, k\ne j,
\qquad
F_j(a_j^*)>0.
\]
Let $D=\max\left\{
\max_{i,j\in[K]}\|a_i^*-a_j^*\|,
\max_{i,j\in[K]}\|\widehat a_i-\widehat a_j\|,
\max_{i,j\in[K]}\|a_i^*-\widehat a_j\|
\right\}$ denote the diameter of the union of the true and fitted topic locations. Consequently, there at least one point in $Z$ is at distance at least $D/2$ from $a_j^*$. All remaining factors in
$Q_j(a_j^*)$ are at least $\Delta/4$.
Using $\|a_j^*\|\le R$, we therefore obtain
\begin{align}\label{eq:inverse_without_topic_matching_0}
F_j(a_j^*)
=
e^{-\|a_j^*\|^2/4}
\prod_{z\in Z}\|a_j^*-z\|&\ge
e^{-R^2/4}\frac{D}{2}
\left(\frac{\Delta}{4}\right)^{|Z|-1} \nonumber\\
&\ge
e^{-R^2/4}\frac{D}{2}
\min\left\{1,\frac{\Delta}{4}\right\}^{2K-2} \nonumber\\
&\ge
c(K,R)\Delta^{2K-2}
W_1(G_{\widehat a},G_{a^*}),
\end{align}
where the final inequality follows from
$W_1(G_{\widehat a},G_{a^*})\le D$.

We now apply Lemma~\ref{lem:amplification} with the roles of the true and fitted configurations interchanged. Since $F_j$ vanishes at every fitted location and is nonnegative at all true locations, we obtain
\begin{equation}\label{eq:inverse_without_topic_matching_1}
d_m\bigl((a^*,\Lambda^*),(\widehat a,\Lambda)\bigr)
\ge
\frac{w_{\min}^*}{8}
\left(
1\wedge
\frac{\sqrt m\,F_j(a_j^*)}{B(K,M)}
\right).
\end{equation}
Combining the obtained bound \eqref{eq:inverse_without_topic_matching_1} with the preceding lower bound on $F_j(a_j^*)$ in \eqref{eq:inverse_without_topic_matching_0} gives
\begin{equation}
d_m\bigl((a^*,\Lambda^*),(\widehat a,\Lambda)\bigr)
\ge
c_2(K,R,w_{\min})w_{\min}
\left(
1\wedge
\sqrt m\,\Delta^{2K-2}
W_1(G_{\widehat a},G_{a^*})
\right).
\label{eq:app_global_unmatched_bound}
\end{equation}
\noindent\textbf{Case 2.2.} There exists $j\in[K]$ such that
$\|\widehat a_j\|>M$.  Now, we write $M = R +T$, where $T =\sqrt{8 \log (4/w_{\min})}$. Consider the event
\[
E:=\left\{
\langle \widehat a_j / \|\widehat a_j\|,X\rangle>R+\frac{T}{2}
\right\}.
\]
Since $\|a_k^*\|\le R$ for every $k\in[K]$, the Gaussian
tail bound yields
\[
P_{a^*, \Lambda^*}^{(m)}(E) = \sum_{k=1}^K w_k^*\overline{\Phi}\left(R+\dfrac{T}{2} - \langle\widehat a_j / \|\widehat a_j\|,a^*_k\rangle\right) \le \overline{\Phi}(T/2)
\le \exp\left(-\frac{T^2}{8}\right)
=\frac{w_{\min}}{4}.
\]
On the other hand, since $\langle \widehat a_j/\|\widehat a_j\|,\widehat a_j\rangle
=\|\widehat a_j\|>R+T$, we obtain that 
\[
P_{\widehat a, \Lambda}^{(m)}(E) =\sum_{k=1}^K \widehat w_k \Phi\left(\langle\widehat a_j/\|\widehat a_j\|, \widehat a_k\rangle - R - \dfrac{T}{2}\right) \ge w_{\min} \cdot \Phi(T/2) \ge  \frac{w_{\min}}{2}.
\]
Consequently, we deduce that 
\[
d_m\bigl((a^*,\Lambda^*),(\widehat a,\Lambda)\bigr)
\ge
2\left|
\mathbb P_{\widehat a,\Lambda}(E)
-\mathbb P_{a^*,\Lambda^*}(E)
\right|
\ge\frac{w_{\min}}{2}.
\]
Since $1\wedge\sqrt m\,\Delta^{2K-2} W_1(G_{\widehat a},G_{a^*})\le1,$
the desired inverse inequality follows. Combining with \eqref{eq:app_global_matched_bound} and \eqref{eq:app_global_unmatched_bound} completes the proof.
\end{proof}

\subsection{Proof of Inverse Bound under Separated Clusters}
\label{app:inverse_inverse_bound_with_cluster_condition}

\begin{proof}[Proof of Theorem~\ref{thm:cluster_inverse_topic_inverse}]
Let $w_j^*:=\mathbb E_{\Lambda^*}[\Pi_j]$ and
$\widehat w_j:=\mathbb E_\Lambda[\Pi_j]$
denote the mean topic weights under the true and fitted models, respectively. By \eqref{eq:alpha_mean_weight_floor}, we have
\[
w_{\min}^*:=\min_{j\in[K]}w_j^*\ge w_{\min},
\qquad
\widehat w_{\min}:=\min_{j\in[K]}\widehat w_j\ge w_{\min}.
\]
We write $A_\ell:=\{a_j^*:j\in I_\ell\}$,
$s_\ell:=|I_\ell|$, and $q:=\max_{\ell\in[L]}s_\ell$. 

\noindent\textbf{Step 1. Topic matching.}
Suppose there exists an optimal matching permutation
$\tau\in\mathfrak S_K$ satisfying
\[
\|\widehat a_{\tau(j)}-a_j^*\|
\le\frac{\Delta}{4}, \forall \, 1 \le j \le K. 
\]
Applying the same construction as in the proof of Theorem~\ref{thm:inverse_topic_inverse}, with $(a^*,\Lambda^*)$ as the reference model and $(\widehat a,\Lambda)$ as the alternative model, yields 
\begin{equation}
d_m((a^*,\Lambda^*),(\widehat a,\Lambda))
\ge
\frac{\widehat w_{\min}}{8}
\left(
1\wedge
\frac{\sqrt m}{B_*(K,R)}
\max_{j\in[K]}
\rho_j(a^*)\|\widehat a_{\tau(j)}-a_j^*\|
\right),
\label{eq:cluster_matching_witness_bound}
\end{equation}
where
$
\rho_j(a^*)
:=
\prod_{k\ne j}\|a_j^*-a_k^*\|^2.
$
For each $j\in I_\ell$, the separated-cluster condition
implies
\[
\rho_j(a^*)
\ge
\Delta^{2s_\ell-2}D_0^{2(K-s_\ell)}
\ge
c(K,R,D_0)\Delta^{2q-2},
\]
where the second inequality follows from
$s_\ell\le q$ and $\Delta\le2R$.
Since all terms are nonnegative and $\tau$ is optimal, we have 
\[
\begin{aligned}
\max_{j\in[K]}
\rho_j(a^*)\|\widehat a_{\tau(j)}-a_j^*\|
\ge
\frac1K\sum_{j=1}^K
\rho_j(a^*)\|\widehat a_{\tau(j)}-a_j^*\|\ge
c(K,R,D_0)\Delta^{2q-2}W_1(G_{\widehat a}, G_{a^*}).
\end{aligned}
\]
Substituting this inequality into
\eqref{eq:cluster_matching_witness_bound} gives
\begin{equation}
d_m\bigl((a^*,\Lambda^*),(\widehat a,\Lambda)\bigr)
\ge c_1w_{\min}
\left(
1\wedge\sqrt m\,\Delta^{2q-2}W_1(G_{\widehat a}, G_{a^*})
\right),
\label{eq:cluster_global_matched_bound}
\end{equation}
where $c_1>0$ depends only on $K,R$, and $D_0$.

\noindent\textbf{Step 2. Without topic matching.}
Suppose that no permutation satisfies the matching
condition in Step 1. Since the balls
$B(a_j^*,\Delta/4)$ are pairwise disjoint,
there exists $j\in[K]$ such that
\[
B(a_j^*,\Delta/4)
\cap\{\widehat a_1,\ldots,\widehat a_K\}
=\varnothing.
\]

\noindent\textbf{Case 2.1.}
Suppose $\max_{i\in[K]}\|\widehat a_i\|\le M$,
where $M:=R+\sqrt{8\log(4/w_{\min})}$.

Let $S:=\operatorname{span}\{a_1^*,\ldots,a_K^*,\widehat a_1,\ldots,\widehat a_K\}$, with $\dim(S)\le 2K$. For $t\in S$, define
$$
F_{a^*}(t):=e^{-\|t\|^2/4}\prod_{j=1}^K\|t-a_j^*\|^2,
\qquad
F_{\widehat a}(t):=e^{-\|t\|^2/4}\prod_{i=1}^K\|t-\widehat a_i\|^2.
$$
Since the corresponding polynomials have degree $2K$ and uniformly bounded coefficient norms on $S$, Lemma~\ref{lem:RKHS} yields bounded measurable functions $f_{a^*},f_{\widehat a}:\mathbb R^d\to\mathbb R$ whose Gaussian convolutions equal $F_{a^*}$ and $F_{\widehat a}$ on $S$, respectively, with
$$
\|f_{a^*}\|_\infty,\|f_{\widehat a}\|_\infty\le B(K,M).
$$
In particular, $F_{a^*}$ vanishes at all true topic locations and is nonnegative at all fitted locations, whereas $F_{\widehat a}$ has the reverse property.

Let $\kappa$ be a sufficiently small constant such that there exists a unit vector $v$ satisfying
\[
|\langle v,x-y\rangle| \ge\kappa\|x-y\|, \forall \, x \ne y \in \{a_1^*,\ldots,a_K^*,\widehat a_1,\ldots,\widehat a_K\}.
\]
Now, we choose $\eta:=\kappa D_0/100$ and $
U_\ell:=
\left\{
x\in\mathbb R^d:
\operatorname{dist}(x,A_\ell)<\eta
\right\}$.
If $C_0\Delta>\eta$, then
$\Delta>\eta/C_0$, thereby we have 
\[
\Delta^{2K-2}
\ge
\left(\frac{\eta}{C_0}\right)^{2(K-q)}
\Delta^{2q-2}.
\]
The desired inequality therefore follows directly
from Theorem~\ref{thm:inverse_topic_inverse}.
We henceforth assume $C_0\Delta\le\eta$,
under which the neighborhoods $U_1,\ldots,U_L$ are disjoint.

Suppose there exists a fitted topic $\widehat a_i$ lies outside
$\bigcup_{\ell=1}^L U_\ell$, then we have
$\|\widehat a_i-a_j^*\|\ge\eta$ for all $j\in[K]$. Consequently, 
\[
F_{a^*}(\widehat a_i)
\ge e^{-M^2/4}\eta^{2K}>0.
\]
Since $F_{a^*}(a_j^*)=0$ for all $j\in[K]$
and $F_{a^*}(\widehat a_i)>0$,
Lemma~\ref{lem:amplification}, with
$(a^*,\Lambda^*)$ as the reference model,
gives us 
\begin{equation}\label{eq:inverse_bound_case2.1}
d_m\bigl((a^*,\Lambda^*),(\widehat a,\Lambda)\bigr)
\ge
\frac{\widehat w_{\min}}{8}
\left(
1\wedge
\frac{\sqrt m\,e^{-M^2/4}\eta^{2K}}{B(K,M)}
\right) \ge c(K,M,D_0)w_{\min},
\end{equation}
where the last inequality follows from $m\ge1$
and $\eta= \kappa D_0/100$. Since $1 \ge 1\wedge\sqrt m\,\Delta^{2q-2}W_1(G_{\widehat a}, G_{a^*})$, we obtain the desired inequality.

We may therefore assume that every fitted topic
belongs to one of the neighborhoods $U_\ell$. Now, denote 
$
n_\ell:=
\#\{i\in[K]:\widehat a_i\in U_\ell\},$ where fitted topics are counted with multiplicity.

\noindent\textbf{Step 2.1.1.} Suppose first that $n_\ell\ne s_\ell$ for some
$\ell\in[L]$. Since
$\sum_{\ell=1}^L n_\ell
=\sum_{\ell=1}^L s_\ell=K$,
there exists a cluster with
$n_\ell<s_\ell\le q$.
The disjointness of the true
$\Delta/4$-neighborhoods implies that there exists
some $a_j^*\in A_\ell$ satisfies 
$\|\widehat a_i-a_j^*\|\ge\Delta/4$
for every $i\in[K]$.
Moreover, for any $j\in I_\ell$ and $\widehat a_i\in U_h$ with $h\ne\ell$, the separated-cluster condition yields
\[
\|\widehat a_i-a_j^*\|
\ge \operatorname{dist}(A_\ell,A_h)
-\operatorname{dist}(\widehat a_i,A_h)
\ge D_0-\eta.
\]
Consequently, we deduce that 
$$
F_{\widehat a}(a_j^*)
=
e^{-\|a_j^*\|^2/4}
\prod_{i=1}^K\|a_j^*-\widehat a_i\|^2\ge
e^{-R^2/4}
\left(\frac{\Delta}{4}\right)^{2n_\ell}
(D_0-\eta)^{2(K-n_\ell)}\ge c(K,R,D_0)\Delta^{2q-2},
$$
where the last inequality uses
$n_\ell\le q-1$ and $\Delta\le2R$.
Since $W_1(G_{\widehat a}, G_{a^*})\le2M$, we further obtain
\[
F_{\widehat a}(a_j^*)
\ge
c(K,M,R,D_0)\Delta^{2q-2}W_1(G_{\widehat a}, G_{a^*}).
\]
Applying Lemma~\ref{lem:amplification}
with $(\widehat a,\Lambda)$ as the reference model
and $(a^*,\Lambda^*)$ as the alternative model yields
\begin{equation}
d_m\bigl((a^*,\Lambda^*),(\widehat a,\Lambda)\bigr)
\ge
c_2w_{\min}^*
\left(
1\wedge\sqrt m\,\Delta^{2q-2}W_1(G_{\widehat a}, G_{a^*})
\right),
\label{eq:cluster_deficient_count_bound}
\end{equation}
where $c_2>0$ depends only on $K,M,R$, and $D_0$.

\noindent\textbf{Step 2.1.2.}
It remains to consider $n_\ell=s_\ell$ for every
$\ell\in[L]$. For each $i\in[K]$, choose
$t(i)\in\arg\min_{j\in[K]}\|\widehat a_i-a_j^*\|$
and define
$r:=\max_{i\in[K]}\|\widehat a_i-a_{t(i)}^*\|$.
Since $n_\ell=s_\ell$, there exists a permutation
$\sigma\in\mathfrak S_K$ such that
$\widehat a_{\sigma(j)}\in U_\ell$
for every $j\in I_\ell$. By the definition of $W_1$ and the within-cluster
condition $\operatorname{diam}(A_\ell)\le C_0\Delta$,
\begin{align}
W_1(G_{\widehat a},G_{a^*})
\le\frac1K\sum_{j=1}^K
\|\widehat a_{\sigma(j)}-a_j^*\|\le\frac1K\sum_{j=1}^K
\left(
\|\widehat a_{\sigma(j)}
-a_{t(\sigma(j))}^*\|
+
\|a_{t(\sigma(j))}^*-a_j^*\|
\right)\le r+C_0\Delta.
\label{eq:cluster_within_assignment}
\end{align}
For each $\ell\in[L]$, fix a topic location $a_{j_\ell}^*\in A_\ell$ and define
\[
T_\ell:=
\{\langle v,a_j^*\rangle:j\in I_\ell\}
\cup
\{\langle v,\widehat a_i\rangle:
\widehat a_i\in U_\ell\}.
\]
Since $\operatorname{diam}(A_\ell)\le C_0\Delta$
and $\operatorname{dist}(\widehat a_i,A_\ell)<\eta$
for all $\widehat a_i\in U_\ell$, we have
\[
\max_{t\in T_\ell}
|t-\langle v,a_{j_\ell}^*\rangle|
\le C_0\Delta+\eta\le2\eta.
\]
Moreover, for all $\ell\ne h$, we obtain 
\[
\begin{aligned}
\operatorname{dist}(T_\ell,T_h)
\ge
|\langle v,a_{j_\ell}^*-a_{j_h}^*\rangle|
-4\eta\ge \kappa\|a_{j_\ell}^* - a_{j_h}^*\| - 4 \eta \ge  \kappa D_0-4\eta>0.
\end{aligned}
\]
Thus, the projected clusters $T_\ell \,(1 \le \ell \le L)$ form separated groups.
Since $n_\ell=s_\ell$, we deduce that $|T_\ell|\le 2s_\ell\le2q$. Consequently, we have 
\[
r_*:=\max_{\ell\in[L]}\max(|T_\ell|-2, 0)
\le2q-2.
\]
\noindent \textbf{Step 2.1.2 (a).} Suppose first that $r\ge\Delta/4$. We fix $i_0 \in [K]$ such that $r = \|\widehat a_{i_0} - a_{t(i_0)}^*\|$ and $\gamma := 1 \wedge (\kappa r)$. 
By the choice of $v$, we have
\[
\min_{j\in[K]}
|\langle v,\widehat a_{i_0}-a_j^*\rangle|
\ge\kappa r\ge\gamma.
\]
Define the projected true and fitted sets by
$\mathcal A_v
:=
\{\langle v,a_j^*\rangle:j\in[K]\}$ and $
\mathcal B_v
:=
\{\langle v,\widehat a_j\rangle:j\in[K]\}.$
Since
$\operatorname{dist}(\langle v,\widehat a_{i_0}\rangle,
\mathcal A_v)\ge\gamma$,
we apply Lemma~\ref{lem:centered-smooth}
with reference points $\mathcal A_v$,
alternative points $\mathcal B_v$, and
$y=\langle v,\widehat a_{i_0}\rangle$. 
The lemma gives a bounded measurable function
$f:\mathbb R\to\mathbb R$ satisfying
$\|f\|_\infty\le C\gamma^{-r_*}$, such that the Gaussian kernel 
$F(t):= \mathbb E_{Z\sim\mathcal N(\langle v,t\rangle,1)} [f(Z)]$
satisfies
\[F(a_j^*)=0,\forall j \in [K], \qquad F(\widehat a_j)\ge0,\forall \, j \in [K], \qquad 
F(\widehat a_{i_0})\ge\gamma.
\]
Applying Lemma~\ref{lem:amplification}
with $(a^*,\Lambda^*)$ as the reference model
and $(\widehat a,\Lambda)$ as the alternative model,
we obtain
\begin{equation}\label{eq:ine_separate_1}
d_m\bigl((a^*,\Lambda^*),(\widehat a,\Lambda)\bigr)
\ge c\widehat w_{\min}
\left(
1\wedge\sqrt m\,\gamma^{r_*+1}
\right).
\end{equation}
Since $\gamma\le1$ and $r_*\le2q-2$, we have
$\gamma^{r_*+1}\ge\gamma^{2q-1}$.
Moreover, $r\ge\Delta/4$ and
\eqref{eq:cluster_within_assignment} imply
\[
\Delta^{2q-2}W_1(G_{\widehat a}, G_{a^*})
\le4^{2q-2}(1+4C_0)r^{2q-1}.
\]
Since $r\le2M$ and $\gamma=1\wedge(\kappa r)$,
we also have $\gamma\ge c(K,M)r$. Hence, we obtain that
\begin{equation}\label{eq:ine_separate_2}
    \gamma^{r_*+1}
\ge\gamma^{2q-1}
\ge c(K,M,C_0)\Delta^{2q-2}W_1(G_{\widehat a}, G_{a^*}).
\end{equation}
Combining inequalities \eqref{eq:ine_separate_1} and \eqref{eq:ine_separate_2} yields
\begin{equation}
d_m\bigl((a^*,\Lambda^*),(\widehat a,\Lambda)\bigr)
\ge c_3w_{\min}
\left(
1\wedge\sqrt m\,\Delta^{2q-2}
W_1(G_{\widehat a},G_{a^*})
\right),
\label{eq:cluster_large_displacement_bound}
\end{equation}
where $c_3>0$ depends only on
$K,M,C_0$, and $D_0$.

\noindent \textbf{Step 2.1.2 (b).} Now suppose $r<\Delta/4$.
Since topic matching does not hold, there exists
$j\in[K]$ such that
\[
\|a_j^* - \widehat a_i\|
\ge\frac{\Delta}{4}, \forall i \in [K].
\]
Set $\gamma:=1\wedge(\kappa\Delta/4)$.
Applying Lemma~\ref{lem:centered-smooth} as above,
with $\mathcal B_v$ as the reference set,
$\mathcal A_v$ as the alternative set, and
$y=\langle v,a_j^*\rangle$, we obtain a bounded
measurable function $f$ whose Gaussian convolution
$F$ satisfies
\[
F(\widehat a_i)=0 ,\forall\, i \in [K],\qquad 
F(a_k^*)\ge0 ,\forall \,k \in [K],\qquad F(a_j^*)\ge\gamma,
\]
with $\|f\|_\infty\le C\gamma^{-r_*}$. 
Since $\Delta\le2R$, we deduce that 
\[
\gamma^{r_*+1}
\ge\gamma^{2q-1}
\ge c(K,R)\Delta^{2q-1}.
\]
Furthermore, from \eqref{eq:cluster_within_assignment}
and $r<\Delta/4$, we obtain 
$W_1(G_{\widehat a}, G_{a^*})\le\left(C_0+\frac14\right)\Delta.$
Applying Lemma~\ref{lem:amplification}
with $(\widehat a,\Lambda)$ as the reference model
and $(a^*,\Lambda^*)$ as the alternative model yields
\begin{equation}
d_m\bigl((a^*,\Lambda^*),(\widehat a,\Lambda)\bigr)
\ge c_4w_{\min}
\left(
1\wedge\sqrt m\,\Delta^{2q-2}W_1(G_{\widehat a}, G_{a^*})
\right).
\label{eq:cluster_small_displacement_bound}
\end{equation}
Combining the preceding bounds \eqref{eq:inverse_bound_case2.1}, \eqref{eq:cluster_deficient_count_bound}, \eqref{eq:cluster_large_displacement_bound}, and \eqref{eq:cluster_small_displacement_bound} establishes the
desired inequality. 

\noindent\textbf{Case 2.2.}
Suppose $\|\widehat a_j\|>M$ for some $j\in[K]$,
where $M=R+\sqrt{8\log(4/w_{\min})}$.
By the Gaussian tail argument in Case 2.2 of
Appendix~\ref{app:inverse_inverse_bound_without_cluster_condition},
\[
d_m\bigl((a^*,\Lambda^*),(\widehat a,\Lambda)\bigr)
\ge\frac{w_{\min}}{2}.
\]
Since $1\wedge\sqrt m\,\Delta^{2q-2}
W_1(G_{\widehat a},G_{a^*})\le1$,
the desired inequality follows.
Combining Step 1 with Cases 2.1 and 2.2
completes the proof.
\end{proof}
\subsection{Proof of Inverse Bound of the Total Dirichlet Concentration}
\label{app:alpha_direct_concentration}

\begin{proof}[Proof of Proposition~\ref{prop:alpha_total_concentration_stability}]
For ease of exposition, we write $\delta_m:=
d_m\bigl((a^*,\alpha^*),
(\widehat a,\widehat\alpha)\bigr)$ and $
w_{\min}:= \underline\alpha / K\overline\alpha.$
By the compactness of $\mathcal A$, every true and fitted
mean topic weight $w_j(\alpha^*)$ and $w_i(\widehat \alpha)$ is bounded below by $w_{\min}>0$.

\noindent\textbf{Step 1. Reduction to bounded fitted locations.} Suppose $\|\widehat a_j\|>M$ for some $j\in[K]$,
where $M=R+\sqrt{8\log(4/w_{\min})}$.
By the Gaussian tail argument in Case 2.2 as in 
Appendix~\ref{app:inverse_inverse_bound_without_cluster_condition},
\[
d_m\bigl((a^*,\alpha^*),(\widehat a,\widehat \alpha)\bigr)
\ge\frac{w_{\min}}{2}.
\]
Consequently, choosing $c_0=w_{\min}/2$, the condition $\delta_m<c_0$ guarantees that $\widehat a\in B_d(M)^K.$ 

\noindent\textbf{Step 2. Construction of bounded Gaussian test functions.}

Denote $S:=\operatorname{span}
\{a_1^*,\ldots,a_K^*,
\widehat a_1,\ldots,\widehat a_K\}$, where $r:=\dim(S)\le 2K.$
Identify $S$ with $\mathbb R^{r}$ and let $P_S$ denote the orthogonal projection onto $S$. Since all topic locations lie in $S$, the document densities share a common Gaussian factor on $S^\perp$, so $\delta_m$ is preserved under $P_S$.

Let $\rho_1,\ldots,\rho_L$ be the distinct squared norms of the points in the union of the true and fitted topic supports. Since each support contains at most $K$ distinct points, $L\le 2K$, and $\rho_k\in[0,M^2]$ for every $k\in[L]$. Consider the function $g(x)=e^{x/4}$ on $[-M^2,M^2]$. Its derivatives of every fixed order are uniformly bounded by constants depending only on $M$ and the derivative order. Applying the interpolation estimate $\eqref{eq:app_block_interpolation}$, established in Step 1 of the proof of Lemma~\ref{lem:centered-smooth}, to the one-group case with $\gamma=1$, we obtain a polynomial $P$ of degree at most $L-1$ satisfying
\[
P(\rho_k)=e^{\rho_k/4},\forall k \in [L], 
\qquad
|P|_{\mathrm{coef}}\le C(K,M).
\]
Now, we consider $P(x)=\sum_{k=1}^{L}p_kx^{k-1}$. For each coordinate $\ell\in[r]$, we define
\[
Q_\ell(t):=t_\ell P(\|t\|^2) \forall \, \ell \in [r],
\qquad
Q_{\mathrm{sq}}(t):=\|t\|^2P(\|t\|^2).
\]
For every integer $k\ge0$, the coefficient norm of $(t_1^2+\cdots+t_r^2)^k$ is $r^k$. Hence, since $r\le2K$ and $L\le2K$, we obtain that 
\[
\max\left\{
|Q_\ell|_{\mathrm{coef}},
|Q_{\mathrm{sq}}|_{\mathrm{coef}}
\right\}
\le
(1+2K)^{2K}|P|_{\mathrm{coef}}
\le C(K,M).
\]
Moreover, we also have $\deg(Q_\ell)\le 4K-1$, for all $\ell\in [r]$ and $\deg(Q_{\mathrm{sq}})\le4K$. By Lemma~\ref{lem:RKHS}, each of these polynomials admits a bounded observation function whose Gaussian convolution is given by its corresponding polynomial multiplied by the Gaussian envelope. More precisely, there exist measurable functions $f_1,\ldots,f_r,f_{\mathrm{sq}}:\mathbb R^r\to\mathbb R$ such that
\[
\begin{aligned}
\mathbb E_{X\sim\mathcal N_r(t,I_r)}[f_\ell(X)]
&=
e^{-\|t\|^2/4}Q_\ell(t),\forall \, \ell \in [r]\\
\mathbb E_{X\sim\mathcal N_r(t,I_r)}[f_{\mathrm{sq}}(X)]
&=
e^{-\|t\|^2/4}Q_{\mathrm{sq}}(t),
\end{aligned}
\]
for every $t\in\mathbb R^r$, and $\max\left\{
\max_{\ell\in[r]}\|f_\ell\|_\infty,
\|f_{\mathrm{sq}}\|_\infty
\right\}
\le B,$
where $B:=B(K,M)<\infty$. Finally, regard these functions as functions on $\mathbb R^d$ by composing them with the orthogonal projection onto $S$. For every true or fitted topic location $z$, the interpolation property of polynomial $P(x)$ gives $
e^{-\|z\|^2/4}P(\|z\|^2)=1.$ Therefore, the lifted functions satisfy the exact identities
\[
\begin{aligned}
\mathbb E_{X\sim\mathcal N_d(z,I_d)}[f_\ell(P_SX)]
&=z_\ell,\forall \, \ell\in[r],\\
\mathbb E_{X\sim\mathcal N_d(z,I_d)}[f_{\mathrm{sq}}(P_SX)]
&=\|z\|^2,
\end{aligned}
\]
where $z_\ell$ denotes the $\ell$-th coordinate of $z$ in the chosen orthonormal basis of $S$.

\noindent\textbf{Step 3. Comparison of the first and second moments.}

For each parameter pair $(a,\alpha)$, we define
\begin{align*}
    \mu_{a,\alpha}:=\sum_{j=1}^K w_j(\alpha)a_j, \quad 
    V_{a,\alpha}:=\sum_{j=1}^K w_j(\alpha)\|a_j-\mu_{a,\alpha}\|^2, \quad
C_{a,\alpha}:=
\mathbb E_{\Pi \sim \Dir(\alpha)}\left\|
\sum_{j=1}^K\Pi_j a_j
\right\|^2-\|\mu_{a,\alpha}\|^2. 
\end{align*}
For each $\pi\in\mathbb S_K$, the conditional distribution
of $X_h \mid \pi$ is $\sum_{j=1}^K\pi_j\mathcal N_d(a_j,I_d)$.
By the defining properties of the test functions, we have
\[
\begin{aligned}
\mathbb E_{a,\alpha}
[f_s(P_S X_1)\mid\Pi=\pi]
&=\sum_{j=1}^K\pi_j(a_j)_\ell,\\
\mathbb E_{a,\alpha}
[f_{\mathrm{sq}}(P_S X_1)\mid\Pi=\pi]
&=\sum_{j=1}^K\pi_j\|a_j\|^2.
\end{aligned}
\]
Taking expectations with respect to
$\Pi\sim\operatorname{Dir}(\alpha)$ gives
\[
\begin{aligned}
\mathbb E_{a,\alpha}[f_\ell(P_S X_1)]
&=\sum_{j=1}^K w_j(\alpha)(a_j)_\ell
=(\mu_{a,\alpha})_\ell,\\
\mathbb E_{a,\alpha}[f_{\mathrm{sq}}(P_S X_1)]
&=\sum_{j=1}^K w_j(\alpha)\|a_j\|^2.
\end{aligned}
\]
Furthermore, conditional independence of $X_1$ and $X_2$
given $\Pi$ yields
\[
\begin{aligned}
\mathbb E_{a,\alpha}\left[
\sum_{\ell=1}^r
f_\ell(P_S X_1)f_\ell(P_S X_2)
\mid\Pi=\pi\right]=
\sum_{\ell=1}^r
\left(\sum_{j=1}^K\pi_j(a_j)_\ell\right)^2
=
\left\|\sum_{j=1}^K\pi_j a_j\right\|^2.
\end{aligned}
\]
Consequently,
\[
\mathbb E_{a,\alpha}\left[
\sum_{\ell=1}^r
f_\ell(P_S X_1)f_\ell(P_S X_2)
\right]
=
\int_{\mathbb S_K}
\left\|\sum_{j=1}^K\pi_j a_j\right\|^2
\,\operatorname{Dir}_\alpha(\dd\pi) = \mathbb E_{\Pi \sim \Dir(\alpha)}\left\|
\sum_{j=1}^K\Pi_j a_j
\right\|^2
\]
Furthermore, the Dirichlet covariance identity gives
\[
\begin{aligned}
C_{a,\alpha}
=\operatorname{tr}\left\{
\operatorname{Cov}_{\Pi \sim \Dir(\alpha)}
\left(\sum_{j=1}^K\Pi_j a_j\right)
\right\}=\lambda(\alpha)
\left\{
\sum_{j=1}^K w_j(\alpha)\|a_j\|^2
-\|\mu_{a,\alpha}\|^2
\right\}=\lambda(\alpha)V_{a,\alpha},
\end{aligned}
\]
where $\lambda(\alpha):=(1+\alpha_0)^{-1}$. Let $p_{a^*, \alpha^*}^{(1)}$ and $p_{\widehat a, \widehat \alpha}^{(1)}$ denote the marginal
densities of $X_1$, and $p_{a^*, \alpha^*}^{(2)}$ and $p_{\widehat a, \widehat \alpha}^{(2)}$
the joint marginal densities of $(X_1,X_2)$ under the
true and fitted models, respectively. Integrating the
document densities over the remaining observations gives
\[
\begin{aligned}
\|p_{a^*, \alpha^*}^{(1)}-p_{\widehat a, \widehat \alpha}^{(1)}\|_1
\le \delta_m, \qquad
\|p_{a^*, \alpha^*}^{(2)}-p_{\widehat a, \widehat \alpha}^{(2)}\|_1\le \delta_m.
\end{aligned}
\] Consequently, the uniform bound $\|f_\ell\|_\infty\le B$ gives
\[
\begin{aligned}
    \|\mu_{a^*, \alpha^*}-\mu_{\widehat a, \widehat \alpha}\| &:= \left(\sum_{
\ell \in [r]}|\mathbb{E}_{a^*, \alpha^*}(f_\ell(P_SX_1)) - \mathbb{E}_{\widehat a, \widehat \alpha}(f_\ell(P_SX_1))|^2\right)^{1/2} \\ 
& = \left(\sum_{\ell \in [r]} \left|\int f_\ell(x) \bigl(
\widehat p^{(1)}_{\widehat a, \widehat \alpha}(x)-p_{a^*, \alpha^*}^{(1)}(x)
\bigr)\dd x\right|^2\right)^{1/2} \\
& \le \left(\sum_{\ell \in [r]} B \|p^{(1)}_{\widehat a, \widehat \alpha}-p_{a^*, \alpha^*}^{(1)}\|_1\right)^{1/2}
\le \sqrt r\,B\delta_m.
\end{aligned}
\]
Since $a_i^*, \widehat a_i \in B_d(M)$, we obtain that $\|\mu_{a^*, \alpha^*}\| \le M$ and $\|\mu_{\widehat a, \widehat \alpha}\| \le M$. It follows that
\[
\left|\|\mu_{\widehat a, \widehat \alpha}\|^2-\|\mu_{a^*, \alpha^*}\|^2\right|
\le
(\|\mu_{\widehat a, \widehat \alpha}\|+\|\mu_{a^*, \alpha^*}\|)
\|\mu_{\widehat a, \widehat \alpha}-\mu_{a^*, \alpha^*}\|
\le 2M\sqrt r\,B\delta_m.
\]
Similarly, we also obtain that from $\|f_{\mathrm{sq}}\| \le B$ that
\begin{align}\label{eq:alpha_concentration_variance_comparison}
    |V_{a^*, \alpha^*}-V_{\widehat a, \widehat \alpha}|
&\le
\left|
\mathbb E_{\widehat a, \widehat \alpha}[f_{\mathrm{sq}}(X_1)]
-\mathbb E_{a^*, \alpha^*}[f_{\mathrm{sq}}(X_1)]
\right|
+
\left|
\|\mu_{\widehat a, \widehat \alpha}\|^2-\|\mu_{a^*, \alpha^*}\|^2
\right| \nonumber\\
&\le B\delta_m + 2M\sqrt{r}B\delta_m = B(1+2M\sqrt r)\delta_m.
\end{align}
Similarly, the two-observation test function
$\sum_{\ell=1}^r f_\ell(P_SX_1)f_\ell(P_SX_2)$ has supremum norm at most $rB^2$. Applying the same $L^1$ comparison to the two-observation marginals and accounting for the difference in squared mean norms, we obtain
\begin{align}
   & |C_{a^*, \alpha^*}-C_{\widehat a, \widehat \alpha}| \nonumber \\
&\le
\Big|\mathbb E_{\widehat a, \widehat \alpha}[\sum_{\ell=1}^rf_\ell(P_S X_1)f_\ell(P_S X_2)]
-\mathbb E_{a^*,\alpha^*}[\sum_{\ell=1}^rf_\ell(P_S X_1)f_\ell(P_S X_2)]\Big|
+
\left|
\|\mu_{\widehat a, \widehat \alpha}\|^2-\|\mu_{a^*,\alpha^*}\|^2
\right| \nonumber\\
&\le
(rB^2+2M\sqrt r\,B)\delta_m.\label{eq:alpha_concentration_cross_comparison}
\end{align}

\noindent\textbf{Step 4. Recovery of the total concentration.}

Recall that the true and fitted quantities satisfy $
C_{a^*, \alpha^*}=\lambda(\alpha^*)V_{a^*, \alpha^*}$ and $C_{\widehat a, \widehat \alpha} = \lambda(\widehat\alpha)V_{\widehat a, \widehat \alpha}$, where $\lambda(\alpha)=(1+\alpha_0)^{-1}$. Therefore, we have 
\[
\begin{aligned}
V_{a^*, \alpha^*}\left|
\lambda(\widehat\alpha)-\lambda(\alpha^*)
\right|
&=
\left|C_{\widehat a, \widehat \alpha}-C_{a^*, \alpha^*}
-\lambda(\widehat\alpha)(V_{\widehat a, \widehat \alpha}-V_{a^*, \alpha^*})
\right|\\
&\le
|C_{\widehat a, \widehat \alpha}-C_{a^*, \alpha^*}|
+\lambda(\widehat\alpha)|V_{\widehat a, \widehat \alpha}-V_{a^*, \alpha^*}|\\
&\le
|C_{\widehat a, \widehat \alpha}-C_{a^*, \alpha^*}|
+|V_{\widehat a, \widehat \alpha}-V_{a^*, \alpha^*}|\le C(K,M)\delta_m,
\end{aligned}
\]
where the last inequality follows from
\eqref{eq:alpha_concentration_variance_comparison}
and \eqref{eq:alpha_concentration_cross_comparison}, together with
$0<\lambda(\widehat\alpha)<1$. Since the true topic locations are pairwise distinct and all mean topic weights are strictly positive, we have
\[
V_{a^*,\alpha^*}
=
\sum_{1\le i<j\le K}
w_i(\alpha^*)w_j(\alpha^*)
\|a_i^*-a_j^*\|^2>0.
\]
It follows that $\left|
\lambda(\widehat\alpha)-\lambda(\alpha^*)
\right|
\le
\frac{C(K,M)}{V_{a^*,\alpha^*}}\delta_m.$ Finally, since $\alpha_0=\lambda(\alpha)^{-1}-1$, we have
\begin{equation}
|\widehat\alpha_0-\alpha_0^*| = (1+\widehat\alpha_0)(1+\alpha_0^*)
|\lambda(\widehat\alpha)-\lambda(\alpha^*)|
\le
\frac{C(K,M)}{V_{a^*,\alpha^*}}
(1+\widehat\alpha_0)(1+\alpha_0^*)\delta_m.
\end{equation}
Here, the constant in the equation above depends only on $K$, $R$, and $\mathcal A$, and is independent of $d$, $m$, the true-topic separation $\Delta$, and the fitted topic locations. This completes the proof.
\end{proof}
\subsection{Proof of Inverse Bound of Individual Mean Topic Weights Under Topic Matching}\label{app:individual_mean_weight}
\begin{proof}[Proof of Proposition~\ref{prop:alpha_mean_weight_stability}]
Let $\tau$ satisfy the matching condition, and write
\[
\delta_m:=
d_m\bigl((a^*,\alpha^*),(\widehat a,\widehat\alpha)\bigr).
\]
We establish two complementary bounds for the mean-weight discrepancy, corresponding to interpolation on both topic supports and on the true support alone.

\noindent\textbf{Step 1. Interpolation on both topic supports.}
Denote 
\[
S:=\operatorname{span}
\{a_1^*,\ldots,a_K^*,
\widehat a_{\tau(1)},\ldots,\widehat a_{\tau(K)}\},
\qquad \dim(S)\le 2K.
\]
We identify $S$ with a Euclidean space through an orthonormal basis. Since all topic locations belong to $S$, the Gaussian noise on $S^\perp$ has a common distribution under both models. Consequently, projection onto $S$ preserves the document-level $L^1$ distance $\delta_m$, and it suffices to construct the required bounded Gaussian test functions on $S$. By the matching condition and $\Delta\le 2R$, all true and fitted topic locations belong to $B(0,3R/2)$.

Fix $j\in[K]$. Consider the polynomial
\begin{equation}
P_j(t):=
\prod_{k\ne j}
\left\langle
\frac{a_j^*-a_k^*}{\|a_j^*-a_k^*\|},
t-a_k^*
\right\rangle
\left\langle
\frac{a_j^*-a_k^*}{\|a_j^*-a_k^*\|},
t-\widehat a_{\tau(k)}
\right\rangle.
\label{eq:alpha_proof_paired_polynomial}
\end{equation}
Let $J_j$ be the line segment joining $a_j^*$ and $\widehat a_{\tau(j)}$. For every $t\in J_j$ and $k\ne j$, the matching condition implies
\[
\begin{aligned}
\left\langle
\frac{a_j^*-a_k^*}{\|a_j^*-a_k^*\|},
t-a_k^*
\right\rangle
&\ge \frac34\|a_j^*-a_k^*\|,\\
\left\langle
\frac{a_j^*-a_k^*}{\|a_j^*-a_k^*\|},
t-\widehat a_{\tau(k)}
\right\rangle
&\ge \frac12\|a_j^*-a_k^*\|.
\end{aligned}
\]
Therefore, we deduce that 
\begin{equation}
P_j(t)\ge
\left(\frac38\right)^{K-1}
\prod_{k\ne j}\|a_j^*-a_k^*\|^2,\forall\,  t\in J_j.
\label{eq:alpha_proof_paired_lower}
\end{equation}
In particular, $P_j$ is strictly positive on $J_j$. Differentiating its logarithm gives
\[
\nabla\log P_j(t)
=
\sum_{k\ne j}
\frac{a_j^*-a_k^*}{\|a_j^*-a_k^*\|}
\left[
\frac{1}{
\langle (a_j^*-a_k^*)/\|a_j^*-a_k^*\|,t-a_k^*\rangle}
+
\frac{1}{
\langle (a_j^*-a_k^*)/\|a_j^*-a_k^*\|,t-\widehat a_{\tau(k)}\rangle}
\right].
\]
We also have that 
\[
\sup_{t\in J_j}\|\nabla\log P_j(t)\|
\le
\frac{10}{3}
\sum_{k\ne j}\frac1{\|a_j^*-a_k^*\|}.
\]
Now, define $H_j(t):=e^{\|t\|^2/4}/P_j(t)$ on a neighborhood of $J_j$. By \eqref{eq:alpha_proof_paired_lower} and the boundedness of the topic locations,
\[
\sup_{t\in J_j}|H_j(t)|
\le
C(K,R)
\prod_{k\ne j}\|a_j^*-a_k^*\|^{-2}.
\]
Moreover, since $
\nabla H_j(t)
=
H_j(t)\left(\frac t2-\nabla\log P_j(t)\right),$ we deduce that 
\begin{equation}
\sup_{t\in J_j}\|\nabla H_j(t)\|
\le
C(K,R)
\left(
1+\sum_{k\ne j}\frac1{\|a_j^*-a_k^*\|}
\right)
\prod_{k\ne j}\|a_j^*-a_k^*\|^{-2}.
\label{eq:alpha_proof_H_gradient}
\end{equation}
We now construct an affine polynomial that interpolates $H_j$ at the two endpoints of $J_j$. Specifically, we define 
\[
L_j(t):=
\begin{cases}
\displaystyle
H_j(a_j^*)+
\frac{H_j(\widehat a_{\tau(j)})-H_j(a_j^*)}
{\|\widehat a_{\tau(j)}-a_j^*\|^2}
\left\langle
\widehat a_{\tau(j)}-a_j^*,t-a_j^*
\right\rangle,
&\widehat a_{\tau(j)}\ne a_j^*,\\
H_j(a_j^*),
&\widehat a_{\tau(j)}=a_j^*.
\end{cases}
\]
The mean value theorem and \eqref{eq:alpha_proof_H_gradient} give us
\[
|L_j|_{\mathrm{coef}}
\le
C(K,R)
\left(
1+\sum_{k\ne j}\frac1{\|a_j^*-a_k^*\|}
\right)
\prod_{k\ne j}\|a_j^*-a_k^*\|^{-2}.
\]
Set $Q_j(t):=P_j(t)L_j(t)$. By construction, we have 
\[
Q_j(a_j^*)=e^{\|a_j^*\|^2/4},
\qquad
Q_j(\widehat a_{\tau(j)})
=e^{\|\widehat a_{\tau(j)}\|^2/4},
\]
whereas $Q_j(a_k^*)=Q_j(\widehat a_{\tau(k)})=0$ for every $k\ne j$. Thus,
\begin{equation}
\begin{aligned}
e^{-\|a_k^*\|^2/4}Q_j(a_k^*)
&=\mathbf 1_{\{k=j\}},\\
e^{-\|\widehat a_{\tau(k)}\|^2/4}
Q_j(\widehat a_{\tau(k)})
&=\mathbf 1_{\{k=j\}}.
\end{aligned}
\label{eq:alpha_proof_paired_cardinality}
\end{equation}
The degree of $Q_j$ is at most $2K-1$. Since the dimension of $S$ is at most $2K$ and all topic locations are uniformly bounded, the coefficient norm of $P_j$ is bounded by $C(K,R)$. Consequently,
\begin{equation}
|Q_j|_{\mathrm{coef}}
\le
C(K,R)
\left(
1+\sum_{k\ne j}\frac1{\|a_j^*-a_k^*\|}
\right)
\prod_{k\ne j}\|a_j^*-a_k^*\|^{-2}.
\label{eq:alpha_proof_paired_coefficient}
\end{equation}
By Lemma~\ref{lem:RKHS}, there exists a bounded Gaussian test function $f_j$ whose Gaussian convolution satisfies
\[
\mathbb E_{X\sim\mathcal N(t,I)}[f_j(X)]
=e^{-\|t\|^2/4}Q_j(t),
\]
with $
\|f_j\|_\infty
\le C(K,R)|Q_j|_{\mathrm{coef}}.$
Composing $f_j$ with the orthogonal projection onto $S$ gives a bounded Gaussian test function on $\mathbb R^d$ satisfying the same expectation identities at all true and fitted topic locations. In particular, \eqref{eq:alpha_proof_paired_cardinality} implies
\[
\begin{aligned}
\mathbb E_{a^*,\alpha^*}[f_j(X_1)]
&=w_j(\alpha^*),\\
\mathbb E_{\widehat a,\widehat\alpha}[f_j(X_1)]
&=w_{\tau(j)}(\widehat\alpha).
\end{aligned}
\]
Since the $L^1$ discrepancy between the one-observation marginals is bounded by $\delta_m$, we obtain
\begin{equation}
\begin{aligned}
|w_{\tau(j)}(\widehat\alpha)-w_j(\alpha^*)|
\le C(K,R)
\left(
1+\sum_{k\ne j}\frac1{\|a_j^*-a_k^*\|}
\right)
\prod_{k\ne j}\|a_j^*-a_k^*\|^{-2}
\,\delta_m.
\end{aligned}
\label{eq:alpha_proof_paired_weight_bound}
\end{equation}

\noindent\textbf{Step 2. Interpolation on the true topic support.}

Consider the polynomial
\begin{equation}
Q_j^{(0)}(t):=
e^{\|a_j^*\|^2/4}
\prod_{k\ne j}
\frac{
\left\langle
(a_j^*-a_k^*)/\|a_j^*-a_k^*\|,
t-a_k^*
\right\rangle
}{
\|a_j^*-a_k^*\|
}.
\label{eq:alpha_proof_single_support_Q}
\end{equation}
It satisfies $
e^{-\|a_k^*\|^2/4}Q_j^{(0)}(a_k^*)
=\mathbf 1_{\{k=j\}}.$
Its degree is $K-1$, and its coefficient norm is bounded by
\[
|Q_j^{(0)}|_{\mathrm{coef}}
\le
C(K,R)\prod_{k\ne j}\|a_j^*-a_k^*\|^{-1}.
\]
By Lemma~\ref{lem:RKHS}, there exists a bounded Gaussian test function $f_j^{(0)}$ satisfying
\[
\mathbb E_{X\sim\mathcal N_d(t,I_d)}
[f_j^{(0)}(X)]
=e^{-\|t\|^2/4}Q_j^{(0)}(t),
\qquad
\|f_j^{(0)}\|_\infty
\le C(K,R)\prod_{k\ne j}\|a_j^*-a_k^*\|^{-1}.
\]
By the interpolation property of $f_j^{(0)}$, we have $
\mathbb E_{X\sim\mathcal N_d(a_k^*,I_d)}
[f_j^{(0)}(X)]
=\mathbf 1_{\{k=j\}}.$ 
For any bounded measurable function $f:\mathbb R^d\to\mathbb R$, define its Gaussian convolution by $G_f(t):=
\mathbb E_{X\sim\mathcal N_d(t,I_d)}[f(X)].$
The Gaussian convolution is Lipschitz continuous, with
\begin{equation}
|G_f(y)-G_f(x)|
\le
\sqrt{\frac2\pi}\|f\|_\infty\|y-x\|.
\label{eq:alpha_gaussian_convolution_lipschitz}
\end{equation}
We now apply \eqref{eq:alpha_gaussian_convolution_lipschitz} to $f_j^{(0)}$. By the mixture representation of the one-observation marginals and the interpolation property,
\[
\begin{aligned}
\mathbb E_{a^*,\alpha^*}[f_j^{(0)}(X_1)]
&=\sum_{k=1}^K w_k(\alpha^*)
\mathbb E_{\mathcal N_d(a_k^*,I_d)}
[f_j^{(0)}(X)]=w_j(\alpha^*). \\
\mathbb E_{\widehat a,\widehat\alpha}
[f_j^{(0)}(X_1)]
&=
\sum_{k=1}^K
w_{\tau(k)}(\widehat\alpha)
\mathbb E_{\mathcal N_d(\widehat a_{\tau(k)},I_d)}
[f_j^{(0)}(X)].
\end{aligned}
\]
Subtracting these identities and using the interpolation property on the true topic locations, we obtain that 
\[
\begin{aligned}
w_{\tau(j)}(\widehat\alpha)-w_j(\alpha^*)
&=
\mathbb E_{\widehat a,\widehat\alpha}
[f_j^{(0)}(X_1)]
-
\mathbb E_{a^*,\alpha^*}
[f_j^{(0)}(X_1)]\\
&\quad-
\sum_{k=1}^K w_{\tau(k)}(\widehat\alpha)
\left[
\mathbb E_{\mathcal N_d(\widehat a_{\tau(k)},I_d)}
[f_j^{(0)}(X)]
-
\mathbb E_{\mathcal N_d(a_k^*,I_d)}
[f_j^{(0)}(X)]
\right].
\end{aligned}
\]
Taking absolute values, the first difference is bounded by $\|f_j^{(0)}\|_\infty\delta_m$, since the one-observation marginal discrepancy is at most $\delta_m$. For the remaining terms, \eqref{eq:alpha_gaussian_convolution_lipschitz} gives
\[
\begin{aligned}
&\sum_{k=1}^K w_{\tau(k)}(\widehat\alpha)
\left|
\mathbb E_{\mathcal N_d(\widehat a_{\tau(k)},I_d)}
[f_j^{(0)}(X)]
-
\mathbb E_{\mathcal N_d(a_k^*,I_d)}
[f_j^{(0)}(X)]
\right|\\
&\le
\sqrt{\frac2\pi}\|f_j^{(0)}\|_\infty
\sum_{k=1}^K
w_{\tau(k)}(\widehat\alpha)
\|\widehat a_{\tau(k)}-a_k^*\|\\
&\le
\sqrt{\frac2\pi}\|f_j^{(0)}\|_\infty
\max_{k\in[K]}\|\widehat a_{\tau(k)}-a_k^*\|,
\end{aligned}
\]
where we used $\sum_{k=1}^K w_{\tau(k)}(\widehat\alpha)=1$. Combining the preceding bounds and recalling that
\[
\|f_j^{(0)}\|_\infty
\le
C(K,R)\prod_{k\ne j}
\|a_j^*-a_k^*\|^{-1},
\]
we conclude that
\begin{equation}
|w_{\tau(j)}(\widehat\alpha)-w_j(\alpha^*)|
\le C(K,R)
\prod_{k\ne j}\|a_j^*-a_k^*\|^{-1}
\left(
\delta_m+
\max_{k\in[K]}
\|\widehat a_{\tau(k)}-a_k^*\|
\right).
\label{eq:alpha_proof_single_support_weight_bound}
\end{equation}
\noindent\textbf{Step 3. Cluster-dependent separation bounds.}

We now translate the geometric factors in \eqref{eq:alpha_proof_paired_weight_bound} and \eqref{eq:alpha_proof_single_support_weight_bound} into powers of $\Delta$. Under the multi-cluster condition, let $I_1,\ldots,I_L$ denote the true cluster partition and set $s_j:=|I_\ell|$ whenever $j\in I_\ell$.

For $j\in I_\ell$, the within-cluster and between-cluster separation conditions imply
\[
\prod_{k\ne j}\|a_j^*-a_k^*\|
\ge \Delta^{s_j-1}D_0^{K-s_j},
\qquad
\sum_{k\ne j}\frac1{\|a_j^*-a_k^*\|}
\le
\frac{s_j-1}{\Delta}+\frac{K-s_j}{D_0}.
\]
The same inequalities remain valid for arbitrary configurations of topic locations by setting $s_j=K$, using $\|a_j^*-a_k^*\|\ge\Delta$ for all $k\ne j$.

\noindent\textbf{Case 3.1.} If $s_j\ge2$, the boundedness $\Delta\le2R$ and the fixed inter-cluster separation imply
\begin{align*}
    \prod_{k\ne j}\|a_j^*-a_k^*\|^{-1} &\le C\Delta^{-(s_j-1)} \\
    \left(
1+\sum_{k\ne j}\frac1{\|a_j^*-a_k^*\|}
\right)
\prod_{k\ne j}\|a_j^*-a_k^*\|^{-2}
&\le C\Delta^{-(2s_j-1)},
\end{align*}
where $C$ depends on $D_0$, $K$, and $R$.   
Combining \eqref{eq:alpha_proof_paired_weight_bound} and \eqref{eq:alpha_proof_single_support_weight_bound}, we conclude that
\[
\begin{aligned}
|w_{\tau(j)}(\widehat\alpha)-w_j(\alpha^*)|
\le C\min\Bigg\{
\Delta^{-(2s_j-1)}\delta_m,\Delta^{-(s_j-1)}
\left(
\delta_m+
\max_{k\in[K]}\|\widehat a_{\tau(k)}-a_k^*\|
\right)
\Bigg\}.
\end{aligned}
\]
\noindent\textbf{Case 3.2.} If $s_j=1$, all other true topics belong to different clusters. In this case, we have 
\[
\prod_{k\ne j}\|a_j^*-a_k^*\|
\ge D_0^{K-1},
\qquad
\sum_{k\ne j}\frac1{\|a_j^*-a_k^*\|}
\le\frac{K-1}{D_0}.
\]
Thus, the geometric factor in \eqref{eq:alpha_proof_paired_weight_bound} is bounded by a constant depending only on $K$ and the fixed cluster parameters $D_0$. Consequently, 
$$|w_{\tau(j)}(\widehat\alpha)-w_j(\alpha^*)|
\le C\delta_m.$$
All bounded Gaussian test functions constructed above have degrees bounded in terms of $K$, and the relevant coefficient bounds depend only on $K$, $R$, and the true topic geometry. Moreover, the constants are independent of $d$, $m$, $\Delta$, and the minimum separation among the fitted topic locations. This completes the proof. 
\end{proof}
\subsection{Proof of Global Inverse Bound of Gaussian Admixture Parameters}\label{app:inverse_bound_dirichlet_param}
\begin{proof}[Proof of Corollary~\ref{cor:alpha_coordinate_inverse_stability}]
By Proposition~\ref{prop:alpha_total_concentration_stability} and the assumption $\delta_m<c_0$, we have
\[
|\widehat\alpha_0-\alpha_0^*|
\le C V_{a^*,\alpha^*}^{-1}\delta_m.
\]
Furthermore, Proposition~\ref{prop:alpha_mean_weight_stability} establishes that, for $s_j\ge2$,
\[
\begin{aligned}
|w_{\tau(j)}(\widehat\alpha)-w_j(\alpha^*)|
\le C\min\Big\{
\Delta^{-(2s_j-1)}\delta_m,\Delta^{-(s_j-1)}
\Big(\delta_m+\max_{k\in[K]}
\|\widehat a_{\tau(k)}-a_k^*\|\Big)
\Big\},
\end{aligned}
\]
whereas, for $s_j=1$, it gives $
|w_{\tau(j)}(\widehat\alpha)-w_j(\alpha^*)|
\le C\delta_m.$ Since $\alpha_j=\alpha_0w_j(\alpha)$, we have
\[
\begin{aligned}
|\widehat\alpha_{\tau(j)}-\alpha_j^*|
\le \widehat\alpha_0
|w_{\tau(j)}(\widehat\alpha)-w_j(\alpha^*)|+w_j(\alpha^*)|\widehat\alpha_0-\alpha_0^*|.
\end{aligned}
\]
Using $\widehat\alpha_0\le K\overline\alpha$ and $w_j(\alpha^*)\le1$, we obtain, for $s_j\ge2$,
\[
\begin{aligned}
|\widehat\alpha_{\tau(j)}-\alpha_j^*|
\le C\Bigg[
V_{a^*,\alpha^*}^{-1}\delta_m+\min\Big\{
\Delta^{-(2s_j-1)}\delta_m,\,
\Delta^{-(s_j-1)}
\Big(\delta_m+\max_{k\in[K]}
\|\widehat a_{\tau(k)}-a_k^*\|\Big)
\Big\}
\Bigg],
\end{aligned}
\]
which is the claimed bound. For $s_j=1$, the corresponding mean-weight bound directly yields
\[
|\widehat\alpha_{\tau(j)}-\alpha_j^*|
\le C\left(V_{a^*,\alpha^*}^{-1}+1\right)\delta_m.
\]
This completes the proof.
\end{proof}
\begin{proof}[Proof of Theorem~\ref{thm:alpha_joint_inverse_stability}]
Since the right-hand side of the asserted inequality \eqref{eq:joint_inverse_dirichlet} is bounded by $c_G$, the result is immediate when $\delta_m\ge c_0$, provided $c_G \le c_0$ is sufficiently small. We therefore assume throughout that $\delta_m<c_0$, so that Proposition~\ref{prop:alpha_total_concentration_stability} applies, which means
\begin{equation}
V_{a^*,\alpha^*}|\lambda(\widehat\alpha)-\lambda(\alpha^*)|
\le C\delta_m.
\label{eq:joint_inverse_concentration_control}
\end{equation}
\noindent \textbf{Case 1.} Suppose that there exists a permutation $\tau$ satisfying the matching condition
\[
\max_{j\in[K]}\|\widehat a_{\tau(j)}-a_j^*\|\le\frac{\Delta}{4}.
\]
For every $j\in[K]$ and $k\ne j$, we have
\[
\|\widehat a_{\tau(k)}-a_j^*\|
\ge \|a_k^*-a_j^*\|-\|\widehat a_{\tau(k)}-a_k^*\|
\ge\frac{3\Delta}{4}
>\|\widehat a_{\tau(j)}-a_j^*\|.
\]
Hence, $\tau$ is the unique optimal assignment and therefore $\tau_*=\tau$. By the inverse inequality established in Section~\ref{sec:topic_separation_inverse_stability}, we have
\begin{equation}
\delta_m\ge c\left(1\wedge\sqrt m\,\Delta^{2q-2}W_1(G_{a^*},G_{\widehat a})\right).
\label{eq:joint_inverse_spatial_control}
\end{equation}
Moreover, the individual mean topic weight inverse inequality \eqref{eq:alpha_proof_paired_weight_bound} established in Proposition~\ref{prop:alpha_mean_weight_stability} gives us 
\begin{equation}
\frac1K\sum_{j=1}^K\zeta_j(a^*)|w_{\tau(j)}(\widehat\alpha)-w_j(\alpha^*)|
\le C\delta_m,
\label{eq:joint_inverse_weighted_control}
\end{equation}
where $\zeta_j(a^*) := \dfrac{\prod_{k \ne j} \|a_j^* - a_k^*\|^2}{1 + \sum_{j \ne k}\dfrac{1}{\|a_j^* - a_k^*\|}}$. 
Under the cluster condition, the corresponding geometric bounds are $\zeta_j(a^*)\ge c\Delta^{2s_j-1}$ for $s_j\ge2$ and $\zeta_j(a^*)\ge c$ for $s_j=1$. Since $s_j\le q$ and $\Delta\le2R$, these bounds imply $\min_{j\in[K]}\zeta_j(a^*)\ge c\Delta^{2q-1}$. Consequently, \eqref{eq:joint_inverse_weighted_control} yields
\begin{equation}
\Delta^{2q-1}\|w(\widehat\alpha^{\tau_*})-w(\alpha^*)\|_1
\le C\delta_m.
\label{eq:joint_inverse_matched_weight}
\end{equation}
Combining \eqref{eq:joint_inverse_concentration_control},\eqref{eq:joint_inverse_spatial_control},  and \eqref{eq:joint_inverse_matched_weight}, we obtain
\begin{equation}
\begin{aligned}
\delta_m\ge c_G\Bigg(1\wedge\Big[\sqrt m\,\Delta^{2q-2}W_1(G_{a^*},G_{\widehat a})+\Delta^{2q-1}\|w(\widehat\alpha^{\tau_*})-w(\alpha^*)\|_1+V_{a^*,\alpha^*}|\lambda(\widehat\alpha)-\lambda(\alpha^*)|
\Big]\Bigg).
\end{aligned}
\label{eq:joint_inverse_intermediate_matched}
\end{equation}
\noindent\textbf{Case 2.} We next consider the case where no permutation satisfies the matching condition. By definition, for every $\sigma \in\mathfrak S_K$, there exists at least one $j\in[K]$ such that $\|\widehat a_{\sigma(j)}-a_j^*\|>\Delta/4$. As a result, we have 
\begin{equation}
W_1(G_{a^*},G_{\widehat a})\ge\frac{\Delta}{4K}.
\label{eq:joint_inverse_unmatched_transport}
\end{equation}
Applying the inverse inequality established in Section~\ref{sec:topic_separation_inverse_stability} and using $m\ge2$ and $\Delta\le2R$, we obtain that
\begin{align}
\delta_m
\ge c\left(1\wedge\sqrt m\,\Delta^{2q-2}W_1(G_{a^*},G_{\widehat a})\right)\ge c\left(1\wedge\frac{\Delta^{2q-1}}{4K}\right)
\ge c_1\Delta^{2q-1}.
\label{eq:joint_inverse_unmatched_spatial}
\end{align}
Since both $w(\widehat\alpha^{\tau_*})$ and $w(\alpha^*)$ belong to the probability simplex $\mathbb S_K$, their $\ell_1$ distance is at most $2$. Therefore,
\begin{equation}
\Delta^{2q-1}\|w(\widehat\alpha^{\tau_*})-w(\alpha^*)\|_1
\le C\delta_m.
\label{eq:joint_inverse_unmatched_weight}
\end{equation}
Together with \eqref{eq:joint_inverse_concentration_control} and the topic inverse inequality, this establishes \eqref{eq:joint_inverse_intermediate_matched} without requiring topic matching. Thus, the inverse inequality \eqref{eq:joint_inverse_intermediate_matched} holds for every fitted topic configuration.

It remains to convert the mean-weight and total-concentration discrepancies into a bound on the full Dirichlet parameter vector. Since $\alpha_j=\alpha_0w_j(\alpha)$ and $\|w(\alpha^*)\|_1=1$, we have
\begin{align}
\|\widehat\alpha^{\tau_*}-\alpha^*\|_1
&\le \widehat\alpha_0\|w(\widehat\alpha^{\tau_*})-w(\alpha^*)\|_1+|\widehat\alpha_0-\alpha_0^*|\nonumber\\
&\le K\overline\alpha\|w(\widehat\alpha^{\tau_*})-w(\alpha^*)\|_1+|\widehat\alpha_0-\alpha_0^*|.
\label{eq:joint_inverse_alpha_decomposition}
\end{align}
Furthermore, the identity $\alpha_0=\lambda(\alpha)^{-1}-1$ gives
\[
|\widehat\alpha_0-\alpha_0^*|
=(1+\widehat\alpha_0)(1+\alpha_0^*)|\lambda(\widehat\alpha)-\lambda(\alpha^*)|
\le (1+K\overline\alpha)^2|\lambda(\widehat\alpha)-\lambda(\alpha^*)|.
\]
Consequently, we obtain that 
\begin{equation}
\begin{aligned}
\|\widehat\alpha^{\tau_*}-\alpha^*\|_1
\le
K\overline\alpha\|w(\widehat\alpha^{\tau_*})-w(\alpha^*)\|_1+(1+K\overline\alpha)^2|\lambda(\widehat\alpha)-\lambda(\alpha^*)|.
\end{aligned}
\label{eq:joint_inverse_alpha_conversion}
\end{equation}
To compare the concentration term with the separation factor, recall that
\[
V_{a^*,\alpha^*}
=\sum_{1\le j<k\le K}w_j(\alpha^*)w_k(\alpha^*)\|a_j^*-a_k^*\|^2.
\]
Since $\alpha^*\in\mathcal A = [\underline\alpha, \overline{\alpha}]^K$, we have $w_j(\alpha^*)\ge\underline\alpha/(K\overline\alpha)$ for every $j\in[K]$. We deduce that 
\begin{equation}
V_{a^*,\alpha^*}
\ge\left(\frac{\underline\alpha}{K\overline\alpha}\right)^2\Delta^2.
\label{eq:joint_inverse_variance_lower}
\end{equation}
If $q\ge2$, the bound $\Delta\le2R$ implies $\Delta^{2q-1}\le C\Delta^2\le CV_{a^*,\alpha^*}$. If $q=1$, all clusters are singletons, and the between-cluster separation condition gives $V_{a^*,\alpha^*}\ge cD_0^2$. Since $\Delta\le2R$, we again obtain
\begin{equation}
\Delta^{2q-1} = \Delta \le 2R \le CV_{a^*,\alpha^*}.
\label{eq:joint_inverse_variance_comparison}
\end{equation}
Multiplying \eqref{eq:joint_inverse_alpha_conversion} by $\Delta^{2q-1}$ and applying \eqref{eq:joint_inverse_variance_comparison}, we conclude that
\begin{equation}
\begin{aligned}
\Delta^{2q-1}\|\widehat\alpha^{\tau_*}-\alpha^*\|_1
\le C\Big[
\Delta^{2q-1}\|w(\widehat\alpha^{\tau_*})-w(\alpha^*)\|_1+V_{a^*,\alpha^*}|\lambda(\widehat\alpha)-\lambda(\alpha^*)|
\Big].
\end{aligned}
\label{eq:joint_inverse_alpha_final_conversion}
\end{equation}
Substituting this inequality into \eqref{eq:joint_inverse_intermediate_matched} and adjusting the constant yields
\begin{equation}
\delta_m\ge c_G\left(1\wedge\left\{
\sqrt m\,\Delta^{2q-2}W_1(G_{a^*},G_{\widehat a})
+\Delta^{2q-1}\|\widehat\alpha^{\tau_*}-\alpha^*\|_1
\right\}\right).
\label{eq:joint_inverse_final}
\end{equation}
The constant depends only on $K$, $R$, $\mathcal A$, and the fixed cluster parameters when applicable, and is independent of $d$, $m$, $\Delta$, and the fitted minimum topic separation. This completes the proof.
\end{proof}

\section{Proof for Information Characterizations}
\subsection{Proof of Document-Count Lower Bound}\label{app:alpha_document_lower_bound}
\begin{proof}[Proof of Proposition~\ref{prop:alpha_document_lower_bound}]
Fix any unit vector $v\in\mathbb R^K$ and consider the local alternative
\[
\alpha^1
:=
\alpha^0+\frac{v}{2\sqrt{n\psi_1(\underline\alpha)}},
\]
where $\psi_1$ is the trigamma function. 
Since $\alpha^0$ belongs to the interior of $\mathcal A$, we have $\alpha^1\in\mathcal A$ for all sufficiently large $n$. Moreover, we have
\[
\|\alpha^1-\alpha^0\|_2
=
\frac{1}{2\sqrt{n\psi_1(\underline\alpha)}}.
\]
For fixed topic locations $a^*$, the observations within each document are generated conditionally on a single Dirichlet draw. By Lemma~\ref{lem:joint_relative_entropy} and the smoothness of the Dirichlet log-partition function, the KL divergence between the distributions of $n$ independent documents satisfies
\begin{align}
\operatorname{KL}\left(
\left(P_{a^*,\alpha^0}^{(m)}\right)^{\otimes n}
\,\middle\|\,
\left(P_{a^*,\alpha^1}^{(m)}\right)^{\otimes n}
\right)\le
n\operatorname{KL}\left(
\operatorname{Dir}(\alpha^0)
\,\middle\|\,
\operatorname{Dir}(\alpha^1)
\right)\le
\frac{n\psi_1(\underline\alpha)}{2}
\|\alpha^1-\alpha^0\|_2^2
=\frac18.
\label{eq:alpha_lower_bound_kl}
\end{align}
Consequently, Pinsker's inequality gives
\begin{equation}
\operatorname{TV}\left(
\left(P_{a^*,\alpha^0}^{(m)}\right)^{\otimes n},
\left(P_{a^*,\alpha^1}^{(m)}\right)^{\otimes n}
\right)
\le\frac14.
\label{eq:alpha_lower_bound_tv}
\end{equation}
Importantly, these bounds hold uniformly over $m\ge1$. Applying Le Cam's two-point inequality, we obtain that 
\begin{align}
&\inf_{\widehat\alpha}
\max_{\nu\in\{0,1\}}
\mathbb E_{a^*,\alpha^\nu}
\|\widehat\alpha-\alpha^\nu\|_2
\nonumber\\
&\qquad\ge
\frac{\|\alpha^1-\alpha^0\|_2}{4}
\left[
1-
\operatorname{TV}\left(
\left(P_{a^*,\alpha^0}^{(m)}\right)^{\otimes n},
\left(P_{a^*,\alpha^1}^{(m)}\right)^{\otimes n}
\right)
\right]
\nonumber\\
&\qquad\ge
\frac{3}{32\sqrt{n\psi_1(\underline\alpha)}}.
\label{eq:alpha_lower_bound_two_point}
\end{align}
This establishes \eqref{eq:alpha_document_count_lower_bound}, with constants independent of $m$. Since the topic locations are fixed under both alternatives, the same lower bound holds even when $a^*$ is known to the estimator.

We next consider a functional $T:\mathcal A\to\mathbb R$ that is differentiable at $\alpha^0$ and satisfies $\nabla T(\alpha^0)\ne0$. Choosing
$v=\frac{\nabla T(\alpha^0)}{\|\nabla T(\alpha^0)\|_2}$ and $\alpha^1 = \alpha^0 + v/2\sqrt{n\psi_1(\underline\alpha)}$ as 
in the preceding construction, differentiability gives us 
\begin{equation}
\begin{aligned}
T(\alpha^1)-T(\alpha^0)
=
\frac{\nabla T(\alpha^0)^\top v}
{2\sqrt{n\psi_1(\underline\alpha)}}
+o(n^{-1/2})=
\frac{\|\nabla T(\alpha^0)\|_2}
{2\sqrt{n\psi_1(\underline\alpha)}}
+o(n^{-1/2}).
\end{aligned}
\label{eq:alpha_functional_local_difference}
\end{equation}
Thus, for all sufficiently large $n$, we obtain
\[
|T(\alpha^1)-T(\alpha^0)|
\ge
\frac{\|\nabla T(\alpha^0)\|_2}
{4\sqrt{n\psi_1(\underline\alpha)}}.
\]
Applying Le Cam's two-point inequality to an arbitrary estimator $\widehat T$ and using \eqref{eq:alpha_lower_bound_tv}, we obtain
\begin{align}
&\inf_{\widehat T}
\max_{\nu\in\{0,1\}}
\mathbb E_{a^*,\alpha^\nu}
\left|\widehat T-T(\alpha^\nu)\right|
\nonumber\\
&\qquad\ge
\frac{|T(\alpha^1)-T(\alpha^0)|}{4}
\left[
1-
\operatorname{TV}\left(
\left(P_{a^*,\alpha^0}^{(m)}\right)^{\otimes n},
\left(P_{a^*,\alpha^1}^{(m)}\right)^{\otimes n}
\right)
\right]
\nonumber\\
&\qquad\ge
\frac{3\|\nabla T(\alpha^0)\|_2}
{64\sqrt{n\psi_1(\underline\alpha)}}.
\label{eq:alpha_functional_lower_bound}
\end{align}
More specifically, the total concentration $T(\alpha)=\alpha_0$ satisfies $\nabla T(\alpha)=\boldsymbol 1\ne0$. For each $j\in[K]$, the mean-weight functional $T(\alpha)=w_j(\alpha)=\alpha_j/\alpha_0$ satisfies
\[
\frac{\partial w_j(\alpha)}{\partial\alpha_k}
=
\frac{\mathbf 1_{\{j=k\}}-w_j(\alpha)}{\alpha_0},
\qquad k\in[K].
\]
Since $K\ge2$ and $\alpha\in \mathcal{A}$, we have $0<w_j(\alpha)<1$, and hence $\nabla w_j(\alpha)\ne0$. Therefore, \eqref{eq:alpha_functional_lower_bound} establishes the $n^{-1/2}$ lower bound for both the total concentration and each individual mean topic weight, uniformly over $m\ge1$. 
\end{proof}
\subsection{Proof of Long-document Limit}\label{app:long_document_limit}
\begin{proof}[Proof of Theorem~\ref{thm:alpha_long_document_limit}]
We consider the cases of distinct and identical topic supports separately.

\noindent\textbf{Case 1. Distinct topic supports.}
Suppose $G_{a^*}\ne G_{\widehat a}$. Since the document-density discrepancy is symmetric, we may interchange the two models and assume that $\widehat a_{j_0}\notin\{a_1^*,\ldots,a_K^*\}$ for some $j_0\in[K]$. Consider
\[
H(t):=e^{-\|t\|^2/4}\prod_{k=1}^K\|t-a_k^*\|^2.
\]
By the bounded Gaussian--Hermite representation, there exists a bounded measurable function $g:\mathbb R^d\to\mathbb R$ satisfying
\[
\mathbb E_{X\sim\mathcal N_d(t,I_d)}[g(X)]=H(t),\forall \, t\in\mathbb R^d.
\]
Since $H(\widehat a_{j_0})>0$, the conditional expectations under the two models satisfy
\[
\mathbb E_{\widehat a,\widehat\alpha}[g(X)\mid\Pi]
=\sum_{j=1}^K\Pi_j H(\widehat a_j)>0
\quad\text{, for almost surely } \Pi.
\]
Consider the test
\[
\phi_m:=\mathbf 1\left\{
\frac1m\sum_{r=1}^m g(X_r)>m^{-1/4}
\right\}.
\]
Under the true model $(a^*,\alpha^*)$, conditional on $\Pi$, the observations $X_1,\ldots,X_m$ are independent and identically distributed. Since $H(a_k^*)=0$ for every $k\in[K]$, we have
\[
\mathbb E_{a^*,\alpha^*}[g(X_r)\mid\Pi]
=\sum_{k=1}^K\Pi_k H(a_k^*)=0.
\]
Moreover, the boundedness of $g$ implies
\[
\operatorname{Var}_{a^*,\alpha^*}(g(X_r)\mid\Pi)
\le\mathbb E_{a^*,\alpha^*}[g(X_r)^2\mid\Pi]
\le\|g\|_\infty^2.
\]
By conditional independence, we have 
\[
\operatorname{Var}_{a^*,\alpha^*}
\left(\frac1m\sum_{r=1}^m g(X_r)\,\middle|\,\Pi\right)
\le\frac{\|g\|_\infty^2}{m}.
\]
Applying Chebyshev's inequality conditionally on $\Pi$ yields
\begin{align*}
\mathbb P_{a^*,\alpha^*}(\phi_m=1\mid\Pi)
&=
\mathbb P_{a^*,\alpha^*}\left(
\frac1m\sum_{r=1}^m g(X_r)>m^{-1/4}
\,\middle|\,\Pi
\right)\\
&\le
\frac{
\operatorname{Var}_{a^*,\alpha^*}
\left(\frac1m\sum_{r=1}^m g(X_r)\mid\Pi\right)
}{m^{-1/2}}
\le\frac{\|g\|_\infty^2}{\sqrt m}.
\end{align*}
Taking expectations with respect to $\Pi$, we conclude that
\[
\mathbb P_{a^*,\alpha^*}(\phi_m=1) = \mathbb{E}_{a^*, \alpha^*}[\mathbb P_{a^*,\alpha^*}(\phi_m=1\mid \Pi)]
\le\frac{\|g\|_\infty^2}{\sqrt m} \to 0, \text{as }m\to\infty.
\]
Similarly, under the fitted model,
\begin{align*}
\mathbb P_{\widehat a,\widehat\alpha}(\phi_m=0)
&\le
\frac{\|g\|_\infty^2}{\sqrt m}
+\mathbb P_{\widehat\alpha}\left(
\sum_{j=1}^K\Pi_jH(\widehat a_j)
\le2m^{-1/4}
\right) \to 0.
\end{align*}
Indeed, the first term vanishes as $m\to\infty$, while the second converges to zero because $\sum_{j=1}^K\Pi_jH(\widehat a_j)>0$ almost surely. Since the minimum sum of testing errors equals one minus the Total Variation distance, we obtain
\[
1-\frac12d_m\bigl((a^*,\alpha^*),(\widehat a,\widehat\alpha)\bigr)
\le
\mathbb P_{a^*,\alpha^*}(\phi_m=1)
+\mathbb P_{\widehat a,\widehat\alpha}(\phi_m=0)
\to 0.
\]
Equivalently, $
\lim_{m\to\infty}
d_m\bigl((a^*,\alpha^*),(\widehat a,\widehat\alpha)\bigr)=2.$

\noindent\textbf{Case 2. Identical topic supports.}
Suppose $G_{a^*}=G_{\widehat a}$. Since the true topic locations are pairwise distinct, there exists a permutation $\tau\in\mathfrak S_K$ such that $\widehat a_{\tau(j)}=a_j^*$ for every $j\in[K]$. Thus, after relabeling, the two models have identical topic locations and differ only in their Dirichlet parameters.

Consider an infinite sequence $(X_r)_{r\ge1}$ generated under $(a^*,\alpha^*)$, with latent topic proportions $\Pi\sim\operatorname{Dir}(\alpha^*)$. Define the Dirichlet likelihood ratio
\[
L(\Pi):=
\frac{
\dd\operatorname{Dir}(\widehat\alpha^\tau)
}{
\dd\operatorname{Dir}(\alpha^*)
}(\Pi).
\]
Since both Dirichlet distributions have strictly positive densities on the simplex interior, $L(\Pi)$ is well-defined almost surely, with $L(\Pi)\ge0$ and $\mathbb E_{a^*,\alpha^*}[L(\Pi)]=1$. Because the conditional distribution of $X_{1:m}$ given $\Pi$ is identical under the two models, the likelihood ratio of their observed document distributions satisfies
\begin{equation}
\frac{
p_{\widehat a,\widehat\alpha}^{(m)}(X_{1:m})
}{
p_{a^*,\alpha^*}^{(m)}(X_{1:m})
}
=
\mathbb E_{a^*,\alpha^*}
\left[L(\Pi)\mid X_1,\ldots,X_m\right].
\label{eq:alpha_long_document_likelihood_ratio}
\end{equation}
We next establish that $\Pi$ is measurable with respect to $\sigma(X_1,X_2,\ldots)$. As established by the bounded Gaussian test-function construction in the proof of Proposition~\ref{prop:alpha_mean_weight_stability}, the distinctness of $a_1^*,\ldots,a_K^*$ ensures the existence of bounded measurable functions $g_1,\ldots,g_K$ satisfying
\[
\mathbb E_{X\sim\mathcal N_d(a_k^*,I_d)}[g_j(X)]
=\mathbf 1_{\{j=k\}},
\qquad \forall \,  j,k\in[K].
\]
Consequently, conditional on $\Pi$,
\[
\mathbb E_{a^*,\alpha^*}[g_j(X_r)\mid\Pi]
=
\sum_{k=1}^K\Pi_k
\mathbb E_{X\sim\mathcal N_d(a_k^*,I_d)}[g_j(X)]
=\Pi_j.
\]
By the conditional strong law of large numbers,
\[
\frac1m\sum_{r=1}^m g_j(X_r)
\xrightarrow[m\to\infty]{\mathrm{a.s.}} \Pi_j
\qquad\text{almost surely},
\quad j\in[K].
\]
It follows that $\Pi$, and hence $L(\Pi)$, is measurable with respect to $\sigma(X_1,X_2,\ldots)$. Since $L(\Pi)$ is integrable, the conditional expectations in \eqref{eq:alpha_long_document_likelihood_ratio} form a uniformly integrable martingale. The martingale convergence theorem therefore yields
\[
\mathbb E_{a^*,\alpha^*}
\left[L(\Pi)\mid X_1,\ldots,X_m\right]
\xrightarrow[m\to \infty]{\mathrm{a.s.}, L_1}
\mathbb E_{a^*,\alpha^*}
\left[L(\Pi)\mid X_1,X_2,\ldots\right]
=L(\Pi)
\]
 Consequently, we have 
\begin{align}
\lim_{m\to\infty}
d_m\bigl((a^*,\alpha^*),(\widehat a,\widehat\alpha)\bigr) 
&= \lim_{m \to \infty}\int_{(\mathbb R^d)^m}\left|p^{(m)}_{a^*,\alpha^*}(x) - p^{(m)}_{\widehat a, \widehat \alpha}(x)\right|\dd x \nonumber\\
&= \lim_{m \to \infty}\int_{(\mathbb R^d)^m}p^{(m)}_{a^*,\alpha^*}(x)\left|\dfrac{p^{(m)}_{\widehat a, \widehat \alpha}(x)}{p^{(m)}_{a^*,\alpha^*}(x)} - 1\right|\dd x \nonumber\\
&= 
\lim_{m\to\infty}
\mathbb E_{a^*,\alpha^*}
\left|
\mathbb E_{a^*,\alpha^*}
[L(\Pi)\mid X_1,\ldots,X_m]-1
\right|
\nonumber\\
&=
\mathbb E_{a^*,\alpha^*}|L(\Pi)-1|
\nonumber\\
&=
\bigl\|
\operatorname{Dir}(\alpha^*)
-\operatorname{Dir}(\widehat\alpha^\tau)
\bigr\|_1.
\label{eq:alpha_long_document_limit_proof}
\end{align}
The limiting discrepancy $\bigl\|
\operatorname{Dir}(\alpha^*)
-\operatorname{Dir}(\widehat\alpha^\tau)
\bigr\|_1$ is strictly less than $2$, since the two Dirichlet densities are strictly positive on the simplex interior and therefore have positive overlap. Moreover, the limiting discrepancy vanishes if and only if $\operatorname{Dir}(\alpha^*)=\operatorname{Dir}(\widehat\alpha^\tau)$. To establish the equivalence with $\widehat\alpha^\tau=\alpha^*$, recall that
\[
\mathbb E_\alpha[\Pi_j]=w_j(\alpha),
\qquad
\operatorname{Var}_\alpha(\Pi_j)
=
\frac{w_j(\alpha)(1-w_j(\alpha))}{1+\alpha_0}.
\]
Equality of the two Dirichlet distributions implies equality of their mean-weight vectors. Since $K\ge2$ and all Dirichlet coordinates are positive, $0<w_j(\alpha)<1$ for every $j\in[K]$. Equality of any coordinate variance therefore implies $\widehat\alpha_0=\alpha_0^*$, and hence $\widehat\alpha_{\tau(j)}=\alpha_j^*$ for all $j\in[K]$. This completes the proof.
\end{proof}

\subsection{Proof of Fisher Information for Joint Parameters}\label{app:fisher}

\begin{proof}[Proof of Theorem~\ref{thm:alpha_two_information_scales}]
Throughout the proof, all expectations and Fisher information matrices are evaluated at $(a^*,\alpha^*)$. We first establish differentiability in quadratic mean and positive definiteness of the joint Fisher information matrix. We then derive the information bounds for the topic locations and characterize the limiting efficient information for the Dirichlet parameters.

\noindent\textbf{Step 1. Differentiability in quadratic mean and Fisher information identities.}
Consider the complete-data model consisting of the latent topic proportions $\Pi$, topic assignments $Z_1,\ldots,Z_m$, and observations $X_1,\ldots,X_m$. Differentiating its log-likelihood with respect to the topic locations and Dirichlet parameters gives the complete-data scores
\begin{equation}
U_{m,j}:=\sum_{r=1}^m\mathbf 1_{\{Z_r=j\}}(X_r-a_j^*),
\qquad
S_j(\Pi):=\psi(\alpha_0^*)-\psi(\alpha_j^*)+\log\Pi_j,
\label{eq:alpha_complete_scores}
\end{equation}
for $j\in[K]$, where $\psi$ denotes the digamma function. Let $U_m\in\mathbb (R^{d})^K$ and $S(\Pi)\in\mathbb R^K$ denote the vectors formed by these score coordinates.

The complete-data model is differentiable in quadratic mean at $(a^*,\alpha^*)$. Indeed, on a sufficiently small compact neighborhood of the true parameter, all Dirichlet coordinates remain bounded away from zero. The first and second derivatives of the square-root likelihood are then square-integrable, since Gaussian distributions have finite moments of every order and
\[
\int_0^1t^{c-1}|\log t|^r\,dt
=\frac{r!}{c^{r+1}}<\infty,\forall \, c>0, r\in\mathbb N.
\]
Consequently, the complete-data square-root likelihood admits a first-order expansion in $L^2$, with score vector $(U_m^\top,S(\Pi)^\top)^\top$.

The observed model is obtained by marginalizing over $(\Pi,Z_1,\ldots,Z_m)$. Since differentiability in quadratic mean is preserved under parameter-independent marginalization, the observed document model is also differentiable in quadratic mean, with score vectors
\begin{equation}
s_{a,m}(X_{1:m})
=
\mathbb E[U_m\mid X_{1:m}],
\qquad
s_{\alpha,m}(X_{1:m})
=
\mathbb E[S(\Pi)\mid X_{1:m}].
\label{eq:alpha_observed_scores}
\end{equation}
Moreover, conditional centering of the Gaussian observation noise and the Dirichlet moment and score identities yield
\begin{align}
\mathbb E[U_mU_m^\top]
&=
m\,\operatorname{diag}(w(\alpha^*))\otimes I_d,
\label{eq:alpha_complete_location_information}\\
\mathbb E[S(\Pi)S(\Pi)^\top]
&=
\mathcal I_D(\alpha^*),
\label{eq:alpha_complete_dirichlet_information}\\
\mathbb E[U_mS(\Pi)^\top]
&=0.
\label{eq:alpha_complete_score_orthogonality}
\end{align}
In particular, the last identity follows from $\mathbb E[U_m\mid\Pi,Z_{1:m}]=0$.

\noindent\textbf{Step 2. Positive definiteness of the joint Fisher information.} 

For $u=(u_1,\ldots,u_K)\in(\mathbb{R}^d)^K$ and $v\in\mathbb{R}^K$, we have
\[
(u,v)^\top \mathcal{I}_m (u,v)
= \mathbb{E}_{a^*,\alpha^*}\big[(u^\top s_{a,m} + v^\top s_{\alpha,m})^2\big] \ge 0 .
\]
Hence $\mathcal{I}_m \succ 0$ if and only if $(u,v)^\top \mathcal{I}_m (u,v) = 0$ forces $(u,v)=0$.
Suppose $(u,v)^\top \mathcal{I}_m (u,v) = 0$. It is equivalent to
\[
u^\top s_{a,m} + v^\top s_{\alpha,m} = 0, \qquad \mathbb{P}^{(m)}_{a^*,\alpha^*}\text{-almost surely},
\]
Since $u^\top s_{a,m}+v^\top s_{\alpha,m}=0$ almost surely, the score identity yields
\[
\left.
\frac{d}{dt}
p_{a^*+tu,\alpha^*+tv}^{(m)}(x_{1:m})
\right|_{t=0}
=
p_{a^*,\alpha^*}^{(m)}(x_{1:m})
\left(u^\top s_{a,m}(x_{1:m})
+v^\top s_{\alpha,m}(x_{1:m})\right)
=0
\]
for almost every $x_{1:m}$. Since the directional score vanishes almost surely, the
first-order derivative of the one-observation marginal
distribution $X_1 \sim \sum_{j=1}^Kw_j(\alpha^*)\phi(X - a_j^*)$ also vanishes along $(u,v)$. To characterize
the corresponding null directions, consider its
moment-generating function
\[
\mathbb E_{a^*,\alpha^*}
[e^{\langle t,X_1\rangle}]
=
e^{\|t\|^2/2}
\sum_{j=1}^K
w_j(\alpha^*)e^{\langle a_j^*,t\rangle},
\qquad t\in\mathbb R^d.
\]
Differentiating with respect to $(a,\alpha)$ at
$(a^*,\alpha^*)$ in the direction $(u,v)$ yields
\[
\sum_{j=1}^K e^{\langle a_j^*,t\rangle}
\left[
w_j(\alpha^*)\langle u_j,t\rangle
+
\frac{
v_j-w_j(\alpha^*)\sum_{k=1}^K v_k
}{\alpha_0^*}
\right]
=0,\forall\,  t\in\mathbb R^d.
\]
Since the topic locations are pairwise distinct,
the linear independence of exponential polynomials
implies $u_j=0$ and
$v_j=w_j(\alpha^*)\sum_{k=1}^K v_k$
for every $j\in[K]$. Consequently, $u=0$ and
$v=c\alpha^*$ for some $c\in\mathbb R$. For $m\ge2$, the directional derivative of the within-document covariance must also vanish. Established in \eqref{eq:cross-variance}, we have $\operatorname{tr}[\operatorname{Cov}(X_1,X_2)]
=
\lambda(\alpha^*)V_{a^*,\alpha^*}$. 
Along the direction $(u,v)=(0,c\alpha^*)$, the topic locations and mean weights remain unchanged. Therefore,
\[
0=
\left.
\frac{\dd}{\dd t}
\operatorname{tr}\{
\operatorname{Cov}_{a^*,\alpha^*+tc\alpha^*}(X_1,X_2)
\}
\right|_{t=0}
=
-\frac{c\alpha_0^*}{(1+\alpha_0^*)^2}
V_{a^*,\alpha^*}.
\]
Since $V_{a^*,\alpha^*}>0$ for distinct topic locations and positive mean weights, we conclude that $c=0$. Hence $(u,v)=0$, leading to $I_m\succ0$. 

For $m=1$, the marginal distribution depends on $\alpha^*$ only through $w(\alpha^*)$. Since $w(c\alpha^*)=w(\alpha^*)$ for every $c>0$, the direction $(0,\alpha^*)$ belongs to the null space of $\mathcal I_1$. The preceding one-observation argument also shows that this is its only null direction.

\noindent\textbf{Step 3. Efficient Fisher information for the topic locations.}
Since $\mathcal I_m\succ0$ for $m\ge2$, the variational characterization of the Schur complement gives, for every $u\in\mathbb R^{Kd}$,
\begin{equation}
u^\top\mathcal I_{a\mid\alpha,m}u
=
\inf_{v\in\mathbb R^K}
\begin{pmatrix}u\\v\end{pmatrix}^{\!\top}
\mathcal I_m
\begin{pmatrix}u\\v\end{pmatrix}.
\label{eq:alpha_topic_schur_variational}
\end{equation}
Fix $u\ne0$ and consider the polynomial
\begin{equation}
Q_u(t)
:=
\sum_{j:u_j\ne0}
e^{\|a_j^*\|^2/4}
\left\langle
\frac{u_j}{\|u_j\|},t-a_j^*
\right\rangle
\prod_{k\ne j}\|t-a_k^*\|^2.
\label{eq:alpha_topic_information_polynomial}
\end{equation}
This polynomial has degree at most $2K-1$ and depends only on the subspace spanned by $a_1^*,\ldots,a_K^*,u_1,\ldots,u_K$, whose dimension is at most $2K$. Since $a^*\in B_d(R)^K$, its coefficient norm in orthonormal coordinates on this subspace is bounded by $C(K,R)$, uniformly over $u$ and $d$. By the bounded Gaussian-Hermite representation in Lemma~\ref{lem:RKHS}, there exists a bounded Gaussian test function $f_u:\mathbb R^d\to\mathbb R$ satisfying
\[
\mathbb E_{X\sim\mathcal N_d(t,I_d)}[f_u(X)]
=
e^{-\|t\|^2/4}Q_u(t),
\qquad
\|f_u\|_\infty\le B(K,R),
\]
where $B(K,R)$ depends only on $K$ and $R$. By construction, for every $j\in[K]$, we have
\begin{equation}
\begin{aligned}
\mathbb E_{X\sim\mathcal N_d(a_j^*,I_d)}[f_u(X)]
&=0,\\
\left.
\frac{d}{ds}
\mathbb E_{X\sim\mathcal N_d(a_j^*+su_j,I_d)}[f_u(X)]
\right|_{s=0}
&=
\rho_j(a^*)\|u_j\|,
\end{aligned}
\label{eq:alpha_information_witness_gradient}
\end{equation}
where $\rho_j(a^*)=\prod_{k\ne j}\|a_j^*-a_k^*\|^2$. The derivative identity follows because all terms in \eqref{eq:alpha_topic_information_polynomial} indexed by $k\ne j$ vanish to second order at $a_j^*$. Consider the parameter-independent binary channel
\[
\mathbb P(Y_r=1\mid X_r)
=
\frac12\left(1+\frac{f_u(X_r)}{B(K,R)}\right),
\qquad \forall \,  r\in[m].
\]
At $(a^*,\alpha^*)$, the identities in \eqref{eq:alpha_information_witness_gradient} imply that $Y_1,\ldots,Y_m$ are independent Bernoulli variables with success probability $1/2$, conditional on $\Pi$. Under a joint local perturbation $(a^*+su,\alpha^*+sv)$, the derivative of the conditional success probability at $s=0$ is
\[
\left.
\frac{d}{ds}\mathbb P_s(Y_r=1\mid\Pi)
\right|_{s=0}
=
\frac{1}{2B(K,R)}
\sum_{j=1}^K
\Pi_j\rho_j(a^*)\|u_j\|,
\]
where, for brevity, we write
$\mathbb P_s:=\mathbb P_{a^*+su,\alpha^*+sv}$ for any $s$.  
Under the local perturbation $(a^*+su,\alpha^*+sv)$,
the conditional distribution of $X_r$ given $\Pi=\pi$
is a Gaussian mixture with component locations
$a_j^*+su_j$ and mixing weights $\pi_j$. Consequently,
\[
\mathbb P_s(Y_r=1\mid\Pi=\pi)
=
\frac12+
\frac{1}{2B(K,R)}
\sum_{j=1}^K
\pi_j
\mathbb E_{X\sim\mathcal N_d(a_j^*+su_j,I_d)}
[f_u(X)].
\]
By the construction of $f_u$, its Gaussian convolution
vanishes at each $a_j^*$, and its directional derivative
along $u_j$ equals $\rho_j(a^*)\|u_j\|$. Therefore,
\[
\begin{aligned}
\left.\mathbb P_s(Y_r=1\mid\Pi=\pi)\right|_{s=0}
&=\frac12,\\
\left.\frac{d}{ds}
\mathbb P_s(Y_r=1\mid\Pi=\pi)\right|_{s=0}
&=
\frac{1}{2B(K,R)}
\sum_{j=1}^K
\pi_j\rho_j(a^*)\|u_j\|.
\end{aligned}
\]
Since $Y_1,\ldots,Y_m$ are conditionally independent Bernoulli variables given $\Pi$, differentiation of their conditional log-likelihood at $s=0$ yields
\[
\begin{aligned}
\left.\frac{d}{ds}\log\mathbb P_s(Y_{1:m}\mid\Pi=\pi)\right|_{s=0}
&=
\sum_{r=1}^m
\frac{Y_r-\frac12}{\frac14}
\left.\frac{d}{ds}\mathbb P_s(Y_r=1\mid\Pi=\pi)\right|_{s=0}\\
&=
\frac{1}{B(K,R)}
\left(\sum_{j=1}^K\pi_j\rho_j(a^*)\|u_j\|\right)
\sum_{r=1}^m(2Y_r-1).
\end{aligned}
\]
The joint directional score of $(Y_{1:m},\Pi)$ additionally contains the Dirichlet score $v^\top S(\Pi)$. At the true parameter $(a^*,\alpha^*)$, however, $\mathbb P_0(Y_r=1\mid\Pi)=1/2$ for every $r$, so $Y_{1:m}$ is independent of $\Pi$. Consequently, we obtain 
\[
\mathbb E_{a^*,\alpha^*}[v^\top S(\Pi)\mid Y_{1:m}]
=
\mathbb E_{\alpha^*}[v^\top S(\Pi)]=0,
\qquad
\mathbb E_{a^*,\alpha^*}[\Pi_j\mid Y_{1:m}]
=w_j(\alpha^*),\forall \, j \in [K].
\]
By the conditional-expectation identity for observed-data scores, the marginal directional score of the binary experiment is therefore
\begin{equation}
\left.\frac{d}{ds}\log\mathbb P_s(Y_{1:m})\right|_{s=0}
=
\frac{1}{B(K,R)}
\left(\sum_{j=1}^K w_j(\alpha^*)\rho_j(a^*)\|u_j\|\right)
\sum_{r=1}^m(2Y_r-1).
\label{eq:alpha_binary_information_score}
\end{equation}
In particular, the marginal binary score is independent of the Dirichlet perturbation direction $v$. Since $Y_1,\ldots,Y_m$ are independent Bernoulli variables with success probability $1/2$ under $(a^*,\alpha^*)$, we have $\mathbb E_{a^*,\alpha^*}
\left[\left(\sum_{r=1}^m(2Y_r-1)\right)^2\right]
=m.$
Since $Y_1,\ldots,Y_m$ are independent fair Bernoulli
variables at $(a^*,\alpha^*)$, the Fisher information of the binary experiment $Y_{1:m}$
along the local perturbation $(u,v)$ is
\begin{equation}
\frac{m}{B(K,R)^2}
\left(\sum_{j=1}^K w_j(\alpha^*)\rho_j(a^*)\|u_j\|\right)^2.
\label{eq:alpha_binary_information_lower}
\end{equation}
Since the binary observations are obtained through a parameter-independent Markov kernel, the data-processing inequality for Fisher information implies that, for every $v\in\mathbb R^K$,
\[
(u,v)^\top\mathcal I_m(u,v)
\ge
\frac{m}{B(K,R)^2}
\left(\sum_{j=1}^K w_j(\alpha^*)\rho_j(a^*)\|u_j\|\right)^2.
\]
Taking the infimum over $v$ and applying the variational characterization of the Schur complement in \eqref{eq:alpha_topic_schur_variational}, we obtain
\[
u^\top\mathcal I_{a\mid\alpha,m}u
\ge
\frac{m}{B(K,R)^2}
\left(\sum_{j=1}^K w_j(\alpha^*)\rho_j(a^*)\|u_j\|\right)^2.
\]
For the upper bound, the Schur complement inequality and the complete-data Fisher information bound in \eqref{eq:alpha_complete_location_information} give
\[
\mathcal I_{a\mid\alpha,m}
\preceq
\mathcal I_{aa,m}
\preceq
m\,\operatorname{diag}(w(\alpha^*))\otimes I_d.
\]
Combining the two inequalities yields
\begin{equation}
\begin{aligned}
\frac{m}{B(K,R)^2}
\left(\sum_{j=1}^K w_j(\alpha^*)\rho_j(a^*)\|u_j\|\right)^2
\le u^\top\mathcal I_{a\mid\alpha,m}u\le m\sum_{j=1}^K w_j(\alpha^*)\|u_j\|^2.
\end{aligned}
\label{eq:alpha_topic_efficient_information_bound}
\end{equation}
This establishes part~(i) with $c(K,R)=B(K,R)^{-2}$.

\noindent\textbf{Step 4. Fisher information bounds for the Dirichlet parameters.}
By \eqref{eq:alpha_observed_scores}, the observed Dirichlet score satisfies
\[
s_{\alpha,m}
=
\mathbb E[S(\Pi)\mid X_1,\ldots,X_m].
\]
Since $S(\Pi)\in L^2$, the sequence $(s_{\alpha,m})_{m\ge1}$ is an $L^2$ martingale with respect to the filtration generated by the observations. Conditional Jensen's inequality therefore gives
\begin{equation}
\mathcal I_{\alpha\alpha,m}
=
\mathbb E[s_{\alpha,m}s_{\alpha,m}^\top]
\preceq
\mathbb E[S(\Pi)S(\Pi)^\top]
=
\mathcal I_D(\alpha^*).
\label{eq:alpha_dirichlet_information_ceiling}
\end{equation}
Moreover, martingale orthogonality implies
\[
\mathcal I_{\alpha\alpha,m+1}
-
\mathcal I_{\alpha\alpha,m}
=
\mathbb E\left[
(s_{\alpha,m+1}-s_{\alpha,m})
(s_{\alpha,m+1}-s_{\alpha,m})^\top
\right]
\succeq0.
\]
Thus, $\mathcal I_{\alpha\alpha,m}$ is nondecreasing in the positive-semidefinite order.

We next establish the limiting information as $m\to\infty$. Since the true topic locations are pairwise distinct, similar to Step 2 in the proof of Appendix~\ref{app:individual_mean_weight}, we can construct functions $g_1,\ldots,g_K$ satisfying
\[
\mathbb E_{X\sim\mathcal N_d(a_k^*,I_d)}[g_j(X)]
=
\mathbf 1_{\{j=k\}},\forall\,  j,k\in[K].
\]
Conditional on $\Pi$, the observations $X_1, \ldots, X_m$ are independent and identically distributed, with
\[
\mathbb E[g_j(X_r)\mid\Pi]
=
\sum_{k=1}^K
\Pi_k
\mathbb E_{X\sim\mathcal N_d(a_k^*,I_d)}[g_j(X)]
=
\Pi_j,\forall \,  1 \le r \le m.
\]
The conditional strong law of large numbers consequently yields
\begin{equation}
\frac1m\sum_{r=1}^m g_j(X_r)
\xrightarrow[m\to \infty]{a.s.}\Pi_j, \forall \, j\in[K].
\label{eq:alpha_latent_proportion_recovery}
\end{equation}
Hence $\Pi$ and $S(\Pi)$ are measurable with respect to $\sigma(X_1,X_2,\ldots)$. By the $L^2$ martingale convergence theorem, we obtain 
\begin{equation}\label{eq:alpha_dirichlet_score_convergence}
    \mathbb E\left[
\|s_{\alpha,m}-S(\Pi)\|_2^2
\right]\to 0.
\end{equation}
Therefore, we also obtain 
\begin{equation}
\mathcal I_{\alpha\alpha,m}
=
\mathbb E[s_{\alpha,m}s_{\alpha,m}^\top]
\longrightarrow
\mathbb E[S(\Pi)S(\Pi)^\top]
=
\mathcal I_D(\alpha^*).
\label{eq:alpha_dirichlet_information_limit}
\end{equation}
Finally, since $\mathcal I_m\succ0$ for $m\ge2$, the corresponding Schur complement is positive definite. Together with \eqref{eq:alpha_dirichlet_information_ceiling}, this gives
\[
0\prec
\mathcal I_{\alpha\mid a,m}
\preceq
\mathcal I_{\alpha\alpha,m}
\preceq
\mathcal I_D(\alpha^*),
\]
proving part~(ii).

\noindent\textbf{Step 5. Limiting efficient information with unknown topic locations.}
We next establish the asymptotic vanishing of the Schur-complement correction
$\mathcal I_{\alpha a,m}\mathcal I_{aa,m}^{-1}\mathcal I_{a\alpha,m}$.
By the conditional-expectation representation of the observed scores in
\eqref{eq:alpha_observed_scores} and the tower property,
\[
\mathcal I_{a\alpha,m}
=
\mathbb E[s_{a,m}s_{\alpha,m}^\top]
=
\mathbb E[U_m s_{\alpha,m}^\top].
\]
Moreover, the complete-data location and Dirichlet scores are orthogonal,
namely $\mathbb E[U_mS(\Pi)^\top]=0$. Therefore, we have 
\begin{equation}
\mathcal I_{a\alpha,m}
=
\mathbb E\left[U_m(s_{\alpha,m}-S(\Pi))^\top\right].
\label{eq:alpha_information_cross_residual}
\end{equation}
For arbitrary unit vectors $u\in\mathbb (R^{d})^K$ and
$v\in\mathbb R^K$, the Cauchy--Schwarz inequality and
the complete-data information identity
\eqref{eq:alpha_complete_location_information} yield
\[
\begin{aligned}
|u^\top\mathcal I_{a\alpha,m}v|^2
\le
\mathbb E[(u^\top U_m)^2]\,
\mathbb E\left[
\left(v^\top(s_{\alpha,m}-S(\Pi))\right)^2
\right]\le
m\,\mathbb E\left[
\|s_{\alpha,m}-S(\Pi)\|_2^2
\right].
\end{aligned}
\]
Taking the supremum over all unit vectors $u$ and $v$
gives the operator-norm bound
\begin{equation}
\|\mathcal I_{a\alpha,m}\|_{\mathrm{op}}^2
\le
m\,\mathbb E\left[
\|s_{\alpha,m}-S(\Pi)\|_2^2
\right].
\label{eq:alpha_cross_information_bound}
\end{equation}
By the lower bound for the efficient location information
in \eqref{eq:alpha_topic_efficient_information_bound},
\[
\mathcal I_{aa,m}
\succeq
\mathcal I_{a\mid\alpha,m}
\succeq
c(K,R)m
\left(
\min_{j\in[K]}w_j(\alpha^*)\rho_j(a^*)
\right)^2 I_{Kd}.
\]
Since the topic locations are pairwise distinct and
$\alpha^*\in(0,\infty)^K$, we have
$\min_{j\in[K]}w_j(\alpha^*)\rho_j(a^*)>0$.
The preceding positive-definite lower bound therefore implies
\begin{equation}
\|\mathcal I_{aa,m}^{-1}\|_{\mathrm{op}}
\le
\frac{1}{
c(K,R)m
\left(
\min_{j\in[K]}w_j(\alpha^*)\rho_j(a^*)
\right)^2
}.
\label{eq:alpha_location_inverse_information}
\end{equation}
Combining \eqref{eq:alpha_cross_information_bound}
and \eqref{eq:alpha_location_inverse_information}
with the submultiplicativity of the operator norm, we obtain
\begin{equation}
\begin{aligned}
\left\|
\mathcal I_{\alpha a,m}
\mathcal I_{aa,m}^{-1}
\mathcal I_{a\alpha,m}
\right\|_{\mathrm{op}}
&\le
\|\mathcal I_{a\alpha,m}\|_{\mathrm{op}}^2
\|\mathcal I_{aa,m}^{-1}\|_{\mathrm{op}}\\
&\le
\frac{
\mathbb E\left[
\|s_{\alpha,m}-S(\Pi)\|_2^2
\right]
}{
c(K,R)
\left(
\min_{j\in[K]}w_j(\alpha^*)\rho_j(a^*)
\right)^2
}
\xrightarrow[m\to \infty]{} 0,
\end{aligned}
\label{eq:alpha_nuisance_correction_vanishes}
\end{equation}
where the convergence follows from the $L^2$ convergence
of the observed Dirichlet score in
\eqref{eq:alpha_dirichlet_score_convergence}.
Finally, the Schur-complement identity
$\mathcal I_{\alpha\mid a,m}
=
\mathcal I_{\alpha\alpha,m}
-
\mathcal I_{\alpha a,m}
\mathcal I_{aa,m}^{-1}
\mathcal I_{a\alpha,m},$
together with
\eqref{eq:alpha_dirichlet_information_limit}
and \eqref{eq:alpha_nuisance_correction_vanishes}, yields
\[
\lim_{m\to\infty}\mathcal I_{\alpha\mid a,m}
=
\mathcal I_D(\alpha^*).
\]
This establishes part~(iii) and completes the proof.
\end{proof}

\section{Proofs of Minimax Lower Bounds}
\label{app:minimax-local-lower-bounds}

\begin{proof}[Proof of Theorem~\ref{thm:minimax-local-lower}]
\textbf{Case 1.} Consider $q =1$, where all clusters are singletons, and the multi-cluster condition implies $\Delta\ge D_0>0$. We establish the lower bounds through separate two-point perturbations.

For topic location recovery, fix an interior admissible configuration $(a,\alpha)$ and perturb one location as $a_1(t)=a_1+tv$, where $\|v\|=1$, while keeping all other parameters fixed. For sufficiently small $|t|$, the perturbed configuration remains admissible, and $W_1(G_{a(t)},G_a)=|t|/K$. By conditioning on the latent topic proportion and applying Lemma~\ref{lem:joint_relative_entropy}, we have 
$$
\mathrm{KL}\left(p_{a(t),\alpha}^{(m)}\,\middle\|\,p_{a,\alpha}^{(m)}\right)
\le \frac{m}{2}w_1(\alpha)t^2.
$$
Choosing $|t|\asymp(nm)^{-1/2}$ and applying Le Cam's two-point method yields
$$
\mathfrak R_{n,m}(\Theta_{\alpha_0}, 
W_1)\gtrsim(nm)^{-1/2}.
$$

For Dirichlet mean-weight recovery, keep the topic locations fixed and consider $\alpha(t)=\alpha+t(e_1-e_2)$, where $e_i\in\mathbb R^K$ denotes the $i$-th standard basis vector, so that $\alpha_0(t)=\alpha_0$. Choosing an interior reference vector with equal coordinates ensures that the permutation-invariant mean-weight distance is $\|w(\alpha(t)) - w(\alpha)\|_1 = 2|t|/\alpha_0$. By Lemma~\ref{lem:joint_relative_entropy} and the local quadratic bound for the Dirichlet KL divergence, we have 
$$
\mathrm{KL}\left(p_{a,\alpha(t)}^{(m)}\,\middle\|\,p_{a,\alpha}^{(m)}\right)
\le
\mathrm{KL}\left(\operatorname{Dir}(\alpha(t))\,\middle\|\,\operatorname{Dir}(\alpha)\right)
\le Ct^2,
$$
for all $m\ge1$. Taking $|t|\asymp n^{-1/2}$ and applying Le Cam's method gives
$$
\mathfrak R_{n,m}(\Theta_{\alpha_0}, \|\widehat \alpha^{\tau^*} - \alpha^*\|)\gtrsim n^{-1/2}.
$$
Since $L_{m,1}(\alpha_0)=m$ and $\Delta\ge D_0>0$, these bounds imply the claimed inequalities for $q=1$. The remainder of the proof therefore considers $q\ge2$.

\textbf{Case 2.} Fix $q\ge2$ and an admissible reference configuration $(a,\alpha)$ with a cluster $I_\ell$ of size $q$ and separation $\Delta$. We construct a local perturbation $(a(t),\alpha(t))$ that preserves the moments of orders $0,\ldots,2q-2$ while satisfying $W_1(G_{a(t)},G_a)\asymp\Delta|t|$ and $\|w(\alpha(t))-w(\alpha)\|_1\asymp|t|$. We then choose $t$ so that the KL divergence between the distributions of $n$ independent documents remains bounded, and apply Le Cam's two-point method to both estimation targets.

\noindent\textbf{Step 1. Construction of local alternatives.}
By Lemma~\ref{lem:minimax-perturbation-paths}, there exist $t_0>0$ and a smooth local path $(a(t),\alpha(t))$, $|t|\le t_0$, with $(a(0),\alpha(0))=(a,\alpha)$, such that $a_j(t)=a_j$ and $\alpha_j(t)=\alpha_j$ for every $j\notin I_\ell$, and $\alpha_0(t)=\alpha_0$. Moreover, for every $k=0,\ldots,2q-2$,
\begin{equation}
\sum_{j=1}^K w_j(\alpha(t))a_j(t)^{\otimes k}
=
\sum_{j=1}^K w_j(\alpha)a_j^{\otimes k}.
\label{eq:minimax-local-moment-constraints}
\end{equation}
The normalized locations in $I_\ell$ remain bounded and uniformly separated, while $\alpha(t)\in\mathcal A$ for all $|t|\le t_0$. In particular, the within-cluster distances remain comparable to $\Delta$, and the between-cluster distances remain bounded below by a positive constant independent of $\Delta$. Hence $(a,\alpha)$ and $(a(t),\alpha(t))$ belong to the same admissible parameter class $\Theta$.

Since \eqref{eq:minimax-local-moment-constraints} preserves the first $2q-2$ moments of the population-weighted topic distribution, Lemma~\ref{lem:minimax-moment-kl} with $r=2q-1$ gives
\[
\mathrm{KL}\left(
p_{a(t),\alpha(t)}^{(m)}
\,\middle\|\,
p_{a,\alpha}^{(m)}
\right)
\le
Ct^2\Delta^{4q-2}L_{m,2q-1}(\alpha_0)e^{Cm\Delta^2}.
\]
By independence of the $n$ documents,
\begin{equation}
\begin{aligned}
\mathrm{KL}\left(
\left(p_{a(t),\alpha(t)}^{(m)}\right)^{\otimes n}
\,\middle\|\,
\left(p_{a,\alpha}^{(m)}\right)^{\otimes n}
\right)\le
Cnt^2\Delta^{4q-2}L_{m,2q-1}(\alpha_0)e^{Cm\Delta^2}.
\end{aligned}
\label{eq:minimax-local-n-document-kl}
\end{equation}
Choose
\begin{equation}
|t|=c_0\min\left\{1,\frac{e^{-Cm\Delta^2}}{\sqrt{nL_{m,2q-1}(\alpha_0)}\,\Delta^{2q-1}}\right\},
\label{eq:minimax-local-perturbation-choice}
\end{equation}
where $c_0>0$ is sufficiently small so that $|t|\le t_0$, and the constant in the exponential is chosen sufficiently large. Substituting this choice into \eqref{eq:minimax-local-n-document-kl} yields
\[
\mathrm{KL}\left(
\left(p_{a(t),\alpha(t)}^{(m)}\right)^{\otimes n}
\,\middle\|\,
\left(p_{a,\alpha}^{(m)}\right)^{\otimes n}
\right)
\le\frac18.
\]
Therefore, Pinsker's inequality implies
\begin{equation}
\operatorname{TV}\left(
\left(p_{a(t),\alpha(t)}^{(m)}\right)^{\otimes n},
\left(p_{a,\alpha}^{(m)}\right)^{\otimes n}
\right)
\le\frac14.
\label{eq:minimax-local-tv-bound}
\end{equation}

\noindent\textbf{Step 2. Lower bound for topic locations.}
By Lemma~\ref{lem:minimax-perturbation-paths}, the locations within $I_\ell$ satisfy $\sum_{j\in I_\ell}\|a_j(t)-a_j\|\ge c\Delta|t|$. Since the perturbed locations preserve their ordering and remain in their corresponding cluster neighborhoods, the optimal Wasserstein matching pairs $a_j(t)$ with $a_j$ for every $j\in[K]$. Consequently,
\begin{equation}
W_1(G_{a(t)},G_a)
=
\frac1K\sum_{j\in I_\ell}\|a_j(t)-a_j\|
\ge c\Delta|t|.
\label{eq:minimax-local-location-separation}
\end{equation}
For any estimator $\widehat a$ based on $n$ independent documents, Le Cam's two-point inequality and \eqref{eq:minimax-local-tv-bound} give
\[
\begin{aligned}
&\max\left\{
\mathbb E_{a,\alpha}W_1(G_{\widehat a},G_a),
\mathbb E_{a(t),\alpha(t)}W_1(G_{\widehat a},G_{a(t)})
\right\}\\
&\qquad\ge
\frac14W_1(G_{a(t)},G_a)
\left[
1-
\operatorname{TV}\left(
\left(p_{a(t),\alpha(t)}^{(m)}\right)^{\otimes n},
\left(p_{a,\alpha}^{(m)}\right)^{\otimes n}
\right)
\right]\\
&\qquad\ge
\frac{3}{16}W_1(G_{a(t)},G_a)
\ge c\Delta|t|.
\end{aligned}
\]
Taking the infimum over all estimators and substituting \eqref{eq:minimax-local-perturbation-choice}, we obtain
\begin{equation}
\mathfrak R_{n,m}(\Theta,W_1)
\ge
c\Delta\min\left\{
1,\frac{e^{-Cm\Delta^2}}{\sqrt{nL_{m,2q-1}(\alpha_0)}\,\Delta^{2q-1}}
\right\},
\end{equation}
which proves \eqref{eq:minimax-local-location-unknown}.

\noindent\textbf{Step 3. Lower bound for Dirichlet mean weights.}
The moment-preserving perturbation in Step 1 also satisfies
\begin{equation}
\|w(\alpha(t))-w(\alpha)\|_1\ge c|t|,
\label{eq:minimax-local-weight-separation}
\end{equation}
by Lemma~\ref{lem:minimax-perturbation-paths}. To account for topic permutations, observe that the finite set of permutations $\tau$ satisfying $w(\alpha^\tau)=w(\alpha)$ leaves the $L_1$-distance in \eqref{eq:minimax-local-weight-separation} unchanged, whereas every other permutation satisfies $\|w(\alpha^\tau)-w(\alpha)\|_1>0$. By continuity, after restricting $t_0$ if necessary, we therefore have
\[
\min_{\tau\in\mathfrak S_K}
\|w(\alpha(t)^\tau)-w(\alpha)\|_1
=
\|w(\alpha(t))-w(\alpha)\|_1
\ge c|t|.
\]
For any estimator $(\widehat a,\widehat\alpha)$, its location-aligned mean-weight loss satisfies
\[
\|w(\widehat\alpha^{\tau^*})-w(\alpha)\|_1
\ge
\min_{\tau\in\mathfrak S_K}
\|w(\widehat\alpha^\tau)-w(\alpha)\|_1.
\]
Since the permutation-invariant $L_1$-distance is a metric on weight vectors modulo permutations, Le Cam's two-point inequality, together with \eqref{eq:minimax-local-tv-bound}, yields
\[
\begin{aligned}
\mathfrak R_{n,m}
\left(\Theta,\|w(\widehat\alpha^{\tau^*})-w(\alpha)\|_1\right)\ge
\frac{3}{16}
\min_{\tau\in\mathfrak S_K}
\|w(\alpha(t)^\tau)-w(\alpha)\|_1\ge c|t|.
\end{aligned}
\]
Substituting \eqref{eq:minimax-local-perturbation-choice}, we conclude that
\begin{equation}
\mathfrak R_{n,m}
\left(\Theta,\|w(\widehat\alpha^{\tau^*})-w(\alpha)\|_1\right)
\ge
c\min\left\{
1,\frac{e^{-Cm\Delta^2}}{\sqrt{nL_{m,2q-1}(\alpha_0)}\,\Delta^{2q-1}}
\right\},
\end{equation}
which proves \eqref{eq:minimax-local-weights-moving}. All constants depend only on the fixed parameter class, perturbation path, and cluster geometry, and are independent of $n$, $m$, and $\Delta$. This completes the proof.
\end{proof}

\section{Identifiability of Gaussian Admixture Model}\label{app:identifiability}
\begin{proof}[Proof of Theorem~\ref{thm:alpha_identifiability}]
We first identify the topic locations and their mean weights from the marginal distribution of a single observation, and then recover the Dirichlet concentration parameter from the joint distribution of two observations.

\noindent\textbf{Case 1.} Consider $m=1$. 
The one-observation marginal is the Gaussian mixture
\[
p_{a^*,\alpha^*}^{(1)}(x)
=
\sum_{j=1}^K
w_j(\alpha^*)\phi_d(x-a_j^*).
\]
Since
$p_{a^*,\alpha^*}^{(1)}
=p_{\widehat a,\widehat\alpha}^{(1)}$, their moment-generating functions coincide, yielding
\[
\sum_{j=1}^K
w_j(\alpha^*)e^{\langle t,a_j^*\rangle}
=
\sum_{j=1}^K
w_j(\widehat\alpha)e^{\langle t,\widehat a_j\rangle}, \forall \, t\in\mathbb R^d.
\]
Collecting terms corresponding to identical topic locations, we obtain distinct points $z_1,\ldots,z_N\in\mathbb R^d$ and coefficients
$c_1,\ldots,c_N\in\mathbb R$ satisfying $\sum_{i=1}^N c_i e^{\langle t,z_i\rangle}=0,
\forall \, t\in\mathbb R^d.$ 
Choose $v\in\mathbb R^d$ such that
$\langle v,z_1\rangle,\ldots,\langle v,z_N\rangle$
are pairwise distinct. Since the functions $e^z$ are independent with respect to different $z$, we deduce that $c_i=0$ for every $i\in[N]$. Consequently, we deduce that 
\[
\sum_{j=1}^K
w_j(\alpha^*)\delta_{a_j^*}
=
\sum_{j=1}^K
w_j(\widehat\alpha)\delta_{\widehat a_j}.
\]
Since the true topic locations are pairwise distinct,
both configurations contain $K$ topic slots, and
all mean weights are positive, there exists
$\tau\in\mathfrak S_K$ such that
\[
\widehat a_{\tau(j)}=a_j^*,
\qquad
w_{\tau(j)}(\widehat\alpha)
=w_j(\alpha^*),
\qquad \forall \, j\in[K].
\]
However, $w_j(c\alpha^*)=w_j(\alpha^*)$ for every
$c>0$, so the one-observation marginal does not
identify $\alpha_0^*$.

\noindent\textbf{Case 2.} 
Suppose $m\ge2$. Equality of the document distributions implies equality of their two-observation marginals. Consider two observations $(X_1,X_2)\sim p_{a^*,\alpha^*}^{(m)}$, generated conditionally independently given $\Pi\sim\operatorname{Dir}(\alpha^*)$. Let $A^*:=[a_1^*,\ldots,a_K^*]\in\mathbb R^{d\times K}$. Since $\mathbb E[X_h\mid\Pi]=A^*\Pi$ and $\operatorname{Cov}(X_h\mid\Pi)=I_d+\sum_{j=1}^K\Pi_j(a_j^*-A^*\Pi)(a_j^*-A^*\Pi)^\top$ for $h=1,2$, the law of total covariance yields
\[
\begin{aligned}
\operatorname{Cov}(X_h)
&=\mathbb E[\operatorname{Cov}(X_h\mid\Pi)]
+\operatorname{Cov}(\mathbb E[X_h\mid\Pi])\\
&=I_d+A^*\left\{
\operatorname{diag}(w(\alpha^*))
-\mathbb E[\Pi\Pi^\top]
+\operatorname{Cov}(\Pi)
\right\}(A^*)^\top\\
&=I_d+A^*\left\{
\operatorname{diag}(w(\alpha^*))
-w(\alpha^*)w(\alpha^*)^\top
\right\}(A^*)^\top\\
&=I_d+\mathcal V_{a^*,\alpha^*}, \forall \, h =1,2,
\end{aligned}
\]
where the third equality follows from
$\mathbb E[\Pi\Pi^\top]
=\operatorname{Cov}(\Pi)+w(\alpha^*)w(\alpha^*)^\top$. Furthermore, the conditional independence of $X_1$ and $X_2$ given $\Pi$ implies $\operatorname{Cov}(X_1,X_2\mid\Pi)=0$. Hence,
\[
\begin{aligned}
\operatorname{Cov}(X_1,X_2)
&=\mathbb E[\operatorname{Cov}(X_1,X_2\mid\Pi)]
+\operatorname{Cov}(\mathbb E[X_1\mid\Pi],
                    \mathbb E[X_2\mid\Pi])\\
&=A^*\operatorname{Cov}(\Pi)(A^*)^\top\\
&=\lambda(\alpha^*)A^*
\left\{
\operatorname{diag}(w(\alpha^*))
-w(\alpha^*)w(\alpha^*)^\top
\right\}(A^*)^\top\\
&=\lambda(\alpha^*)\mathcal V_{a^*,\alpha^*},
\end{aligned}
\]
where the third equality uses the covariance formula for
$\Pi\sim\operatorname{Dir}(\alpha^*)$.
Taking traces and using
$V_{a^*,\alpha^*}
=\operatorname{tr}(\mathcal V_{a^*,\alpha^*})$,
we obtain
\begin{equation}\label{eq:cross-variance}
\operatorname{tr}\{\operatorname{Cov}(X_h)\}-d
=V_{a^*,\alpha^*}, \forall \, h=1,2,
\qquad
\operatorname{tr}\{\operatorname{Cov}(X_1,X_2)\}
=\lambda(\alpha^*)V_{a^*,\alpha^*}.
\end{equation}
Moreover, since $K\ge2$, the true topics are
pairwise distinct, and $w_j(\alpha^*)>0$, we deduce that 
\[
V_{a^*,\alpha^*}
=
\sum_{1\le j<k\le K}
w_j(\alpha^*)w_k(\alpha^*)
\|a_j^*-a_k^*\|^2>0.
\]
Therefore, we have 
\[
\alpha_0^*+1 = \dfrac{1}{\lambda(\alpha^*)}
=
\frac{
\operatorname{tr}\{\operatorname{Cov}(X_1)\}-d
}{
\operatorname{tr}\{\operatorname{Cov}(X_1,X_2)\}
}.
\]
Applying the same identity to the fitted model,
whose distribution coincides
with that of the true model, yields
$\widehat\alpha_0=\alpha_0^*$.
Together with the matching obtained in Step 1,
this implies
\[
\widehat\alpha_{\tau(j)}
=
\widehat\alpha_0w_{\tau(j)}(\widehat\alpha)
=
\alpha_0^*w_j(\alpha^*)
=
\alpha_j^*,
\qquad \forall\, j\in[K].
\]
Hence $(a^*,\alpha^*)$ is identifiable up to
a simultaneous permutation for every $m\ge2$.
\end{proof}

\section{Finite-Sample Density Estimation}\label{app:density}

We prove Proposition~\ref{prop:density}. Appendix~\ref{app:upper-cover} constructs finitely many upper functions that dominate the document densities in $\Theta_K(R,\mathcal{A})$ and whose integrals are close to one. Appendix~\ref{app:hellinger-tail} converts this construction into a Hellinger tail bound through a likelihood-ratio comparison. Appendix~\ref{app:proof-prop1} establishes the existence of a measurable MLE and completes the proof of Proposition~\ref{prop:density}. 
\subsection{Upper Likelihood Cover}\label{app:upper-cover}

Let $L_\alpha := \psi_1(\underline{\alpha})$, where $\psi_1$ denotes the trigamma function, and define the discretization scales
\begin{equation}\label{eq:scales}
  h_a := \frac{1}{64(\sqrt{d}+1)\,mn^2},\qquad h_\alpha := \frac{1}{64K(K-1)\,\overline{\alpha}\,L_\alpha\,n^2}.
\end{equation}
Since $B_d(R)$ is compact, we can construct a Euclidean $(h_a)$-cover $\mathcal{T}_{n,m}\subset B_d(R)$ of $B_d(R)$. For the Dirichlet parameters, we use the one-sided grid
\[
  \mathcal{U}_n := \big\{\underline{\alpha}+kh_\alpha : k=0,1,2,\ldots\big\}\cap[\underline{\alpha},\overline{\alpha}).
\]
We denote $\Gamma_{n,m} := \mathcal{T}_{n,m}^K\times\mathcal{U}_n^K\subset\Theta_K(R,\mathcal{A})$ and $N_{n,m} := |\Gamma_{n,m}|$. It can be validated that
\[
  |\mathcal{T}_{n,m}|\leq\Big(1+\frac{2R}{h_a}\Big)^d=\big(1+128R(\sqrt{d}+1)mn^2\big)^d,\qquad
  |\mathcal{U}_n|\leq1+\frac{\overline{\alpha}-\underline{\alpha}}{h_\alpha}=1+64K(K-1)\overline{\alpha}(\overline{\alpha}-\underline{\alpha})L_\alpha n^2 .
\]
Consequently, the cardinality $N_{n,m}$ is bounded by
\begin{equation}\label{eq:card}
  N_{n,m}\leq\big(1+128R(\sqrt{d}+1)mn^2\big)^{Kd}\Big(1+64K(K-1)\overline{\alpha}(\overline{\alpha}-\underline{\alpha})L_\alpha n^2\Big)^K .
\end{equation}
Next, we establish the approximation property of $\Gamma_{n,m}$. For any $\theta=(a,\alpha)\in\Theta_K(R,\mathcal{A})$, there exists $\theta^0=(a^0,\alpha^0)\in\Gamma_{n,m}$ such that
\begin{equation}\label{eq:approx}
  \max_{j\in[K]}\|a_j-a^0_j\|\leq h_a,\qquad \alpha^0_j\leq\alpha_j\leq\alpha^0_j+h_\alpha,\forall \, j\in[K].
\end{equation}
In contrast to a two-sided cover, which only constrains the absolute approximation error, our one-sided cover additionally requires each Dirichlet coordinate to be no smaller than its corresponding grid point. This coordinatewise ordering enables the construction of pointwise upper bounds for the document densities.

For each $\gamma=(a^0,\alpha^0)\in\Gamma_{n,m}$, we define the upper function
\begin{equation}\label{eq:upper}
  \overline{p}^{(m)}_{\gamma}(x_{1:m}) := e^{K(K-1)\overline{\alpha}L_\alpha h_\alpha}\int_{\mathbb{S}_K}\prod_{r=1}^{m}\Big(\sum_{j=1}^{K}\pi_j\phi_d(x_r-a^0_j)\,e^{h_a\|x_r-a^0_j\|}\Big)\,\mathrm{Dir}_{\alpha^0}(\dd\pi).
\end{equation}

\begin{lemma}[Upper likelihood cover]\label{lem:upper-cover}
For every $\gamma=(a^0,\alpha^0)\in\Gamma_{n,m}$ and every $\theta=(a,\alpha)\in\Theta_K(R,\mathcal{A})$ satisfying~\eqref{eq:approx}, we have
\begin{equation}\label{eq:domination}
  p^{(m)}_{\theta}(x_{1:m})\leq\overline{p}^{(m)}_{\gamma}(x_{1:m}),\forall \, x_{1:m}\in(\mathbb{R}^d)^m .
\end{equation}
Moreover, every $\gamma\in\Gamma_{n,m}$ satisfies
\begin{equation}\label{eq:upper-integral}
  1\leq\int_{(\mathbb{R}^d)^m}\overline{p}^{(m)}_{\gamma}(x_{1:m})\dd x_{1:m}\leq1+\frac{1}{16n^2},
\end{equation}
and there exists a constant $C_1>0$, depending only on $K$, $R$, $\underline{\alpha}$ and $\overline{\alpha}$, such that
\begin{equation}\label{eq:logN}
  \log N_{n,m}\leq C_1\big[Kd\log(2+nmd)+K\log(2+n)\big].
\end{equation}
\end{lemma}

\begin{proof}
We divide the proof into four steps.

\noindent\textbf{Step 1: Gaussian domination.} Let $\|a_j-a^0_j\|\leq h_a$. For every $x\in\mathbb{R}^d$, the Gaussian likelihood ratio and the Cauchy--Schwarz inequality give
\begin{equation}\label{eq:gauss-env}
  \phi_d(x-a_j)=\phi_d(x-a^0_j)\exp\Big(\big\langle x-a^0_j,\,a_j-a^0_j\big\rangle-\tfrac12\|a_j-a^0_j\|^2\Big)\leq\phi_d(x-a^0_j)\,e^{h_a\|x-a^0_j\|}.
\end{equation}

\noindent\textbf{Step 2: Dirichlet domination.} Recall that the Dirichlet density is given by 
$$\mathrm{Dir}_\alpha(\pi)=e^{-B(\alpha)}\prod_{j=1}^K\pi_j^{\alpha_j-1},$$
where $B(\alpha)=\sum_{j=1}^K\log\Gamma(\alpha_j)-\log\Gamma(\alpha_0)$ is the Dirichlet log-partition function. Let $\alpha,\alpha^0\in\mathcal{A}$ satisfy the second condition in~\eqref{eq:approx}. For every $\pi\in\mathbb{S}_K$ with positive coordinates,
\[
  \Dir_\alpha(\pi)=e^{B(\alpha^0)-B(\alpha)}\prod_{j=1}^K\pi_j^{\alpha_j-\alpha^0_j}\,\Dir_{\alpha^0}(\pi)\leq e^{B(\alpha^0)-B(\alpha)}\,\Dir_{\alpha^0}(\pi),
\]
since $\pi_j\leq1$ and $\alpha_j-\alpha^0_j\geq0$. The gradient of $B$ has coordinates $\partial B(\beta)/\partial\beta_j=\psi(\beta_j)-\psi(\beta_0)$, where $\psi$ denotes the digamma function and $\beta_0:=\sum_{j=1}^K\beta_j$. By the mean value theorem, there exists $\beta$ on the segment between $\alpha^0$ and $\alpha$, hence $\beta\in\mathcal{A}$, such that
\[
  B(\alpha^0)-B(\alpha)=\sum_{j=1}^K\big(\psi(\beta_0)-\psi(\beta_j)\big)\big(\alpha_j-\alpha^0_j\big).
\]
Since $\psi$ is increasing and concave on $(0,\infty)$ with derivative $\psi_1$, which is positive and decreasing,
\[
  0\leq\psi(\beta_0)-\psi(\beta_j)\leq\psi_1(\beta_j)\,(\beta_0-\beta_j)\leq(K-1)\,\overline{\alpha}\,L_\alpha,\forall\,  j\in[K].
\]
Combining these bounds with $0\leq\alpha_j-\alpha^0_j\leq h_\alpha$, we obtain $B(\alpha^0)-B(\alpha)\leq K(K-1)\overline{\alpha}L_\alpha h_\alpha$, and therefore
\begin{equation}\label{eq:dir-env}
  \Dir_\alpha(\pi)\leq e^{K(K-1)\overline{\alpha}L_\alpha h_\alpha}\,\Dir_{\alpha^0}(\pi).
\end{equation}

\noindent\textbf{Step 3: Domination and integral bounds.} Multiplying~\eqref{eq:gauss-env} by $\pi_j$, summing over $j\in[K]$, taking the product over $r\in[m]$, and integrating against~\eqref{eq:dir-env}, we obtain~\eqref{eq:domination}. Since $\mathcal{T}_{n,m}\subset B_d(R)$ and $\mathcal{U}_n\subset[\underline{\alpha},\overline{\alpha}]$, we have $\gamma\in\Theta_K(R,\mathcal{A})$, and $\theta=\gamma$ satisfies~\eqref{eq:approx}. Hence~\eqref{eq:domination} gives $\int\overline{p}^{(m)}_{\gamma}\geq\int p^{(m)}_{\gamma}=1$. For the upper bound, Tonelli's theorem and $\sum_{j=1}^K\pi_j=1$ give
\[
  \int_{(\mathbb{R}^d)^m}\overline{p}^{(m)}_{\gamma}(x_{1:m})\dd x_{1:m}
  =e^{K(K-1)\overline{\alpha}L_\alpha h_\alpha}\Big(\int_{\mathbb{R}^d}\phi_d(x)\,e^{h_a\|x\|}\dd x\Big)^m .
\]
Using $\|x\|\leq\sqrt{d}/2+\|x\|^2/(2\sqrt{d})$ and the chi-square moment generating function, which applies since $h_a/\sqrt{d}\leq1/2$,
\[
  \int_{\mathbb{R}^d}\phi_d(x)\,e^{h_a\|x\|}\dd x\leq e^{h_a\sqrt{d}/2}\Big(1-\frac{h_a}{\sqrt{d}}\Big)^{-d/2}\leq\exp\Big(h_a\sqrt{d}+\frac{h_a^2}{2}\Big),
\]
where the last inequality uses $-\log(1-h_a/\sqrt{d})\leq h_a/\sqrt{d}+h_a^2/d$. Since $h_a\leq1$, the choice~\eqref{eq:scales} gives us 
\[
  \int_{(\mathbb{R}^d)^m}\overline{p}^{(m)}_{\gamma}(x_{1:m})\dd x_{1:m}\leq\exp\Big(K(K-1)\overline{\alpha}L_\alpha h_\alpha+mh_a(\sqrt{d}+1)\Big)=e^{1/(32n^2)}\leq1+\frac{1}{16n^2},
\]
where we used $e^x\leq1+2x$ for $x\in[0,1]$. This proves~\eqref{eq:upper-integral}.

\noindent\textbf{Step 4: Cardinality.} Since $\sqrt{d}+1\leq2d$ and $dmn^2\leq(2+nmd)^2$, we have
\begin{align*}
  1+128R(\sqrt{d}+1)mn^2&\leq(1+256R)(2+nmd)^2,\\
  1+64K(K-1)\overline{\alpha}(\overline{\alpha}-\underline{\alpha})L_\alpha n^2&\leq\Big(1+64K(K-1)\overline{\alpha}(\overline{\alpha}-\underline{\alpha})L_\alpha\Big)(2+n)^2 .
\end{align*}
Taking logarithms in~\eqref{eq:card} and using $\log(2+nmd)\geq\log2$ and $\log(2+n)\geq\log2$, we obtain~\eqref{eq:logN} with
\[
  C_1:=2+\frac{1}{\log2}\max\Big\{\log(1+256R),\ \log\Big(1+64K(K-1)\overline{\alpha}(\overline{\alpha}-\underline{\alpha})L_\alpha\Big)\Big\}.
\]
This completes the proof.
\end{proof}

\begin{remark}[Discretization scales]
The scales in~\eqref{eq:scales} satisfy $h_a\asymp(mn^2)^{-1}$ and $h_\alpha\asymp n^{-2}$. The location scale carries the factor $m^{-1}$ because the integral of the Gaussian envelope in~\eqref{eq:gauss-env} enters $\overline{p}^{(m)}_{\gamma}$ through its $m$-th power, whereas the Dirichlet envelope~\eqref{eq:dir-env} enters only once per document. Thus, topic-location errors are amplified by the document length while Dirichlet parameter errors are not, and the document length contributes to $\log N_{n,m}$ only logarithmically.
\end{remark}

\subsection{Hellinger Tail Bound}\label{app:hellinger-tail}

\begin{lemma}[Hellinger tail bound]\label{lem:hellinger-tail}
Let $(\widehat{a},\widehat{\alpha})$ be a data-dependent fitted parameter that is a measurable function of $X^{(1)},\ldots,X^{(n)}$ and takes values in $\Theta_K(R,\mathcal{A})$. Then, for every $t\in[n^{-1/2},1]$,
\begin{equation}\label{eq:tail}
  \mathbb{P}_{\theta^*}\bigg\{h\big(p^{(m)}_{\widehat{a},\widehat{\alpha}},p^{(m)}_{\theta^*}\big)>t,\ \sum_{i=1}^{n}\log p^{(m)}_{\widehat{a},\widehat{\alpha}}\big(X^{(i)}\big)\geq\sum_{i=1}^{n}\log p^{(m)}_{\theta^*}\big(X^{(i)}\big)-\frac{nt^2}{2}\bigg\}\leq N_{n,m}\,e^{-nt^2/2}.
\end{equation}
In particular, the MLE~\eqref{eq:mle} satisfies $\mathbb{P}_{\theta^*}\big\{h\big(p^{(m)}_{\widehat{\theta}_{n,m}},p^{(m)}_{\theta^*}\big)>t\big\}\leq N_{n,m}\,e^{-nt^2/2}$.
\end{lemma}

\begin{proof}
The event in~\eqref{eq:tail} is measurable by the continuity established in Step~1 of Appendix~\ref{app:proof-prop1}. Fix $t\in[n^{-1/2},1]$. We call $\gamma= (a^0, \alpha^0) \in\Gamma_{n,m}$ \emph{active} if there exists $\theta\in\Theta_K(R,\mathcal{A})$ satisfying~\eqref{eq:approx} such that $h(p^{(m)}_{\theta},p^{(m)}_{\theta^*})>t$. The set of active elements depends only on $\theta^*$ and $t$, not on the documents. We establish~\eqref{eq:tail} through three steps.

\noindent\textbf{Step 1: Hellinger affinity of active upper functions.} By~\eqref{eq:domination}, we have $\big(\sqrt{\overline{p}^{(m)}_{\gamma}}-\sqrt{p^{(m)}_{\theta}}\big)^2\leq\overline{p}^{(m)}_{\gamma}-p^{(m)}_{\theta}$. Together with the Cauchy--Schwarz inequality and~\eqref{eq:upper-integral}, this gives
\begin{align}
  \int\sqrt{\overline{p}^{(m)}_{\gamma}\,p^{(m)}_{\theta^*}}
  &=\int\sqrt{p^{(m)}_{\theta}\,p^{(m)}_{\theta^*}}+\int\Big(\sqrt{\overline{p}^{(m)}_{\gamma}}-\sqrt{p^{(m)}_{\theta}}\Big)\sqrt{p^{(m)}_{\theta^*}}\nonumber\\
  &\leq1-h^2\big(p^{(m)}_{\theta},p^{(m)}_{\theta^*}\big)+\Big(\int\overline{p}^{(m)}_{\gamma}-1\Big)^{1/2}
  \leq1-t^2+\frac{1}{4n}\leq1-\frac{3t^2}{4},\label{eq:affinity}
\end{align}
where the last inequality uses $t^2\geq1/n$.

\noindent\textbf{Step 2: Likelihood comparison.} On the event in~\eqref{eq:tail}, the approximation property~\eqref{eq:approx} applied to $(\widehat{a},\widehat{\alpha})$ provides some $\gamma\in\Gamma_{n,m}$ such that $(\widehat{a},\widehat{\alpha})$ satisfies~\eqref{eq:approx}. This $\gamma$ is active, with $\theta=(\widehat{a},\widehat{\alpha})$. By~\eqref{eq:domination} and the likelihood condition in~\eqref{eq:tail},
\[
  \prod_{i=1}^{n}\frac{\overline{p}^{(m)}_{\gamma}(X^{(i)})}{p^{(m)}_{\theta^*}(X^{(i)})}\geq\prod_{i=1}^{n}\frac{p^{(m)}_{\widehat{a},\widehat{\alpha}}(X^{(i)})}{p^{(m)}_{\theta^*}(X^{(i)})}\geq e^{-nt^2/2}.
\]
The denominators are strictly positive, since every Gaussian admixture density is positive everywhere. Consequently, the event in~\eqref{eq:tail} is contained in the union, over active $\gamma\in\Gamma_{n,m}$, of the events
\[
  \bigg\{\prod_{i=1}^{n}\bigg(\frac{\overline{p}^{(m)}_{\gamma}(X^{(i)})}{p^{(m)}_{\theta^*}(X^{(i)})}\bigg)^{1/2}\geq e^{-nt^2/4}\bigg\}.
\]

\noindent\textbf{Step 3: Markov inequality and union bound.} For each fixed active $\gamma$, independence of the documents, Markov's inequality and~\eqref{eq:affinity} give
\[
  \mathbb{P}_{\theta^*}\bigg\{\prod_{i=1}^{n}\bigg(\frac{\overline{p}^{(m)}_{\gamma}(X^{(i)})}{p^{(m)}_{\theta^*}(X^{(i)})}\bigg)^{1/2}\geq e^{-nt^2/4}\bigg\}
  \leq e^{nt^2/4}\Big(\int\sqrt{\overline{p}^{(m)}_{\gamma}\,p^{(m)}_{\theta^*}}\Big)^n
  \leq e^{nt^2/4}\Big(1-\frac{3t^2}{4}\Big)^n\leq e^{-nt^2/2}.
\]
Applying the union bound over at most $N_{n,m}$ active elements proves~\eqref{eq:tail}. 

Finally, since $\theta^*\in\Theta_K(R,\mathcal{A})$, the MLE~\eqref{eq:mle} satisfies $\sum_{i=1}^n\log p^{(m)}_{\widehat{\theta}_{n,m}}(X^{(i)})\geq\sum_{i=1}^n\log p^{(m)}_{\theta^*}(X^{(i)})$ for every sample, so the likelihood condition in~\eqref{eq:tail} always holds. This completes the proof.
\end{proof}

\subsection{Proof of Proposition~\ref{prop:density}}\label{app:proof-prop1}

\begin{proof}
We again recall $\theta^*=(a^*,\alpha^*)$ denote the true parameter. We establish the desired bound~\eqref{eq:density-rate} through three steps.

\textbf{Step 1: Existence and measurability of the MLE.} For $\pi\in\mathbb{S}_K$ with positive coordinates, the integrand $\prod_{r=1}^m\big(\sum_{j=1}^K\pi_j\phi_d(x_r-a_j)\big)\Dir_\alpha(\pi)$ in~\eqref{eq:document_density} is jointly continuous in $(a,\alpha,x_{1:m})$. Since $\pi_j^{\alpha_j-1}\leq\pi_j^{\underline{\alpha}-1}$ for $\alpha_j\geq\underline{\alpha}$, it is bounded by $\phi_d(0)^m\max_{\alpha\in\mathcal{A}}e^{-B(\alpha)}\prod_{j=1}^K\pi_j^{\underline{\alpha}-1}$, which is integrable over $\mathbb{S}_K$ because $\underline{\alpha}>0$. By dominated convergence, $(\theta,x_{1:m})\mapsto p^{(m)}_{\theta}(x_{1:m})$ is continuous on $\Theta_K(R,\mathcal{A})\times(\mathbb{R}^d)^m$, and it is strictly positive. Hence, for every sample, $\theta\mapsto\sum_{i=1}^n\log p^{(m)}_{\theta}(X^{(i)})$ is continuous on the nonempty compact set $\Theta_K(R,\mathcal{A})$ and attains its maximum. Since this map is also jointly measurable, the measurable maximum theorem \citep[Theorem~18.19]{aliprantis2006infinite} provides a measurable selection of the maximizer. Since $h^2(p,q)\leq\frac12\|p-q\|_1$, the map $\theta\mapsto h(p^{(m)}_{\theta},p^{(m)}_{\theta^*})$ is continuous, so all events considered below are measurable.

\noindent \textbf{Step 2: Hellinger error.} Define
\[
  t_{n,m}(\eta):=\sqrt{\frac{2\log N_{n,m}+2\log(2/\eta)}{n}}.
\]
Since $t_{n,m}(\eta)^2\geq2\log2/n>1/n$, we have $t_{n,m}(\eta)\geq n^{-1/2}$. If $t_{n,m}(\eta)\geq1$, the event in~\eqref{eq:hellinger-event} below is empty because $h\leq1$. Otherwise, Lemma~\ref{lem:hellinger-tail} with $t=t_{n,m}(\eta)$ gives
\begin{equation}\label{eq:hellinger-event}
  \mathbb{P}_{\theta^*}\Big\{h\big(p^{(m)}_{\widehat{\theta}_{n,m}},p^{(m)}_{\theta^*}\big)>t_{n,m}(\eta)\Big\}\leq N_{n,m}\exp\big(-\log N_{n,m}-\log(2/\eta)\big)=\frac{\eta}{2}.
\end{equation}

\noindent\textbf{Step 3: From Hellinger distance to $d_m$.} Since $\|p-q\|_1 \le 2\sqrt{2}h(p,q)$, on the complement of the event in~\eqref{eq:hellinger-event}, which has probability at least $1-\eta/2$, we have
\[
  d_m\big(\theta^*,\widehat{\theta}_{n,m}\big)\leq2\sqrt{2}\,t_{n,m}(\eta)=4\sqrt{\frac{\log N_{n,m}+\log(2/\eta)}{n}} .
\]
By the cardinality bound~\eqref{eq:logN}, with probability at least $1-\eta$,
\[
  d_m\big(\theta^*,\widehat{\theta}_{n,m}\big)\leq4\sqrt{\frac{C_1\big[Kd\log(2+nmd)+K\log(2+n)\big]+\log(2/\eta)}{n}}\leq\varepsilon_{n,m,d}(\eta),
\]
with $C:=4\max\{1,\sqrt{C_1}\}$, which depends only on $K$, $R$, $\underline{\alpha}$ and $\overline{\alpha}$. This completes the proof.
\end{proof}

\section{Additional Details on the Empirical Analysis}
\label{app:experiments}

In this appendix, we provide the details of the numerical experiments in Section~\ref{sec:numerical_experiments}. Appendix~\ref{app:experimental_setup} describes the data generation process and experimental settings and Appendix~\ref{app:exp_mle} details the estimation procedures and evaluation metrics. 

\subsection{Data Generation and Settings}
\label{app:experimental_setup}

\noindent\textbf{Synthetic data.}
We generate $n$ independent documents from model~\eqref{eq:gaussian_admixture_model} with $d=2$ and $K=4$: for each document $i$, $\Pi_i\sim\operatorname{Dir}(\alpha^*)$, $Z_{ir}\mid\Pi_i\sim\operatorname{Cat}(\Pi_i)$, and $X_{ir}\mid Z_{ir}=j\sim\mathcal N_2(a_j^*,I_2)$ for $r\in[m]$. We use $\alpha^*=(0.6,0.8,1.0,1.2)$ when varying $n$ or $m$, and $\alpha^*=(0.75,0.75,0.75,0.75)$ when varying $\Delta$.

\noindent\textbf{Topic geometries.}
We consider two geometries with minimum separation $\Delta$. In the \emph{Arbitrary Regime}, the topics are the vertices of a square with side $\Delta$, $a_j^*=\tfrac{\Delta}{2}(\pm1,\pm1)$, so that the exponents are governed by $q=K=4$. In the \emph{Multi-Cluster Regime}, the topics form two pairs $I_1=\{1,2\}$ and $I_2=\{3,4\}$, so that $q=2$, oriented along different coordinate axes:
\[
a_{1,2}^*=(-c\mp\Delta/2,\,0),\qquad
a_{3,4}^*=(c,\,\mp\Delta/2),\qquad
c=5+\Delta/2.
\]
The same geometry is used in all experiments in the Multi-Cluster Regime. All settings are listed in Table~\ref{tab:numerical_parameters}.

\begin{table}[t]
    \centering
    \caption{Experimental settings ($d=2$, $K=4$). The grids in $n$ and $\Delta$ are logarithmically spaced. The grid in $m$ is $\{4,6,8,12,16,24,32,48,64,96\}$.}
    \label{tab:numerical_parameters}
    \renewcommand{\arraystretch}{1.25}
    \begin{tabular}{llll}
        \toprule
        Varied quantity & Regime & True locations $a^*$ & Fixed quantities \\
        \midrule
        \multirow{2}{*}{$n\in[10^3,10^5]$ (10 values)}
            & Arbitrary & $(\pm1,\pm1)$
            & \multirow{2}{*}{$m=16$, $\Delta=2$} \\
            & Multi-Cluster & $(-7,0),\,(-5,0),\,(6,\mp1)$ & \\
        \midrule
        \multirow{2}{*}{$m\in\{4,\ldots,96\}$ (10 values)}
            & Arbitrary & $(\pm1.5,\pm1.5)$
            & \multirow{2}{*}{$n=10^4$, $\Delta=3$} \\
            & Multi-Cluster & $(-8,0),\,(-5,0),\,(6.5,\mp1.5)$ & \\
        \midrule
        $\Delta\in[0.13,0.26]$ (7 values)
            & Multi-Cluster
            & $(-c\mp\Delta/2,\,0),\,(c,\mp\Delta/2)$
            & $m=16$, $n=2\cdot 10^7$ \\
        \bottomrule
    \end{tabular}
\end{table}

\subsection{Maximum Likelihood Estimation and Evaluation}
\label{app:exp_mle}

We jointly estimate the topic locations $a$ and the Dirichlet parameter $\alpha$, by maximum likelihood. 

\noindent\textbf{Multi-Cluster Regime.}
Let $\bar a_\ell^{(0)}$ denote the center of the initial locations of the topics in $I_\ell$, define the cluster labels $\widehat Y_{ir}=\argmin_{\ell\in\{1,2\}}\|X_{ir}-\bar a_\ell^{(0)}\|$, and let $S_{i\ell}=\{r:\widehat Y_{ir}=\ell\}$ and $M_{i\ell}=|S_{i\ell}|$. Since every topic lies at distance at least $5$ from the line separating the two pairs, a label differs from the cluster of the generating topic with probability of order $10^{-6}$ per observation. By Dirichlet aggregation and neutrality, the cluster proportions $(P_1,P_2)\sim\operatorname{Dir}(A_1,A_2)$, with $A_\ell=\sum_{j\in I_\ell}\alpha_j$, are independent of the within-cluster Beta proportions. Treating $\widehat Y_{ir}$ as the true cluster labels yields the approximate document likelihood
\[
\widetilde p_i(a,\alpha)
=
\frac{\mathrm{Beta}(A_1+M_{i1},A_2+M_{i2})}
{\mathrm{Beta}(A_1,A_2)}
\prod_{\ell=1}^{2}
\mathcal L_\ell(X_{i,S_{i\ell}}),
\]
where $\mathcal L_\ell$ is the two-topic Beta-admixture likelihood of the observations assigned to cluster $\ell$. Each $\mathcal L_\ell$ is evaluated exactly by a P\'olya-urn recursion over the number of observations attributed to the first topic of the pair, and its gradient is obtained from the corresponding forward-backward recursion, which gives the posterior topic probabilities of every observation. The resulting log-likelihood is maximized by L-BFGS-B~\citep{byrd1995limited}, with at most $5000$ iterations, gradient tolerance $10^{-10}$, and box constraints $a_{jk}\in[-30,30]$ and $\alpha_j\in[0.01,200]$.

\noindent\textbf{Arbitrary Regime.}
Since the four topics overlap, the likelihood does not factorize, and its exact evaluation requires $\mathcal O(m^K)$ operations per document. We therefore employ stochastic approximation EM (SAEM)~\citep{delyon1999convergence} with a collapsed Gibbs sampler, in which the latent proportions are integrated out,
\[
\mathbb P(Z_{ir}=j\mid Z_{i,-r},X_{ir})
\propto
(\alpha_j+N_{ij,-r})\,\phi_2(X_{ir}-a_j),
\]
where $\phi_2$ is the standard Gaussian density on $\mathbb R^2$, $Z_{i,-r}:=(Z_{is})_{s\in[m]\setminus{r}}$ denotes the topic assignments excluding observation $r$ in document $i$, and $N_{ij,-r}:=\sum_{s\ne r}\mathbf 1\{Z_{is}=j\}$ is the corresponding number of assignments to topic $j$. The sufficient statistics are updated via stochastic approximation over $1000$ iterations, using a step size of $\gamma_t=1$ for the first $200$ burn-in iterations and $\gamma_t=1/(t-200)$ thereafter. The M-step updates the topic locations by weighted sample means and the Dirichlet parameters by the fixed-point iteration of~\citet{Minka2012}. 

\noindent\textbf{Initialization.}
All optimization procedures are initialized at $a_j^{(0)}=a_j^*+\varepsilon_j$ and $\log\alpha_j^{(0)}=\log\alpha_j^*+\varepsilon_j'$, where the coordinates of $\varepsilon_j\in\mathbb R^2$ and the scalar perturbations $\varepsilon_j'$ are independently sampled from $\mathcal N(0,n^{-0.083})$. These initializations are designed to ensure the statistical convergence behavior characterized by our theoretical results, rather than the performance of global optimization under arbitrary initializations.

\noindent\textbf{Evaluation metrics.}
We evaluate topic-location recovery by  $$W_1(G_{\widehat a_n},G_{a^*})
=
\frac1K\min_{\tau\in\mathfrak S_K}\sum_{j=1}^K
\|\widehat a_{\tau(j)}-a_j^*\|,$$
computed by enumerating the $K!=24$ assignments, and Dirichlet parameter recovery by $\|\widehat\alpha_n^{\tau^*}-\alpha^*\|_1$ under the optimal assignment $\tau^*$. Each configuration is evaluated over $20$ independent runs. We report the mean estimation errors, with error bars representing the standard error of the mean. The dashed lines are power-law fits $y=ax^b$ of the mean errors, obtained by least-squares regression. 

\noindent\textbf{Benchmark for the Dirichlet parameters.}
In the experiments on the change of document length, we also compute the Dirichlet maximum likelihood estimator from the latent proportions $\Pi_1,\ldots,\Pi_n$ of the same documents,
\[
\widehat\alpha_n^{\Pi_{1:n}}
=
\argmax_{\alpha\in(0,\infty)^K}\sum_{i=1}^n\log\operatorname{Dir}_\alpha(\Pi_i)
=
\argmax_{\alpha\in(0,\infty)^K}\Big\{n\log\Gamma(\alpha_0)-n\sum_{j=1}^K\log\Gamma(\alpha_j)+\sum_{j=1}^K(\alpha_j-1)\sum_{i=1}^n\log\Pi_{ij}\Big\},
\]
computed by the fixed-point iteration of \citet{Minka2012}. This estimator observes the latent proportions directly, so it does not depend on $m$ and requires no matching of topics. It corresponds to the limit $m\to\infty$, in which the observations of each document reveal its proportions, and its error reflects the Fisher information $\mathcal I_D(\alpha^*)$ of one directly observed Dirichlet vector, which bounds the efficient information for $\alpha^*$ in Theorem~\ref{thm:alpha_two_information_scales}. In Figures~\ref{fig:numerical_arbitrary}(d) and~\ref{fig:numerical_multicluster}(e), the dotted line labeled ``Dirichlet MLE from $\Pi_{1:n}$'' represents the mean estimation error $\|\widehat\alpha_n^{\Pi_{{1:n}}}-\alpha^*\|_1$ across independent replications, with the grey shaded band indicating the standard error.
\bibliographystyle{plainnat}
\bibliography{references}

\end{document}